\documentclass[10pt]{amsart}
\usepackage[utf8]{inputenc}
\usepackage{amsmath}
\usepackage{amssymb}
\usepackage{caption}
\usepackage{amsthm}
\usepackage{mathtools}
\usepackage[dvipsnames]{xcolor}
\usepackage{xcolor}
\usepackage{tabularray}

\usepackage[backref=false, colorlinks, linkcolor=blue, citecolor=Blue]{hyperref}
\usepackage{cleveref}
\usepackage{nicefrac}
\usepackage[inline]{enumitem}
\usepackage{enumitem}
\usepackage[]{todonotes}
\usepackage{amssymb}
\usepackage{mathrsfs}

\usepackage{url}
\usepackage{array,float}
\usepackage{array}
\usepackage{multirow}
\usepackage{makecell}
\usepackage{colortbl}
\usepackage{tikz}
\usetikzlibrary{shapes,arrows}
\usetikzlibrary{fit,positioning}
\usetikzlibrary{patterns,decorations.pathreplacing}
\usetikzlibrary{tikzmark,decorations.pathreplacing,calc}
\usetikzlibrary{arrows.meta,matrix}
\usepackage{xkeyval}
\usepackage{moreverb}
\usepackage{nicematrix}
\usepackage{epic}
\usepgfmodule{shapes,plot,decorations}

\usepackage{booktabs} 
\usepackage[normalem]{ulem} 

\newcommand{\Q}{\mathbb{Q}}

\newcommand{\HH}{\mathbb{H}}

\usepackage[warn]{mathtext}

\newcommand{\tr}{\mathrm{tr}}

\newtheorem{theorem}{Theorem}[section]
\newtheorem{corollary}[theorem]{Corollary}
\newtheorem{lemma}[theorem]{Lemma}
\newtheorem{proposition}[theorem]{Proposition}
\newtheorem{definition}[theorem]{Definition}

\newtheorem{fact}[theorem]{Fact}

\theoremstyle{remark}
\newtheorem{remark}[theorem]{Remark}

\theoremstyle{remark}
\newtheorem{example}[theorem]{Example}

\numberwithin{equation}{section}

\title{Arithmetic locally symmetric spaces and geodesic immersions}
\author[M. Belolipetsky]{Mikhail Belolipetsky}
\address{IMPA, Estrada Dona Castorina 110, 22460-320 Rio de Janeiro, Brazil}
\email[]{mbel@impa.br}

\author[N. Bogachev]{Nikolay Bogachev} 
\address{Department of Computer and Mathematical Sciences, University of Toronto Scarborough, 1095 Military Trail, Toronto, ON M1C 1A3, Canada}
\email{n.bogachev@utoronto.ca}

\author[L. Slavich]{Leone Slavich}
\address{Dipartimento di Matematica (DIMA), Universit\`a di Genova, Via Dodecaneso 35, 16146 Genova, Italy}
\email[]{leone.slavich@unige.it}

\begin{document}

\begin{abstract}
We study totally geodesic immersions between arithmetic locally symmetric spaces of non-compact type up to commensurability. We characterize Vinberg's commensurability invariants of arithmetic lattices in semisimple Lie groups and provide an algebraic description of totally geodesic immersions between arithmetic locally symmetric spaces of non-compact type, showing how they correspond to morphisms of algebraic $\mathbb{Q}$-groups. We introduce \emph{Galois patterns}, simple combinatorial objects that translate the algebraic properties of these morphisms into geometric properties of the associated geodesic immersions.

We use this machinery to establish several connections between the geometric properties of these immersions, the combinatorial properties of their Galois patterns and the Vinberg invariants of the ambient space and of the totally geodesic subspace.

In particular, in the irreducible case, the intersection of the ambient lattice with the transvection group of the universal cover of the immersed subspace is either finite or a lattice in that group. For a broad class of examples, the latter occurs precisely when the two adjoint trace fields coincide.

\end{abstract}

\maketitle

\section{Introduction}
A complete, finite volume, locally symmetric space is an orbifold of the form $M=\Gamma \backslash X$, where $X$ is a symmetric space and $\Gamma<\mathrm{Isom}(X)$ is a lattice. It is of non-compact type if $X$ is non-positively curved and has no Euclidean factor in its De Rham decomposition. In this case it is a manifold if and only if $\Gamma$ is torsion-free. Throughout this introduction, we will restrict to the case of non-compact type manifolds of finite volume, and refer to them simply as locally symmetric spaces.

They form one of the most well-studied classes of manifolds. On the geometric side, they have a particularly nice Riemannian structure for which the covariant derivative of the curvature tensor vanishes. On the algebraic side, their fundamental groups correspond to lattices in semisimple Lie groups. Their construction, classification, and the analysis of their geometric and topological properties are one of the main areas of research in geometric topology.

There is a natural geometric way in which two locally symmetric spaces relate: we say that $N=\Lambda \backslash Y$ is a \emph{totally geodesic subspace}  of $M=\Gamma \backslash X$ if there is a smooth immersion of $N$ into  $M$ that maps unit-speed geodesics of $N$ to unit-speed geodesics of $M$. This notion is independent of the particular Riemannian metric that induces the structure of symmetric space on $X$: different choices induce the same Levi-Civita connection and thus the same collection of geodesic subspaces (each carrying the Riemannian metric induced by $X$).  On the algebraic side, since the geodesic immersion is $\pi_1$-injective, the group $\Lambda=\pi_1(N)$ is realized as a subgroup of $\Gamma=\pi_1(M)$. Therefore totally geodesic subspaces constitute the most ``obvious'' source of subgroups of the lattice $\Gamma$.  

With a slight abuse of notation, we denote such a totally geodesic subspace by $N\subset M$ (thus ``forgetting'' the totally geodesic immersion map). 
In this setting the geodesic immersion lifts to a geodesic embedding $Y\subset X$ of the universal covers, and the fact that $N$ has finite volume translates to the fact that the intersection $\Gamma_Y=\Gamma \cap S$ of $\Gamma$ and the stabilizer $S$ of $Y$ in the group $\mathrm{Isom}(X)$ is a lattice in $S$.

Clearly if $\Gamma'$ is commensurable with $\Gamma$ then $\Gamma'_Y=\Gamma'\cap S$ is commensurable with $\Gamma_Y$, and therefore $\Gamma'_Y$ is a lattice if and only if $\Gamma_Y$ is. Therefore we may unambiguously view totally geodesic immersions and totally geodesic subspaces as objects which are defined \emph{up to commensurability}.
The main advantage of this approach is that it allows one to bring into the picture the \emph{commensurability invariants} of lattices in semisimple Lie groups defined by Vinberg \cite{Vin71}. These consist of a field $k\subset \mathbb{R}$ called the \emph{adjoint trace field}, and an algebraic $k$-group $\mathbf{V}$ such that $\mathbf{V}(\mathbb{R})^{\circ}\cong \mathrm{Isom}(X)^{\circ}$ and $\Gamma \cap \mathrm{Isom}(X)^{\circ}<\mathbf{V}(k)$, called the \emph{ambient group}.

The questions that we address in this paper may be loosely formulated as follows:
\begin{enumerate}
\item given a commensurability class of locally symmetric spaces, detect the commensurability classes of their totally geodesic subspaces;
\item given a commensurability class of locally symmetric spaces, detect the commensurability classes of locally symmetric spaces that contain them as totally geodesic subspaces;
\item given a commensurability class of totally geodesic immersions of locally symmetric spaces $\Lambda\backslash Y= N \subset M=\Gamma \backslash X$, understand the relation between the Vinberg invariants of $\Lambda$ and $\Gamma$, and those (geometric/ topological/ algebraic) properties of the immersion $N\subset M$ that are invariant up to commensurability.
\end{enumerate}

The subject has received considerable attention in the literature. The work of Bader, Fisher, Miller, and Stover (\cite{BFMS2021}, \cite{BFMS2023}) establishes a connection between the arithmeticity of a real or complex hyperbolic manifold and the abundance of its totally geodesic subspaces. The work of Filip, Fisher and Lowe \cite{FFL2024} shows that the abundance of closed totally geodesic hypersurfaces in a closed, negatively curved, analytic Riemannian manifold $M$ with $\mathrm{dim}(M)\geq 3$ implies that $M$ is real hyperbolic and therefore arithmetic. Meyer's work \cite{Mey17} investigates how the commensurability class of a real hyperbolic arithmetic manifold is determined by the spectrum of commensurability classes of its totally geodesic subspaces. 

In our previous work \cite{BBKS} we corrected and refined the constructive part of \cite{Mey17}, providing a classification of non-exceptional totally geodesic subspaces of real hyperbolic arithmetic manifolds. In his thesis \cite{Cajumi-thesis} Cajumi produces an analogous classification result for subspaces of complex hyperbolic arithmetic manifolds. The purpose of this paper is to provide the technical foundations to extend this type of analysis to arbitrary arithmetic locally symmetric spaces of non-compact type.

An arithmetic locally symmetric space is one of the form $\Gamma\backslash X$, where $\Gamma$ is an arithmetic lattice (i.e.\ commensurable with the group of integer points $\mathbf{L}(\mathbb{Z})$ of a semisimple algebraic $\mathbb{Q}$-group $\mathbf{L}$). 
The restriction to the arithmetic setting is a rather natural first step. 
One reason for this is that in many cases (for instance, in the case of arithmetic lattices with \emph{good trace field}, as defined below) the Vinberg invariants are \emph{complete} invariants of the commensurability class of arithmetic lattices, in the sense that two arithmetic lattices $\Gamma_1,\Gamma_2<G$ are commensurable if and only if they have the same trace field and ambient group. This is actually the main motivation for question (3) above.

Moreover, by Margulis' Superrigidity Theorem \cite{Margulis-book} and its extension to certain rank-one Lie groups by Corlette \cite{Corlette1992} and Gromov--Schoen \cite{GromovSchoen92}, if $G$ is a semisimple Lie group which is not isogenous to $\mathrm{SO}_{n,1}$ or $\mathrm{SU}_{n,1}$, then any irreducible lattice $\Gamma<G$ is arithmetic. This means that our analysis covers nearly all totally geodesic immersions of irreducible locally symmetric spaces $N\subset M$, with the only possible exceptions being those where the ambient space $M$ is either real-hyperbolic or complex-hyperbolic.

Recall that if $X$ is a symmetric space of non-compact type, the identity component $G=\mathrm{Isom}(X)^{\circ}$ of its isometry group is a connected, semisimple Lie group with trivial center and no compact factors. Moreover $G$ is algebraic, in the sense that $G$ is isomorphic to the identity component $\mathbf{G}(\mathbb{R})^{\circ}$ of the group of real points of a semisimple algebraic $\mathbb{R}$-group $\mathbf{G}$.
 If $\Gamma<G$ is an arithmetic lattice, then there exists a semisimple algebraic $\mathbb{Q}$-group $\mathbf{L}$ such that $\mathbf{L}(\mathbb{R})^{\circ}$ surjects onto $G$ with compact kernel, and $\Gamma$ is commensurable with the image of $\mathbf{L}(\mathbb{Z})\cap \mathbf{L}(\mathbb{R})^{\circ}$. The starting point for our analysis is the following correspondence:
\begin{fact}\label{fact:subgroup-subspace-correspondence}
     If $\Gamma<G$ is an arithmetic lattice arising from a $\mathbb{Q}$-defined semisimple algebraic group $\mathbf{L}$, there is a correspondence between semisimple $\mathbb{Q}$-defined subgroups of $\mathbf{L}$ and parallelism classes of totally geodesic subspaces of $M=\Gamma\backslash X$. As a consequence, the totally geodesic subspaces of $M$ are all arithmetic.
 \end{fact}
This fundamental fact is probably well known to experts, but a complete proof is nowhere to be found in the literature. In order to associate a parallelism class of totally geodesic subspaces to a $\mathbb{Q}$-defined subgroup $\mathbf{N}< \mathbf{L}$, we apply the classical Karpelevich--Mostow Theorem \ref{teo:Karpelevich} to the image of $\mathbf{N}(\mathbb{R})^{\circ}$ in $G=\mathrm{Isom}(X)^{\circ}$. In the other direction, we follow Bergeron and Clozel \cite[Proposition 15.2.2]{BergeronClozel2005}, using a Zariski-closure argument and applying Borel's Density Theorem \ref{teo:Borel-density}.

The other main ingredient is the characterization of the Vinberg invariants of an arithmetic lattice. In fact we only need to look at the case where $\Gamma$ is an irreducible lattice, as the general case follows easily. When $\Gamma<G$ is an irreducible arithmetic lattice, the algebraic $\mathbb{Q}$-group $\mathbf{L}$ that defines the arithmetic structure is obtained via restriction of scalars from an absolutely simple algebraic group $\mathbf{A}$ defined over some algebraic number field $\ell$. The Lie group morphism $\mathbf{L}(\mathbb{R})^{\circ} \rightarrow G$ is induced by a morphism of real algebraic groups $$p:\mathbf{L}=\mathrm{Res}_{\ell/\mathbb{Q}}\,\mathbf{A} \rightarrow \mathbf{G}.$$
Its kernel $\mathrm{ker}(p)=\mathbf{C}$ consists of the product of those $\mathbb{R}$-simple factors of $\mathbf{L}$ with compact group of real points. There is a minimal field $k\subset \mathbb{R}$ over which it is defined, which is the fixed field for the subgroup of the Galois group $\mathcal{G}=\mathrm{Gal}(\overline{\mathbb{Q}}/\mathbb{Q})$ that preserves (setwise) the absolutely simple factors of $\mathbf{C}$. This is also the minimal field of definition of the morphism $p$, and the quotient $\mathbf{L}/\mathbf{C}=\mathbf{V}$ is a $k$-form of $\mathbf{G}$.
\begin{lemma}\label{lemma:characterize-Vinberg-invariants}
Let $\Gamma<G=\mathbf{G}(\mathbb{R})^{\circ}$ be an irreducible arithmetic lattice in a connected, semisimple Lie group $G$ with trivial center and no compact factors, and let $\mathbf{L}$ be the semisimple $\mathbb{Q}$-group that defines the arithmetic structure of $\Gamma$. Then the trace field of $\Gamma$ is the minimal field of definition of the morphism $p:\mathbf{L} \rightarrow \mathbf{G}$, and the ambient group is $\mathbf{V}=\mathbf{L}/\mathrm{ker}(p)$.
\end{lemma}

Lemma~\ref{lemma:characterize-Vinberg-invariants} may be thought of as a generalization of \cite[Lemma 2.6]{PR09} to the case where the group $\mathbf{G}$ is not absolutely simple. The aspect that we emphasize is that the trace field of $\Gamma$ can be computed by looking at the action of the Galois group $\mathrm{Gal}(\mathbb{C}/\mathbb{Q})$ on the absolutely simple factors of $\mathbf{L}$, and this brings into play the Galois correspondence.

Indeed, by Fact \ref{fact:subgroup-subspace-correspondence} a totally geodesic immersion of the form $\Lambda\backslash Y= N \subset M=\Gamma \backslash X$ corresponds to a morphism of semisimple algebraic $\mathbb{Q}$-groups. Such a morphism $\mu:\mathbf{N} \rightarrow \mathbf{L}$ is induced by a $\mathrm{Gal}(\overline{\mathbb{Q}}/\mathbb{Q})$-equivariant collection of morphisms between the absolutely simple factors of $\mathbf{N}$ and $\mathbf{L}$, where $\mathbf{N}$ and $\mathbf{L}$ are isogenous to the $\mathbb{Q}$-groups that define the arithmetic structures of $\Lambda$ and $\Gamma$ respectively. 

Since a morphism of absolutely simple groups is either trivial or an isogeny onto its image, we may keep track of which morphisms are isogenies onto their images to define the \emph{Galois pattern} $\mathcal{P}$ associated to the morphism $\mu$ (and, by extension, we view this object as being associated to the geodesic immersion $N \subset M$). Assuming that $\mathbf{N}$ and $\mathbf{L}$ are almost $\mathbb{Q}$-simple, their absolutely simple factors are naturally indexed by the sets $\mathcal{E}^L$ and $\mathcal{E}^{\ell}$ of embeddings of their respective fields of definition $L$ and $\ell$, so that $\mathcal{P}$ is a subset of the product $\mathcal{E}^L \times \mathcal{E}^{\ell}$.

The embeddings of each of the two fields may be partitioned into two subsets: the compact ones (denoted by $\mathcal{E}^L_c$ and $\mathcal{E}^{\ell}_c$) are those for which the associated absolutely simple factor lies in an $\mathbb{R}$-simple factor with compact group of real points. All other embeddings are non-compact and constitute the sets $\mathcal{E}^L_{nc}$ and $\mathcal{E}^{\ell}_{nc}$. By Lemma \ref{lemma:characterize-Vinberg-invariants}, the trace fields of $\Lambda$ and $\Gamma$ are precisely the fixed fields for the subgroups of $\mathrm{Gal}(\mathbb{C}/\mathbb{Q})$ that preserve the partition of $\mathcal{E}^L$ and $\mathcal{E}^{\ell}$ into compact and non-compact embeddings. 

Galois patterns have two crucial properties:
\begin{enumerate}
\item They are invariant under the action of $\mathrm{Gal}(\overline{\mathbb{Q}}/\mathbb{Q})$ on $\mathcal{E}^L \times \mathcal{E}^{\ell}$.
\item They contain no pair of the form $(\tau,\sigma)$ with $\tau \in \mathcal{E}^L_{nc}$ and $\sigma \in \mathcal{E}^{\ell}_c$.
\end{enumerate}

Given a totally geodesic immersion $\Lambda\backslash Y= N \subset M=\Gamma \backslash X$, we consider the stabilizer $S=\mathrm{Stab}_G(Y)$ of the totally geodesic subspace $Y$ in the group $G=\mathrm{Isom}(X)^{\circ}$. There is a natural decomposition of $S^{\circ}$ as an almost direct product $S^{\circ}=T\cdot C^{\circ}$, where $T$ is the group of \emph{transvections} associated to the embedding $Y \subset X$ (i.e.\ the group generated by compositions of inversions in points of $Y$), and $C$ is the \emph{centraliser} of $Y$ (the group of isometries of $X$ that fix $Y$ pointwise). The intersection $\Gamma_Y=\Gamma \cap S^{\circ}$ is a lattice in $S^{\circ}$ and there are two possibilities, as $\Gamma_Y$ is either irreducible or reducible with respect to this almost direct product decomposition. This motivates the following definition, which corresponds to the reducible case.
\begin{definition}\label{def:subform-intro}
Let $\Lambda\backslash Y= N \subset M=\Gamma \backslash X$ be a totally geodesic immersion of locally symmetric spaces. We say that $N$ is a \emph{subform subspace} of $M$ if $\Gamma \cap T$ is a lattice in the transvection group $T$ associated to the embedding $Y\subset X$.
\end{definition}
Subform subspaces are the ``simplest'' type of totally geodesic subspaces that one can construct, and we provide a few explicit examples.
Another property that we investigate is the following:
\begin{definition}\label{def:diagonal-intro}
Let $\Lambda\backslash Y= N \subset M=\Gamma \backslash X$ be a totally geodesic immersion of locally symmetric spaces. We say that $N$ is a \emph{diagonal subspace} of $M$ if $Y$ projects to a non-compact totally geodesic subspace inside every irreducible factor of the De Rham decomposition of $X$.
\end{definition}

These two properties are controlled by the Galois pattern associated to the geodesic immersion $N\subset M$:
\begin{theorem}\label{teo:subform-diagonal-from-Galois-pattern}
Let $\Lambda\backslash Y= N \subset M=\Gamma \backslash X$ be a totally geodesic immersion of locally symmetric spaces. Assume that $\Gamma$ and $\Lambda$ are irreducible arithmetic lattices, and let $\mathcal{P}\subset \mathcal{E}^L \times \mathcal{E}^{\ell}$ be the Galois pattern associated to the immersion.
\begin{enumerate}
\item $N$ is a subform subspace of $M$ if and only if $\mathcal{P}$ contains no pair of the form $(\tau,\sigma)\in \mathcal{E}^L_{c} \times \mathcal{E}^{\ell}_{nc}$;
\item $N$ is a diagonal subspace of $M$ if and only if for every $\sigma \in \mathcal{E}^{\ell}_{nc}$ there exists $\tau \in \mathcal{E}^L_{nc}$ such that $(\tau,\sigma)\in \mathcal{P}$.
\end{enumerate}
\end{theorem}
In fact under the hypotheses of Theorem \ref{teo:subform-diagonal-from-Galois-pattern} a stronger dichotomy holds: if $N \subset M$ is \emph{not} a subform subspace, then $\Gamma \cap T$ is a finite group.
This criterion is easily extended to the case where $\Gamma$ and/or $\Lambda$ are arithmetic but not necessarily irreducible.

Combining Theorem \ref{teo:subform-diagonal-from-Galois-pattern} with the above properties of Galois patterns, we obtain a series of relations between the geometric features and the trace field properties of $\Gamma$ and $\Lambda$. We summarize them as follows:
\begin{theorem}\label{teo:immersion-relations}
Let $\Lambda\backslash Y= N \subset M=\Gamma \backslash X$ be a totally geodesic immersion of locally symmetric spaces, where $\Gamma$ and $\Lambda$ are irreducible arithmetic lattices. Let $k$ and $K$ denote the trace fields of $\Gamma$ and $\Lambda$ respectively.
\begin{enumerate}
\item If $N$ is a diagonal subspace of $M$, then $k\subseteq K$.
\item If $N$ is a subform subspace of $M$, then it is diagonal and $k=K$.
\end{enumerate}
\end{theorem}

\begin{figure}[htbp]
\centering
\begin{tikzpicture}[x=1cm,y=1cm,line width=0.7pt,
                    every node/.style={font=\small}]
    \draw (0,0) ellipse [x radius=5.5,y radius=2.5];
    \draw (-1.4,-0.25) ellipse [x radius=3.6,y radius=1.8];
    \draw ( 1.4,-0.25) ellipse [x radius=3.6,y radius=1.8];

    \draw (0,0) ellipse [x radius=1.5,y radius=0.85];

    \node at (-2.8,1.8) {$k\subseteq K$};
    \node at (-2.8,0.9) {$k=K$};
    \node at ( 2.8,0.9) {Diagonal};
    \node at (0,0.4) {Subform};

    \fill (-0.95,-0.15) circle (1.2pt)
        node[right=3pt] {\ref{ex:subform}};
    \fill (0.3,-0.15) circle (1.2pt)
        node[right=3pt] {\ref{ex:extension}};

    \fill (-0.25,-1.35) circle (1.2pt)
        node[right=3pt] {\ref{ex:same-field-not-subform-not-diagonal}};
    \fill (-3.6,-0.15) circle (1.2pt)
        node[right=3pt] {\ref{ex:non-diagonal-same-trace-field}};
    \fill (2.8,-0.15) circle (1.2pt)
        node[right=3pt] {\ref{ex:weil-res}};
    \fill (-0.25,2.05) circle (1.2pt)
        node[right=3pt] {\ref{ex:non-diagonal-k<K}};
    \fill (4.25,2.3) circle (1.2pt)
        node[right=3pt] {\ref{ex:smaller-trace-field}};
\end{tikzpicture}
\caption{Relations between subform subspaces, diagonal subspaces,
and trace fields in the case of irreducible arithmetic lattices. Dots refer to examples in the text;
$k$ and $K$ are the adjoint trace fields of the ambient lattice $\Gamma$
and the totally geodesic sublattice $\Lambda$, respectively.}
\label{fig:subspace-scheme}
\end{figure}
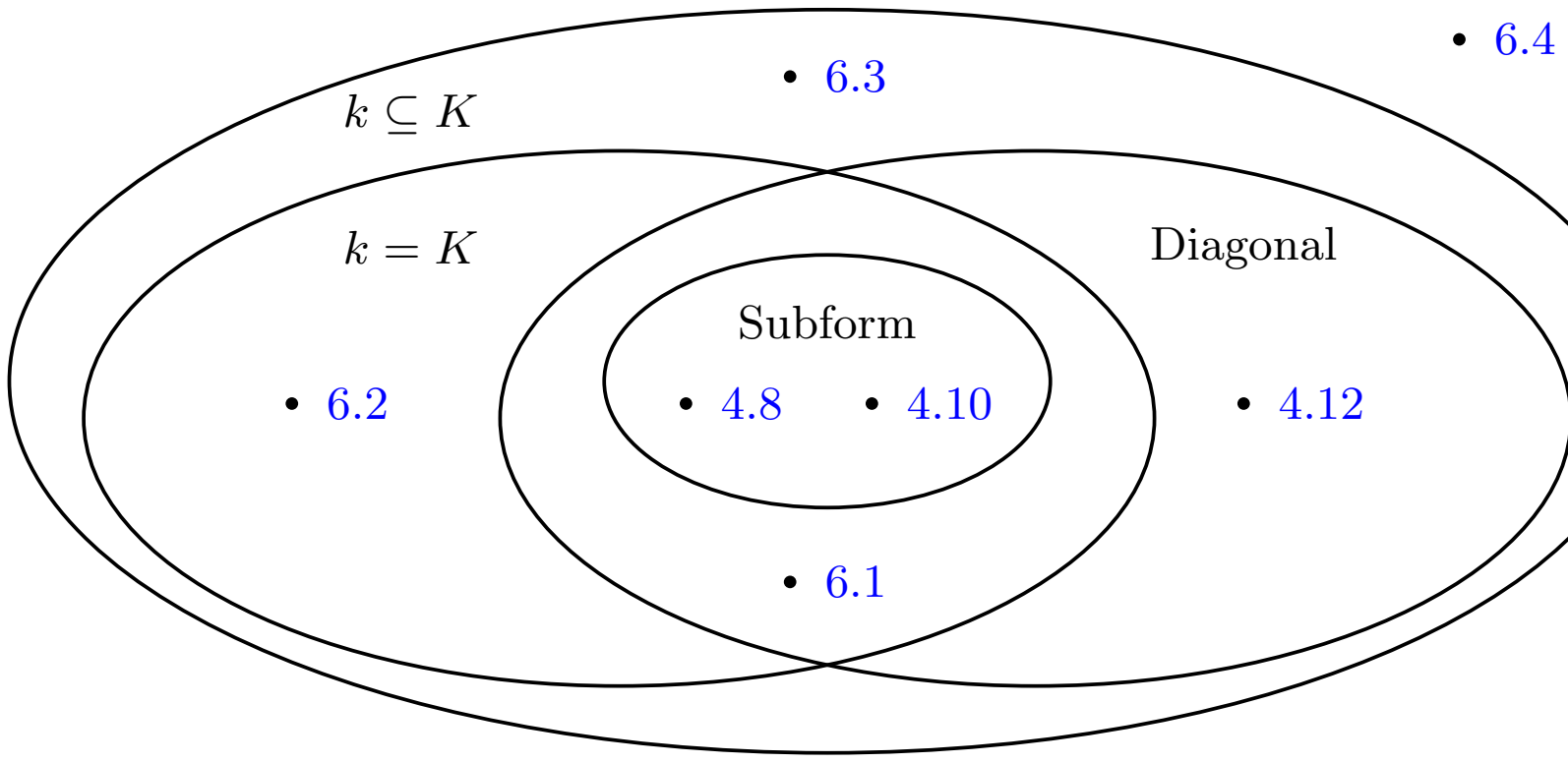

The converses of both statements in Theorem \ref{teo:immersion-relations} are false in general. Indeed, there exist examples of totally geodesic immersions $\Lambda\backslash Y= N \subset M=\Gamma \backslash X$ where both $\Lambda$ and $\Gamma$ are irreducible and arithmetic and such that
\begin{enumerate}
\item $k\subseteq K$, but $N$ is not diagonal in $M$;
\item $N$ is diagonal in $M$ and $k=K$, but $N$ is not a subform subspace of $M$. 
\end{enumerate}
Even more, in the same setting there exist examples where:
\begin{enumerate}
\setcounter{enumi}{2}
\item $N$ is diagonal in $M$ and $k \subsetneq K$;
\item $k=K$ but $N$ is not diagonal in $M$;
\item $k$ is not contained in $K$.
\end{enumerate}
Therefore, $N$ being diagonal in $M$ and the trace field equality $k=K$ are, in general, independent conditions and neither implies the other.
We summarize the relations implied by Theorem \ref{teo:immersion-relations} and these examples  in Figure \ref{fig:subspace-scheme}.

There is a broad class of geodesic immersions where the trace field relation completely controls the property of being subform. We define an irreducible arithmetic lattice $\Gamma<G$ to have a \emph{good trace field} if its ambient group $\mathbf{V}$ is admissible for $G$ (i.e.\ $\mathbf{V}(\mathbb{R})^{\circ}=G$ at precisely one embedding $\alpha:k\rightarrow \mathbb{R}$, and is compact at all other embeddings) and $\Gamma<\mathbf{V}(\mathbb{R})^{\circ}$ is commensurable with $\mathbf{V}(\mathcal{O}_k)\cap \mathbf{V}(\mathbb{R})^{\circ}$. 

Loosely speaking, this condition implies that the arithmeticity of $\Gamma$ is detected by the Vinberg invariants of $\Gamma$. Examples of irreducible arithmetic lattices with good trace field are all irreducible non-uniform arithmetic lattices (whose trace field is $k=\mathbb{Q}$) and all arithmetic lattices in a Lie group $G$ of the form $G=\mathbf{G}(\mathbb{R})^{\circ}$ with $\mathbf{G}$ an absolutely simple algebraic $\mathbb{R}$-group.

In the setting where the ``ambient'' lattice $\Gamma$ has a good trace field, we prove the following:
\begin{theorem}\label{teo:intro-good-trace-field}
Let $\Lambda\backslash Y= N \subset M=\Gamma \backslash X$ be a totally geodesic immersion of locally symmetric spaces. Assume that $\Gamma$ and $\Lambda$ are irreducible arithmetic lattices, and that $\Gamma$ has a good trace field $k$.  Let $K$ denote the trace field of $\Lambda$. Then
\begin{enumerate}
    \item $k\subseteq K$,
    \item $N$ is a subform subspace in $M$ if and only if $k=K$.
\end{enumerate}
\end{theorem}

The arithmetic structure of a geodesic immersion becomes even more transparent when both the ambient lattice $\Gamma$ and the geodesic sublattice $\Lambda$ have a good trace field. At the level of algebraic groups, the geodesic immersion is obtained by applying restriction of scalars to the ambient group of $\Lambda$ to produce a $k$-defined subgroup of the ambient group of $\Gamma$.
\begin{theorem}\label{teo:intro-both-good-trace-fields}
Let $\Lambda\backslash Y= N \subset M=\Gamma \backslash X$ be a totally geodesic immersion of locally symmetric spaces. Assume that $\Gamma$ and $\Lambda$ are irreducible arithmetic lattices, with good trace fields $k$ and $K$ and ambient groups $\mathbf{V}$ and $\mathbf{W}$ respectively.
    
    If $N$ is realized as a totally geodesic subspace of $M$ there exists a $k$-subgroup $\mathbf{U}< \mathbf{V}$ which is isogenous to $\mathrm{Res}_{K/k}\, \mathbf{W}$.

    Conversely, any $k$-subgroup $\mathbf{U}<\mathbf{V}$ isogenous to $\mathrm{Res}_{K/k}\,\mathbf{W}$ determines a commensurability class of totally geodesic immersions of locally symmetric spaces commensurable with $N$ into locally symmetric spaces commensurable with $M$.
\end{theorem}

As an application of these results, we provide a non-arithmeticity criterion for complex-hyperbolic lattices in $\mathrm{PU}_{n,1}$:
\begin{theorem}\label{teo:intro-non-arithmeticity}
Let $\Gamma < \mathrm{PU}_{n,1}$ be a lattice, and $m$ a positive integer such that $m+1> n-m$. If there exist two totally geodesic sublattices $\Lambda_1,\Lambda_2<\mathrm{PU}_{m,1}$ of $\Gamma$ that have different trace fields, then $\Gamma$ is non-arithmetic.
\end{theorem}
This criterion applies in particular to certain Deligne-Mostow lattices that are obtained as hybrids of two arithmetic Fuchsian triangle groups, thereby giving an alternative, elementary proof of their non-arithmeticity.

\subsection*{Structure of the paper}
Throughout the paper we choose to break the main results into intermediate statements, prove them separately, and then assemble them to obtain the desired conclusions.

In Section \ref{sec:prelim} we recall some basic facts about symmetric spaces, totally geodesic subspaces, lattices in Lie groups as well as the definition of Vinberg's commensurability invariants and that of an arithmetic lattice.

Section \ref{sec:trace-field} is dedicated to the proof of Lemma \ref{lemma:characterize-Vinberg-invariants} (stated there as Lemma \ref{prop:characterise-trace-field}).

Section \ref{sec:rational-subgroups} reviews the correspondence between totally geodesic immersions and morphisms of semisimple algebraic $\mathbb{Q}$-groups. In particular, Fact \ref{fact:subgroup-subspace-correspondence} is broken into Propositions \ref{prop:Q-subgroup-to-geodesic-subspace-2} and \ref{prop:geodesic-subspace-to-Q-subgroup-2}, and the arithmeticity of totally geodesic subspaces is derived from these in Theorem \ref{teo:subspaces-arithmetic-2}.

In Section \ref{sec:rational-morphisms} we analyse the structure of the morphisms of semisimple algebraic $\mathbb{Q}$-groups and how these induce a Galois-equivariant collection of morphisms between their absolutely simple factors. We introduce the notion of Galois pattern here, and analyse its properties in Proposition \ref{prop:properties-of-S}.

In Section \ref{sec:representing-Galois-patterns} we explain the convention used to represent Galois patterns, and construct a first collection of examples of geodesic immersions (Examples \ref{ex:subform}, \ref{ex:extension} and \ref{ex:weil-res}).

We define the notions of subform subspaces and diagonal subspaces in Sections \ref{sec:subform-spaces} and \ref{sec:diagonal} respectively. We characterize subform subspaces in terms of the Galois pattern in Theorem \ref{teo:criteria-for-subform}, and do the same for diagonal subspaces in Proposition \ref{prop:diagonal-subspaces-Galois-pattern}. The combination of these results proves Theorem \ref{teo:subform-diagonal-from-Galois-pattern}, while Theorem \ref{teo:immersion-relations} follows from Propositions \ref{prop:diagonal-implies-trace-field-inclusion-1} and \ref{prop:necessary-for-subform}. Section \ref{sec:reducible-case-subform} explains how these results extend to the case of reducible lattices.

Section \ref{sec:more-examples} contains the second collection of examples of geodesic immersions. In particular, here we construct counterexamples to both converse implications of Theorem \ref{teo:immersion-relations}.

In Section \ref{sec:good-trace-fields} we introduce the notion of arithmetic lattices with good trace fields and prove Theorem \ref{teo:intro-good-trace-field} (stated there as Theorem \ref{teo:immersions-good-trace-fields}). We also completely characterize when a lattice in a simple Lie group has a good trace field in Propositions \ref{prop:absolutely-simple-implies-good-trace-field} and \ref{prop:R-simple-when-good-trace-field}. We discuss the case where both the ambient lattice and the geodesic sublattice have good trace field in Section \ref{sec:both-fields-good}, and prove Theorem \ref{teo:intro-both-good-trace-fields} (stated there as Theorem \ref{teo:both-fields-good}).

Section \ref{sec:complex-hyperbolic} discusses some applications of this work in the setting of complex hyperbolic lattices. We explain how to construct various examples of geodesic immersions of real and complex hyperbolic manifolds inside complex hyperbolic manifolds by a slight modification of the examples introduced previously. In Section \ref{sec:nonarithmetic} we recall the notion of a hybrid lattice in $\mathrm{PU}_{2,1}$ and review some examples found in the literature. Finally, we prove the non-arithmeticity criterion Theorem \ref{teo:intro-non-arithmeticity} (stated there as Theorem \ref{teo:non-arithmetic-hybrids}).

\subsection*{AI use} No AI was used to develop the main ideas, proofs, and results of this paper, and no part of the text is AI-generated. We used large language models only to draw some pictures and tables, and to proofread a final version of the preprint. We made some minor improvements suggested by the models.

\section{Preliminaries}\label{sec:prelim}
\subsection{Lie groups, symmetric spaces and geodesic subspaces}

Let $X$ be a Riemannian symmetric space, $o \in X$ a point, $G = \mathrm{Isom}(X)^{\circ}$ the identity component of the isometry group of $X$, $K_o=\{g \in G |\, g(o)=o\}$ the isotropy group at $o$, and let $i_{o} \in \mathrm{Isom}(X)$ denote the inversion in $o$. The map $g \rightarrow i_{o} \circ g \circ i_{o}$ defines an involutory automorphism $\sigma$ of $G$, whose fixed point set is a closed subgroup of $G$ denoted by $C_G(\sigma)$.
It is a well-known fact that $K_o$ is a compact open subgroup of $C_G(\sigma)$, i.e.\ $C_G(\sigma)^{\circ}<K_o<C_G(\sigma)$.

Conversely, every time we are given a triple $(G,\sigma,K_o)$, where $G$ is a connected Lie group, $\sigma$ is an involutive automorphism of $G$ and $K_o$ is a compact open subgroup of $C_G(\sigma)$, there exist $G$-invariant Riemannian metrics on the coset space $X=G/K_o$ which endow $X$ with the structure of a Riemannian symmetric space. The inversion at the point $o=eK_o$ is induced by the map $gK_o\rightarrow \sigma(g)K_o$.

Given a symmetric space $X=G/K_o$, denote by $\mathfrak{g}$ the Lie algebra of $G=\mathrm{Isom}(X)^{\circ}$. The differential $\theta$ of the involution $\sigma$ is an involutive automorphism of $\mathfrak{g}$, and we can decompose $\mathfrak{g}$ as a direct sum of vector spaces $\mathfrak{g}=\mathfrak{k} \oplus \mathfrak{p}$, where $\mathfrak{k}$ and $\mathfrak{p}$ are the eigenspaces for $\theta$ relative to the eigenvalues $+1$ and $-1$ respectively. The decomposition $\mathfrak{g}=\mathfrak{k} \oplus \mathfrak{p}$ has the following properties:

\begin{enumerate}
\item it is invariant under the adjoint action of $K_o$ on $\mathfrak{g}$;
\item it satisfies the bracket relations $[\mathfrak{k},\mathfrak{k}] \subset\mathfrak{k}$, $[\mathfrak{k},\mathfrak{p}]\subset \mathfrak{p}$ and $[\mathfrak{p},\mathfrak{p}] \subset \mathfrak{k}$;
\item $\mathfrak{k}$ is the Lie algebra of $K_o$ and we may identify $\mathfrak{p}$ with $T_oX$ via the map $\mathfrak{p} \ni v \mapsto \frac{d}{dt}_{|t=0}(\mathrm{exp(tv)\cdot o}) \in T_oX$, where $t \mapsto\mathrm{exp}(tv)$ denotes the flow on $G$ associated to the left-invariant vector field $v$;
\item the restriction to $\mathfrak{k}$ of the Killing form $B$ of $\mathfrak{g}$  is negative definite;
\item $\mathfrak{k}$ and $\mathfrak{p}$ are orthogonal with respect to $B$.
\end{enumerate} 

A symmetric space $X$ is said to be of \emph{compact}, \emph{non-compact} or \emph{Euclidean} type if the restriction of the Killing form $B$ to $\mathfrak{p}=T_oX$ is, respectively, negative definite, positive definite, or identically zero. A symmetric space $X$ is of compact type if and only if $G=\mathrm{Isom}(X)^{\circ}$ is a compact semisimple Lie group, and in this case $X$ is a compact manifold with non-negative sectional curvature. A symmetric space $X$ is of non-compact type if and only if $G=\mathrm{Isom}(X)^{\circ}$ is a semisimple Lie group whose simple factors are all non-compact.  In this case $X$ is diffeomorphic to $\mathbb{R}^n$ for some $n\geq 2$ and it has non-positive sectional curvature. If $X$ is of Euclidean type it is locally isometric to a Euclidean space $\mathbb{E}^n$. 

Any symmetric space $X$ is locally isometric to a product of symmetric spaces of compact, non-compact and Euclidean type. More precisely, the universal cover $\widetilde{X}$ of $X$ admits a decomposition 
\begin{equation}\label{eq:deRham-decomposition}
\widetilde{X} = X_{+} \times X_- \times X_0, \end{equation} where $X_+$ and $X_-$ are simply connected symmetric spaces of compact and non-compact type respectively, and $X_0$ is a Euclidean space.

The $G$-invariant Riemannian metric on a symmetric space $X$ is not unique. Indeed any two such metrics differ by positive constant rescaling on the irreducible factors of the De Rham decomposition. However, the Levi-Civita connection of a symmetric space is independent of the choice of the metric. This implies that the covariant derivative and the notion of totally geodesic subspaces of $X$ do not depend on the choice of the metric. 

A connected Lie group $G$ is \emph{algebraic} if it is isomorphic to the identity component $\mathbf{G}(\mathbb{R})^{\circ}$ of the group of real points of a linear algebraic $\mathbb{R}$-group $\mathbf{G}$. We may assume without loss of generality that $\mathbf{G}$ is connected as an algebraic group. It is a well-known fact that any connected semisimple Lie group $G$ with trivial center is algebraic (see \cite[\S 6, p.328]{Margulis-book}). Moreover we can choose the algebraic group $\mathbf{G}$ such that $G=\mathbf{G}(\mathbb{R})^{\circ}$ to be adjoint.

Notice that if $X$ is a symmetric space of non-compact type, the group $G=\mathrm{Isom}(X)^{\circ}$ is semisimple and has trivial centre, and therefore it is algebraic \cite[p.334]{Margulis-book}.

\subsubsection{Geodesic subspaces}\label{sec:geodesic-subspaces}

Let $X=G/K_o$ be a symmetric space, and $Y \subset X$ a complete, connected, totally geodesic submanifold of $X$. By homogeneity of $X$, we may assume without loss of generality that the base point $o=eK_o$ belongs to $Y$. Let us denote by $V \subset \mathfrak{p}=T_oX$ the tangent space $T_oY$ of $Y$ at the point $o$. Cartan proved that $V$ is \emph{curvature invariant}, meaning that  $[[u,v],w] \in V$ for all $u,v,w \in V$.
Conversely, if $V \subset \mathfrak{p}=T_oX$ is a curvature invariant subspace, the set $Y=\{\mathrm{exp}(v)\cdot o|\, v \in V\}$ is a complete, connected, totally geodesic subspace such that $o \in Y$ and $T_oY=V$ \cite[Theorem 7.2]{Helgason}.

In order to recover the symmetric space structure on $Y$, one proceeds as follows. Set $\mathfrak{l}=[V,V]$, and $\mathfrak{t}=V \oplus \mathfrak{l}$. Since $V$ is curvature invariant we have that $\mathfrak{l}$ is a Lie subalgebra of $\mathfrak{k}$ and $\mathfrak{t}$ is a Lie subalgebra of $\mathfrak{g}$. Consider the connected subgroups $L_o \subset K_o$ and $T \subset G$ with respective Lie algebras $\mathfrak{l}$ and $\mathfrak{t}$. Then the group $L_o$ is compact, the geodesic subspace $Y=T/(T\cap K_o)=T\cdot o$ is a homogeneous Riemannian space. Moreover, the subspace $Y$ is invariant under the inversion $i_o$, implying that $Y$ has the structure of a symmetric space.

\begin{definition}\label{def:standard sbgrp}
Let $X=G/K$ be a symmetric space and $Y$ a totally geodesic subspace associated to a curvature invariant subspace $V \subset \mathfrak{p}$. The connected group $T < G$ with Lie algebra $\mathfrak{t}=V \oplus [V,V]$ is the \emph{transvection subgroup} associated to $Y$.
\end{definition}

 We now give a geometric interpretation to the transvection group $T$ which justifies its name. A \emph{transvection} is an isometry of a Riemannian manifold that preserves a geodesic $\gamma$ and induces parallel transport along $\gamma$. If $X=G/K_o$ is a symmetric space, the one-parameter group of transvections along a geodesic $\gamma(t)=g(\mathrm{exp}(tv) \cdot o)$ is of the form $t\mapsto g\cdot\mathrm{exp}(tv)\cdot g^{-1}$ for some $v \in \mathfrak{p} = T_o X$ and $g \in G$. Equivalently, a transvection along a geodesic $\gamma$ is simply a composition $s_x\circ s_y$ of inversions in two points $x,y \in \gamma$. 
 
 The subgroup $T<G$ is generated by transvections along geodesics that lie in the totally geodesic subspace $Y\subset X$. Notice that if $Y$ is a symmetric space of non-compact type  then $\mathrm{Isom}(Y)^{\circ}$ is generated by transvections along geodesics of $Y$, and since every transvection of a totally geodesic subspace $Y\subset X$ extends uniquely to a transvection of $X$ we obtain a natural surjective map $T\rightarrow \mathrm{Isom}(Y)^{\circ}$. Since both groups $T$ and $\mathrm{Isom}(Y)^{\circ}$ have no compact factors and the latter has trivial center, this map is simply the central quotient.

We now denote by $S$ the stabiliser of the geodesic subspace $Y$ in $G=\mathrm{Isom}(X)^{\circ}$. Its identity component $S^{\circ}$ is a closed, connected subgroup of the normaliser $N_G(T)$ of $T$ in $G$. There is a natural map $S\rightarrow \mathrm{Isom}(Y)$ obtained by restricting the isometric action of $g \in S$ to $Y$. The kernel of this map is by definition the \emph{centraliser} of $Y$, and is denoted by $C$. Notice that $$C=\bigcap_{t \in T} tK_ot^{-1},$$ where $K_o$ is the isotropy group of $X$ at a fixed base point $o \in Y$.  Therefore $C$ is a compact group and there is an almost direct product decomposition
\begin{equation}\label{eq:sequence}
S^{\circ}=T\cdot C^{\circ}.
\end{equation}
It follows that if $Y\subset X$ is of non-compact type then $\mathrm{Isom}(Y)^{\circ}$ is the quotient of $S^{\circ}$ by its maximal compact normal subgroup.

\begin{proposition}\label{prop:stabiliser-is-reductive}
If $Y$ is a totally geodesic subspace of non-compact type in a symmetric space $X$ of noncompact type, then the identity component $S^{\circ}$ of the stabilizer of $Y$ in $G=\mathrm{Isom}(X)^{\circ}$ is a reductive Lie group with compact center.
\end{proposition}

\begin{proof}
The group $S^{\circ}=T \cdot C^{\circ}$ is an almost direct product of a compact and a semisimple Lie group. Both factors are reductive, therefore $S^{\circ}$ is as well. The center of $\mathrm{S}^{\circ}$ is a quotient of the product of the compact center of $C^{\circ}$ with the finite center of $T$, and is therefore compact.
\end{proof}

In the following we will make use of a classical result in the study of totally geodesic submanifolds in symmetric spaces: the Karpelevich Theorem. In essence, it says that any semisimple Lie subgroup $H<G$ of a semisimple Lie group $G$ produces a totally geodesic subspace. 

\begin{theorem}[Karpelevich \cite{Karpelevich}]\label{teo:Karpelevich}
Let $X=G/K_o$ be a symmetric space of non-compact type. Then any connected semisimple subgroup $H<G$ acts on $X$ with a totally geodesic orbit $Y\subset X$. 
\end{theorem}

An equivalent formulation was given by Mostow in terms of Lie algebras. In order to state it, we adopt the following convention: for a semisimple Lie algebra $\mathfrak{g}$, a Cartan decomposition $\mathfrak{g}=\mathfrak{k}\oplus\mathfrak{p}$ is a decomposition associated to the eigenspaces of a Cartan involution of $\mathfrak{g}$.
\begin{theorem}\cite[Theorem 6]{Mostow}\label{teo:Karpelevich-Mostow}
Let $\mathfrak{g}$ be a semisimple real Lie algebra, and let $\mathfrak{h}\subset \mathfrak{g}$ be a semisimple real subalgebra. Let $\mathfrak{h}=\mathfrak{k}'\oplus \mathfrak{p}'$ be a Cartan decomposition for $\mathfrak{h}$. Then there exists a Cartan decomposition $\mathfrak{g}=\mathfrak{k}\oplus\mathfrak{p}$ such that $\mathfrak{k}'\subset\mathfrak{k}$ and $\mathfrak{p}'\subset\mathfrak{p}$. 
\end{theorem}

The Cartan decomposition of $\mathfrak{g}$ in Theorem \ref{teo:Karpelevich-Mostow}, and therefore the totally geodesic orbit $Y\subset X$ in Theorem \ref{teo:Karpelevich}, may not be unique. In fact the subgroup $H<G$ determines a \emph{parallelism class} of totally geodesic subspaces, where $Y_1,Y_2 \subset X$ are \emph{parallel} if they are realized as totally geodesic subspaces of the form $Y\times\{p\}$ and $Y\times \{q\}$ inside a totally geodesic subspace $Y\times Z \subset X$.

Theorem \ref{teo:Karpelevich-Mostow} shows that the analytic subgroup $H<G$ with Lie algebra $\mathfrak{h}$ always sits between the group of transvections $T$ of the geodesic subspace $Y\subset X$ and the identity component $S^{\circ}$ of the stabilizer $S$ of $Y$ in $G=\mathrm{Isom}(X)^{\circ}$. More precisely we obtain the following sequence of group inclusions:
\begin{equation}\label{eq:KM-group-inclusions}
T<H<T\cdot C^{\circ}=S^{\circ},
\end{equation} the group $H$ decomposes as an almost direct product $H=T\cdot (H\cap C^{\circ})$, and the isometry group $\mathrm{Isom}(Y)^{\circ}$ is simply the quotient of $H$ by its maximal compact normal subgroup.

Indeed, let $\mathfrak{h}=\mathfrak{k}'\oplus\mathfrak{p}'$ be a Cartan decomposition for $\mathfrak{h}$ . By Theorem \ref{teo:Karpelevich-Mostow}, there exists a Cartan decomposition $\mathfrak{g}=\mathfrak{k}\oplus\mathfrak{p}$ for the Lie algebra of $G$ such that $\mathfrak{k}'\subset \mathfrak{k}$ and $\mathfrak{p}'\subset \mathfrak{p}$. The subspace $\mathfrak{p}'$ is easily seen to be a curvature invariant subspace of $\mathfrak{p}$, and $\mathfrak{t}=\mathfrak{p}'\oplus [\mathfrak{p}',\mathfrak{p}']\subset \mathfrak{h}$ is the Lie algebra of the transvection group $T$. The second inclusion trivially follows from the fact that $H$ is a connected subgroup of $G$ that stabilizes the totally geodesic subspace $Y\subset X$.

\subsection{Lattices in Lie groups}

Let $G$ be a unimodular Lie group (meaning that every left-invariant Haar measure on $G$ is also right-invariant or, equivalently, $|\mathrm{det}(\mathrm{Ad}\,g)|=1$ for all $g \in G$). A subgroup $\Gamma < G$ is said to be a \emph{lattice} if it is discrete and the coset space $\Gamma\backslash G$ admits a $G$-invariant positive measure $\mu$ such that $\mu(\Gamma \backslash G)<\infty$. A lattice $\Gamma$ is \emph{uniform} if the space $\Gamma \backslash G$ is compact. Notice that compact and semisimple Lie groups are always unimodular. It is also known that if a Lie group $G$ contains a lattice, then $G$ is unimodular.

A lattice $\Gamma$ in a non-compact Lie group $G$ is said to be \emph{irreducible} if $\Gamma H$ is dense in $G$ for every closed, non-compact, normal subgroup $H$ of $G^\circ$. Clearly, any lattice in a non-compact simple Lie group is irreducible, however already in a semisimple Lie group one can easily construct reducible lattices. A typical example of a reducible lattice is a lattice commensurable with $\Gamma_1 \times \Gamma_2$ in a Lie group $G_1 \times G_2$ where $\Gamma_i < G_i$, $i=1,2$, is a lattice.

It is known (see \cite[Prop. 4.3.3]{Morris}) that if $\Gamma$ is a lattice in a semisimple Lie group $G$ with trivial center such that $\Gamma$ projects densely into the maximal compact factor of $G$ then $G$ admits a direct-product decomposition $G_1 \times \ldots \times G_r$ and $\Gamma$ is commensurable with $\Gamma_1 \times \ldots \times \Gamma_r$, where $\Gamma_i = \Gamma \cap G_i$ is an irreducible lattice in $G_i$, for each $i$.

\subsubsection{Finite-volume locally symmetric spaces and totally geodesic submanifolds}

If $\Gamma$ is a lattice in a connected Lie group $G$, and $X=G/K_o$ is a symmetric space such that $\mathrm{Isom}(X)^{\circ}=G$, then the action of $\Gamma$ on $G$ descends naturally to a properly discontinuous action of $\Gamma$ on $X$. The quotient space $\Gamma\backslash X$ has the structure of a \emph{locally symmetric space}. Moreover $\Gamma\backslash X$ has finite volume, due to the finiteness of the measure $\mu$ on $\Gamma \backslash G$.

Conversely, it is a well-known fact that any complete, connected, finite-volume locally symmetric space has a finite-index cover of the form $M = \Gamma \backslash X = \Gamma \backslash G/K_o$ where $\Gamma$ is a lattice in a connected Lie group $G$ and $X=G/K_o$ is a symmetric space. The Riemannian locally symmetric space $M$ is compact if and only if $\Gamma$ is uniform.

Suppose now that $M=\Gamma \backslash X$ is a locally symmetric space, let $Y \subset X$ be a totally geodesic subspace and set $\Gamma_Y=\Gamma \cap S$, where $S$ is the stabiliser of $Y$ in $G$. Let $\Lambda$ denote the projection of $\Gamma_Y$ to the group $\mathrm{Isom}(Y)$. The quotient $N=\Lambda \backslash Y$ is an immersed, totally geodesic, locally symmetric subspace in $M$. In general, the totally geodesic immersion of $N$ into $M$ is not necessarily proper; consider, for instance, a leaf of a geodesic lamination on a hyperbolic surface. 

The subspace $N$ has finite volume if and only if $\Lambda$ is a lattice in $\mathrm{Isom}(Y)$, and in this case the immersion of $N$ into $M$ is proper. Since the Lie groups $S$ and $\mathrm{Isom}(Y)$ have a finite number of connected components and the natural projection $S^{\circ}=T\cdot C^{\circ}\rightarrow \mathrm{Isom}(Y)^{\circ}$ has compact kernel, this condition is equivalent to the fact that $\Gamma \cap S^{\circ}$ is a lattice in $S^{\circ}$. When this is the case, we call $\Lambda$ a \emph{totally geodesic sublattice} of $\Gamma$. 
We warn the reader that the fact that $\Lambda$ is a totally geodesic sublattice of $\Gamma$ does not imply, in general that $\Lambda$ is realized as a subgroup of $\Gamma$, but rather it means that the subgroup $\Gamma_Y<\Gamma$ projects to $\Lambda$ with finite kernel. Whenever $\Gamma$ is torsion-free the intersection  $\Gamma_Y \cap C$ is trivial, and therefore in that case $\Lambda$ can be identified with $\Gamma_Y<\Gamma$.

All finite-volume, immersed, totally geodesic subspaces of $M$ arise in this way, as one can easily verify by lifting a geodesic immersion $N \rightarrow M$ to the respective universal covers. 
With this approach it is easy to see that finite-volume totally geodesic subspaces are invariant under commensurability. Indeed if $\Gamma$ and $\Gamma' < G$ are commensurable lattices and $Y\subset X$ is a totally geodesic subspace, then $\Gamma \cap S^{\circ}$ is a lattice in $S^{\circ}$ if and only if $\Gamma'\cap S^{\circ}$ is. Moreover in this case the projections $\Lambda$, $\Lambda'$ of these two groups to $\mathrm{Isom}(Y)^{\circ}$ are commensurable. We may therefore speak unambiguously of \emph{ commensurability classes of totally geodesic immersions} between finite-volume locally symmetric spaces of non-compact type.

\subsubsection{Borel's density}

Let us recall the following fundamental result of Borel about lattices in connected algebraic Lie groups:

\begin{theorem}[Borel's Density Theorem \cite{Bor60}]\label{teo:Borel-density}
Let $G=\mathbf{G}(\mathbb{R})^{\circ}$ be a connected, semisimple, algebraic Lie group 
and $\Gamma<G$ a lattice that projects densely into the maximal compact factor of $G$. Then $\Gamma$ is dense in the Zariski topology of $\mathbf{G}$, considered as a real algebraic set.
\end{theorem}

The conclusion of Theorem \ref{teo:Borel-density} can be strengthened: $\Gamma$ is also dense in the Zariski topology of $\mathbf{G}$ considered as a complex algebraic set (\cite[Lemma 2.1]{BBKS}).

\subsubsection{Vinberg's commensurability invariants}
We now recall Vinberg's construction of commensurability invariants for Zariski dense subgroups of semisimple algebraic groups. Let $\mathbf{G}$ be an algebraic group over an algebraically closed field $F$, and $\Gamma < \mathbf{G}(F)$ a subgroup. A field $k \subset F$ is a \textit{field of definition} for $\Gamma$ if there exists a 
basis $\mathcal{B}$ for the Lie algebra $\mathfrak{g}$ of $\mathbf{G}$ such that the image $\mathrm{Ad}\,\Gamma$ of the adjoint action of $\Gamma$ on $\mathfrak{g}$ is represented with respect to $\mathcal{B}$ by matrices with coefficients in $k$.

\begin{theorem}[Vinberg \cite{Vin71}]\label{teo:Vinberg-invariants}
Let $F$ be an algebraically closed field of characteristic zero, $\mathbf{G}$ a semisimple algebraic group over $F$, and $\Gamma<\mathbf{G}$ a Zariski dense subgroup.

\begin{enumerate}
\item There exists a smallest field of definition for $\Gamma$, given by the field $k = \Q(\{\tr(\mathrm{Ad}\,\gamma) \mid \gamma \in \Gamma\})$, where $\mathrm{Ad}:\mathbf{G}\rightarrow \mathbf{GL}(\mathfrak{g})$ is the adjoint action of $\mathbf{G}$ on its Lie algebra $\mathfrak{g}$. It is an invariant of the commensurability class of $\Gamma$;
\item The Zariski closure of $\{\mathrm{Ad}\, \gamma \mid \gamma \in \Gamma\}$ in $\mathbf{GL}(\mathfrak{g})$ is an algebraic $k$-group $\mathbf{V}$. The group $\mathrm{Ext}_F(\mathbf{V})$ obtained from $\mathbf{V}$ by extending scalars from $k$ to $F$ is isomorphic to the adjoint group $\overline{\mathbf{G}}$ of $\mathbf{G}$ (i.e.\ $\mathbf{V}$ is a $k$-form of $\overline{\mathbf{G}}$), and the adjoint image $\overline{\Gamma}$ of $\Gamma$ in $\overline{\mathbf{G}}$ is contained in the group $\mathbf{V}(k)$;
\item The identity component $\mathbf{V}^{\circ}$ of $\mathbf{V}$ is uniquely determined up to $k$-isomorphism by the commensurability class of $\Gamma$.
\end{enumerate}
\end{theorem}
We will call the field $k$ and the $k$-group $\mathbf{V}$ in the statement of Theorem \ref{teo:Vinberg-invariants} the \emph{Vinberg field} and the \emph{Vinberg group} respectively, and refer to the pair $(k,\mathbf{V})$ as the \emph{Vinberg invariants} of (the commensurability class of) $\Gamma$.

If $\Gamma$ is a lattice in a connected, semisimple, algebraic Lie group $G=\mathbf{G}(\mathbb{R})^{\circ}$ without compact factors, by Theorem \ref{teo:Borel-density} and the remark that follows we obtain that $\Gamma$ is Zariski dense in $\mathbf{G}$, viewed as a complex algebraic set. We can then apply Theorem \ref{teo:Vinberg-invariants} and define the Vinberg invariants of $\Gamma$. In this particular setting where $\Gamma$ is a lattice we will refer to the Vinberg field $k$ as the \emph{trace field} of $\Gamma$, and to the algebraic $k$-group $\mathbf{V}$ as the \emph{ambient group} of $\Gamma$.

\subsubsection{Arithmetic lattices}\label{sec:arithmetic-lattices}
 We begin by recalling the definition of an arithmetic subgroup of a semisimple real Lie group. We opt to proceed step-by-step, defining this notion for connected groups with a trivial maximal normal compact subgroup and then extending to the more general cases.
 
 \begin{definition}\label{def:arithmetic-lattice}
Let $G$ be a connected, semisimple real Lie group with trivial center and no compact factors, and $\Gamma < G$ a subgroup.  The group $\Gamma$ is an \emph{arithmetic subgroup} of $G$ if there exist:
\begin{itemize}
    \item a semisimple algebraic $\mathbb{Q}$-group $\mathbf{L}<\mathbf{GL}_N$ and
    \item a surjective morphism $p:\mathbf{L}(\mathbb{R})^{\circ}\rightarrow G$ with compact kernel,
such that $\Gamma$ is commensurable with $p(\mathbf{L}(\mathbb{Z})\cap \mathbf{L}(\mathbb{R})^{\circ})$.    
\end{itemize}

If $G$ is a connected semisimple Lie group with finite center and $K_N<G$ is its maximal compact normal subgroup, then $G/K_N$ has trivial center and no compact factors. We say that a discrete subgroup $\Gamma<G$ is arithmetic if its projection to $G/K_N$ is arithmetic.

If $G$ has finitely many connected components, we say that $\Gamma < G$ is arithmetic if $\Gamma \cap G^{\circ}$ is an arithmetic subgroup of $G^{\circ}$.
\end{definition}

It follows from the work of  Borel and Harish-Chandra \cite{BHC62} that an arithmetic subgroup $\Gamma$ of a semisimple Lie group $G$ with finitely many connected components is a lattice in $G$.

\begin{remark}\label{rem:integerpoints}
The notion of the group of integer points $\mathbf{L}(\mathbb{Z})=\mathbf{L} \cap \mathbf{GL}_N(\mathbb{Z})$ of a $\mathbb{Q}$-defined algebraic group  $\mathbf{L}$ depends on the choice of a faithful rational representation $\rho:\mathbf{L}\rightarrow \mathbf{GL}_N$ and a $\mathbb{Z}$-lattice $\mathcal{L}<\mathbb{Q}^N$. However, any two choices for the pair $(\rho,\mathcal{L})$ define commensurable groups of integer points. As such the notion of an arithmetic subgroup of a connected semisimple Lie group $G$ (with trivial center and no compact factors) does not depend on the choice of a pair $(\rho,\mathcal{L})$, but rather only on the choice of an algebraic $\mathbb{Q}$-group $\mathbf{L}$ which is \emph{admissible} for $G$, in the sense that $\mathbf{L}(\mathbb{R})^{\circ}$ surjects onto $G$ with compact kernel. We also notice that under these hypotheses on $G$ we may assume without loss of generality that $\mathbf{L}$, as an algebraic group, is connected and has trivial center.
\end{remark}

The next well-known result essentially shows that the arithmetic structure of an irreducible arithmetic lattice $\Gamma$ in a connected Lie group $G$ can always be recognized by applying restriction of scalars to an absolutely simple algebraic group. 

Before stating the result, we set up some notation. Let $\ell=\mathbb{Q}[x]/(p(x))$ be an abstract algebraic number field, with $r$ real embeddings and $2c$ complex embeddings. We denote by $\mathcal{E}^{\ell}=\{\sigma_1,\dots,\sigma_{r+2c}\}$ the set of all embeddings $\sigma: \ell \rightarrow \mathbb{C}$, and by $\mathcal{S}^{\ell}\subset \mathcal{E}^{\ell}$ a set of representatives for the set of infinite places of $\ell$. It consists of all real embeddings $\sigma:\ell \rightarrow \mathbb{R}$, plus one embedding from any pair of complex conjugate embeddings $\sigma,\,\overline{\sigma}:\ell\rightarrow \mathbb{C}$. The completion of the image $\sigma(\ell)$ of $\ell$ under $\sigma \in \mathcal{E}^{\ell}$ is denoted by $\ell_{\sigma}$, and is equal to $\mathbb{R}$ (resp.\ $\mathbb{C}$) if $\sigma$ corresponds to a real (resp.\ complex) place. We denote by $\mathcal{O}_\ell$ the ring of integers of $\ell$.

Given an algebraic $\ell$-group $\mathbf{A}$, we denote by $\mathbf{A}^{\sigma}$ the algebraic group obtained by embedding $\ell$ into $\mathbb{R}$ or $\mathbb{C}$ via $\sigma \in \mathcal{S}^{\ell}$. If $\sigma$ is a real (resp.\ complex) place, then $\mathbf{A}^{\sigma}(\ell_{\sigma})$ denotes its group of $\mathbb{R}$-points (resp.\ $\mathbb{C}$-points). The algebraic $\mathbb{Q}$-group obtained from $\mathbf{A}$ via restriction of scalars from $\ell$ to $\mathbb{Q}$ is denoted by $\mathrm{Res}_{\ell/\mathbb{Q}}\, \mathbf{A}$. Notice that restriction of scalars induces a group isomorphism between the groups of rational points $\mathbf{A}(\ell)$ and $\mathrm{Res}_{\ell/\mathbb{Q}}\, \mathbf{A}(\mathbb{Q})$ under which the groups of integer points $\mathbf{A}(\mathcal{O}_{\ell})$ and $\mathrm{Res}_{\ell/\mathbb{Q}}\, \mathbf{A}(\mathbb{Z})$ become commensurable.
\begin{proposition}\cite[Corollary 5.5.15, Remark 5.5.13]{Morris}\label{prop:arithmetic-irreducible-absolutely-simple}
    Suppose that $\Gamma$ is an irreducible arithmetic lattice in a connected, semisimple Lie group $G$ with trivial center and no compact factors. Then there exist:
    \begin{enumerate}
        \item an algebraic number field $\ell$;
        \item a connected, absolutely simple, adjoint algebraic $\ell$-group $\mathbf{A}$;
        \item a continuous surjection with compact kernel:
        \begin{equation}p:\label{eq:projection-from-res-of-scalars}
            \mathrm{Res}_{\ell/\mathbb{Q}}\,\mathbf{A}(\mathbb{R})^{\circ} =\prod_{\sigma \in \mathcal{S}^{\ell}} \mathbf{A}^{\sigma}(\ell_{\sigma})^{\circ}\rightarrow G\end{equation}
    \end{enumerate}
    such that $p(\mathrm{Res}_{\ell/\mathbb{Q}}\,\mathbf{A}(\mathbb{Z})\cap \mathrm{Res}_{\ell/\mathbb{Q}}\,\mathbf{A}(\mathbb{R})^{\circ})$ is commensurable with $\Gamma$.
\end{proposition}

In other words, Proposition \ref{prop:arithmetic-irreducible-absolutely-simple} states that if $\Gamma$ is arithmetic and irreducible we can always choose the group $\mathbf{L}$ in Definition \ref{def:arithmetic-lattice} to be of the form $\mathbf{L}=\mathrm{Res}_{\ell/\mathbb{Q}}\,\mathbf{A}$ for some (adjoint) absolutely simple algebraic $\ell$-group, with $\ell=\mathbb{Q}[x]/(p(x))$ an (abstract) algebraic number field.

\section{The trace field of an arithmetic lattice}\label{sec:trace-field}

Let us now assume that we are in the setting of Proposition \ref{prop:arithmetic-irreducible-absolutely-simple}, so in particular the Lie group $G=\mathbf{G}(\mathbb{R})^{\circ}$ is algebraic, has trivial center and no compact factors. We take the algebraic $\mathbb{R}$-group $\mathbf{G}$ to be connected and adjoint (as we may do).  
    Let $\mathcal{S}_c^{\ell} \subset \mathcal{S}^{\ell}$ denote the set of places such that the group $\mathbf{A}^{\sigma}(\ell_{\sigma})$ is compact, and let $$\mathcal{S}_{nc}^{\ell}=\mathcal{S}^{\ell}\setminus \mathcal{S}_c^{\ell},\ \mathcal{E}_{nc}^{\ell}=\mathcal{E}^{\ell}\setminus \mathcal{S}_c^{\ell},\
    \mathcal{E}_{c}^{\ell}=\mathcal{E}^{\ell}\setminus \mathcal{E}_{nc}^{\ell}.$$
We will refer to $\mathcal{E}^{\ell}_c$ (resp.\ $\mathcal{E}^{\ell}_{nc}$) as the set of compact (resp. non-compact) embeddings, and similarly to $\mathcal{S}^{\ell}_c$ (resp.\ $\mathcal{S}^{\ell}_{nc}$) as the set of compact (resp. non-compact) places.
Notice that $\mathcal{S}_c^{\ell}$ is contained in the set of real places of $\ell$, as the group of $\mathbb{C}$-points of an infinite algebraic group is always non-compact, therefore $\mathcal{E}^{\ell}_c=\mathcal{S}^{\ell}_c$. 

Denote by $\mathbf{C}$ the $\mathbb{R}$-defined algebraic group $\prod_{\sigma\in \mathcal{E}_c^{\ell}}{\mathbf{A}^\sigma}$. Then the group $$\mathbf{C}(\mathbb{R})^{\circ}=\prod_{\sigma \in \mathcal{S}_c^{\ell}} \mathbf{A}^{\sigma}(\ell_{\sigma})^{\circ}$$ is the maximal compact connected normal subgroup of the Lie group $\mathrm{Res}_{\ell/\mathbb{Q}}\,\mathbf{A}(\mathbb{R})^{\circ}$ 
 and it consists of the product of its compact simple factors.  In this setting the map $\mathrm{Res}_{\ell/\mathbb{Q}}\,\mathbf{A}(\mathbb{R})^{\circ} \rightarrow G$ is obtained by ``modding out'' the group $\mathbf{C}(\mathbb{R})^{\circ}$, so that 
\begin{equation}\label{eq:Lie-to-algebraic}G=\mathbf{G}(\mathbb{R})^{\circ}\cong \prod_{\sigma \in \mathcal{S}_{nc}^{\ell}} \mathbf{A}^{\sigma}(\ell_{\sigma})^{\circ}\end{equation} is the product of the noncompact factors. Moreover we see that the Lie group morphism $p$ in \eqref{eq:projection-from-res-of-scalars} is induced by a quotient of real algebraic groups \begin{equation}\label{eq:algebraic-groups-projection} p:\mathrm{Res}_{\ell/\mathbb{Q}}\,\mathbf{A} \rightarrow (\mathrm{Res}_{\ell/\mathbb{Q}}\,\mathbf{A}) /\mathbf{C} \cong  \mathbf{G}. \end{equation}

We now wish to characterise the minimal field of definition $k'$ of the map $p$ above. Consider the decomposition
of the group $\mathrm{Res}_{\ell/\mathbb{Q}}\,\mathbf{A}$ as a direct product of absolutely simple factors:
\begin{equation}\label{eq:absolutely-simple-decomposition}
\mathrm{Res}_{\ell/\mathbb{Q}}\,\mathbf{A} = \prod_{\sigma \in \mathcal{E}^{\ell}}\mathbf{A}^{\sigma}.
\end{equation} 
Let $\overline{\ell}$ denote the Galois closure of the extension $\ell/\mathbb{Q}$, and $\mathcal{G}=\mathrm{Gal}(\overline{\ell}/\mathbb{Q})$ the Galois group of $\overline{\ell}/\mathbb{Q}$. There is a natural transitive action of the group $\mathcal{G}$ on the factors of the decomposition \eqref{eq:absolutely-simple-decomposition}. Let us now consider the subgroup $\mathcal{H} < \mathcal{G}$ that preserves the set of factors corresponding to the group $\mathbf{C}=\prod_{\sigma\in \mathcal{E}_c^{\ell}}{\mathbf{A}^\sigma}$ and denote by $k'$ the fixed field for $\mathcal{H}$. Notice that $k'\subset \overline{\ell} \cap \mathbb{R}$, since $\mathcal{S}_c^{\ell} \subset \mathcal{E}^{\ell}$ consists of real embeddings, and these are invariant under complex conjugation.

The kernel $\mathbf{C}$ of the morphism $p$ is defined over $k'$, since it is invariant under the action of $\mathcal{H}=\mathrm{Gal}(\overline{\ell}/k')$.  Moreover, it cannot be defined over any intermediate subfield $k''$ such that $\mathbb{Q} \subset k'' \subsetneq k'$: since $\mathbf{C}$ is not invariant under the action of $\mathrm{Gal}(\overline{\ell}/k'')$, it is not a $k''$-defined group. 

As a byproduct of the above construction, we obtain that the group $\mathbf{D}=(\mathrm{Res}_{\ell/\mathbb{Q}}\,\mathbf{A}) /\mathbf{C}$ is naturally endowed with the structure of an algebraic $k'$-group, and is moreover a $k'$-form of the real algebraic group $\mathbf{G}$. We can write its decomposition as a direct product of absolutely simple groups:
\begin{equation}\label{eq:ambient-group-absolutely-simple-decomposition}
\mathbf{D}=\prod_{\sigma \in \mathcal{E}_{nc}^{\ell}}\mathbf{A}^{\sigma}.
\end{equation}

We now prove that the field $\ell$ and the $\ell$-group $\mathbf{A}$ are commensurability invariants of the lattice $\Gamma$.

\begin{proposition}\label{prop:field-and-group-of-definition}
Let $\Gamma$ be an irreducible arithmetic lattice in a connected, semisimple, adjoint Lie group $G$ with no compact factors. The abstract field $\ell$ and the almost simple $\ell$-group $\mathbf{A}$ from Proposition \ref{prop:arithmetic-irreducible-absolutely-simple} are uniquely determined by the commensurability class of the lattice $\Gamma<G$.
\end{proposition}
\begin{proof}
By the discussion above, we may write $\Gamma <G=\mathbf{D}(\mathbb{R})^{\circ}$. Let us fix one Galois embedding $\sigma_0 \in \mathcal{E}_{nc}^{\ell}$, thereby identifying the $\ell$-group $\mathbf{A}$ with the factor $\mathbf{A}^{\sigma_0}$ of the decomposition  \eqref{eq:ambient-group-absolutely-simple-decomposition}, and consider the projection $$\pi:\mathbf{D}=\prod_{\sigma \in \mathcal{E}_{nc}^{\ell}}\mathbf{A}^{\sigma}\rightarrow \mathbf{A}^{\sigma_0}\cong \mathbf{A}. $$
Let us now view both $\mathbf{A}$ and $\mathbf{D}$ as complex algebraic groups. By Borel's Density Theorem \ref{teo:Borel-density}, we have that $\Gamma$ is Zariski-dense in $\mathbf{D}$. The projection map $\pi$ is $\mathbb{C}$-polynomial and thus Zariski continuous. Moreover it is surjective on the $\mathbb{C}$-points. It follows that $\pi(\Gamma)$ is the image of the Zariski-dense set $\Gamma$ under a surjective, Zariski continuous map and is thus Zariski-dense in $\mathbf{A}$.

Notice that $\pi(\Gamma)$ is an arithmetic subgroup of $\mathbf{A}$, in the sense that it is commensurable with the group $\mathbf{A}(\mathcal{O}_{\ell})$ of integer points. It follows from \cite[Lemma 2.6]{PR09} that the Vinberg field of $\pi(\Gamma)$ coincides with the field $\ell$, and thus $\ell$ (as an abstract field) is a commensurability invariant of $\pi(\Gamma)$. Moreover the ambient group of $\pi(\Gamma)$ is precisely the algebraic $\ell$-group $\mathbf{A}$, and is again a commensurability invariant of $\pi(\Gamma)$. If $\Gamma$ and $\Gamma'$ are commensurable lattices in $G$, then their projections $\pi(\Gamma)$ and $\pi(\Gamma')$ are also commensurable, from which it follows that the field $\ell$ and the $\ell$-group $\mathbf{A}$ are commensurability invariants of $\Gamma$.
\end{proof}

\begin{definition}
 Let $\Gamma<G$ be an irreducible arithmetic lattice in a connected, adjoint, semisimple Lie group $G$ without compact factors. Set $G=\mathbf{G}(\mathbb{R})^{\circ}$ for a connected, adjoint algebraic $\mathbb{R}$-group $\mathbf{G}$. The algebraic number field $\ell$ and the absolutely simple $\ell$-group $\mathbf{A}$ from Proposition \ref{prop:arithmetic-irreducible-absolutely-simple} are called, respectively, the \emph{field of definition} and the \emph{group of definition} of $\Gamma$.
\end{definition}

\begin{remark}\label{rem:totally-real-field-of-def}
It is not hard to see that the field of definition $\ell$ is totally real if and only if each $\mathbb{R}$-simple factor of $\mathbf{G}$ is also $\mathbb{C}$-simple. Indeed, if $\ell$ is totally real the groups of the form $\mathbf{A}^{\sigma}$ for $\sigma \in \mathcal{E}^{\ell}_{nc}$ are the $\mathbb{R}$-simple factors of $\mathbf{G}$ \eqref{eq:ambient-group-absolutely-simple-decomposition}, and they are all $\mathbb{C}$-simple due to the fact that $\mathbf{A}$ is absolutely simple.
Conversely, if $\ell$ has a complex embedding $\sigma:\ell\rightarrow \mathbb{C}$ the group $\mathrm{Res}_{\mathbb{C}/\mathbb{R}}\, \mathbf{A}^{\sigma}$ is an $\mathbb{R}$-simple factor of $\mathbf{G}$ which is not $\mathbb{C}$-simple. 
\end{remark}

We now turn our attention to the trace field and ambient group of an irreducible arithmetic lattice $\Gamma<G$. Let $\ell$ and $\mathbf{A}$ be respectively the field and group of definition of $\Gamma$.
We have a surjective morphism of algebraic $\mathbb{R}$-groups $p:\mathrm{Res}_{\ell/\mathbb{Q}}\, \mathbf{A} \rightarrow \mathbf{G}$ \eqref{eq:algebraic-groups-projection} which admits a minimal field of definition $k'$. We obtain a $k'$-form $\mathbf{D}$ of $\mathbf{G}$ \eqref{eq:ambient-group-absolutely-simple-decomposition}, and we may interpret $p:\mathrm{Res}_{\ell/\mathbb{Q}}\, \mathbf{A}\rightarrow \mathbf{D}$ as a morphism of algebraic $k'$-groups.

\begin{lemma}\label{prop:characterise-trace-field}
Let $\Gamma$ be an irreducible arithmetic lattice in a connected, semisimple Lie group $G$ with trivial center and no compact factors. Set $G=\mathbf{G}(\mathbb{R})^{\circ}$ for some connected, adjoint algebraic $\mathbb{R}$-group $\mathbf{G}$, and let $\ell$ and $\mathbf{A}$ be respectively the field and group of definition of $\Gamma$. Then:
\begin{enumerate}
\item the trace field $k$ of $\Gamma$ coincides with the minimal field of definition $k'$ of the morphism $p:\mathbf{L}=\mathrm{Res}_{\ell/\mathbb{Q}}\, \mathbf{A} \rightarrow \mathbf{G}$;
\item the ambient group $\mathbf{V}$ of $\Gamma$ is $k$-isomorphic to the $k$-form $\mathbf{D}$ of $\mathbf{G}$ as in \eqref{eq:ambient-group-absolutely-simple-decomposition}.
\end{enumerate}
\end{lemma}

\begin{proof}
Denote by $k$ the trace field of $\Gamma$. We begin by proving that $k\subset k'$. Let us denote by $\mathfrak{d}$ the Lie algebra of the algebraic $k'$-group $\mathbf{D}$. Since $\mathbf{D}$ is a $k'$-form of $\mathbf{G}$, we have that $\mathfrak{d}$ is a $k'$-form of the Lie algebra $\mathfrak{g}$ of $\mathbf{G}$. 

We may identify the lattice $\Gamma$ with a subgroup of $\mathbf{A}(\ell)$ commensurable with $\mathbf{A}(\mathcal{O}_{\ell})$. We then write $$\mathbf{D}=\prod_{\sigma \in \mathcal{E}_{nc}^{\ell}}\mathbf{A}^{\sigma}$$ as in \eqref{eq:ambient-group-absolutely-simple-decomposition}, and identify an element $A \in \Gamma<\mathbf{A}(\ell)$ with $$\prod_{\sigma \in \mathcal{E}_{nc}^{\ell}} A^{\sigma}\in \mathbf{D}(k').$$ It follows that $\Gamma$ is identified with a subgroup of $\mathbf{D}(k')$ and thus the Lie algebra $\mathfrak{d}$ of $\mathbf{D}$ is invariant under the adjoint action of $\Gamma$. This means that $k'$ is a field of definition for $\Gamma<\mathbf{G}$. Since $k$ is the minimal field of definition for $\Gamma < \mathbf{G}$, we see that $k \subset k'$. 

For the opposite inclusion, let $\chi_\mathbf{A}=\mathrm{tr}(\mathrm{Ad}_{\mathbf{A}})$ be the adjoint character of $\mathbf{A}$. This is a regular function on the $\ell$-defined algebraic variety $\mathbf{A}$. Given $\sigma \in \mathcal{E}^{\ell}$ we denote by $\mathrm{tr}(\mathrm{Ad}_{\mathbf{A}^{\sigma}})$ the corresponding adjoint character on the group $\mathbf{A}^{\sigma}$. For a subset $J \subset \mathcal{E}^{\ell}$ we define the function $$ F_J =\sum_{\sigma \in J}\mathrm{tr}(\mathrm{Ad}_{\mathbf{A}^{\sigma}})$$ and we interpret it as a regular function on the algebraic  $\overline{\ell}$-variety $\prod_{\sigma \in \mathcal{E}^{\ell}}\mathbf{A}^{\sigma}$ obtained from the algebraic $\mathbb{Q}$-variety $\mathbf{L}=\mathrm{Res}_{\ell/\mathbb{Q}}\, \mathbf{A}$ via extension of scalars to the Galois closure $\overline{\ell}$ of $\ell/\mathbb{Q}$. We also set $F=F_{\mathcal{E}^{\ell}_{nc}}$. Clearly for every $\gamma \in \Gamma<\mathbf{L}(\mathbb{Q})$ we have that $F(\gamma)=\mathrm{tr}(\mathrm{Ad}_G(\gamma))\in k.$

 For  $\eta\in\mathrm{Gal}({\overline{\ell}}/k)$ denote by $F^{\eta}=\eta\circ F\circ \eta^{-1}$ the conjugate of $F$ by the automorphism $\eta$.
For every $\gamma\in\Gamma<\mathbf{L}(\mathbb{Q})$ we obtain

\begin{equation}\label{eq:equality-on-lattice} F(\gamma)=\eta(F(\gamma))=F^{\eta}(\gamma)= \sum_{\sigma \in \mathcal{E}^{\ell}_{nc}}\mathrm{tr}(\mathrm{Ad}_{\mathbf{A}^{{\eta \circ\sigma}}}(\gamma))=F_{\eta(\mathcal{E}^{\ell}_{nc})}(\gamma).\end{equation}

 Since $\Gamma$ is Zariski-dense in $\mathbf{L}$ and the equality $F=F_{\eta(\mathcal{E}^{\ell}_{nc})}$ holds on every element of $\Gamma$, $F$ equals 
 $F_{\eta(\mathcal{E}^{\ell}_{nc})}$ as an $\overline{\ell}$-regular function.

We claim that this forces the equality $\eta(\mathcal{E}^{\ell}_{nc})=\mathcal{E}^{\ell}_{nc}.$ Arguing by contradiction, assume that there exists $\rho \in \mathcal{E}^{\ell}_{nc}\setminus \eta(\mathcal{E}^{\ell}_{nc})$. Consider the inclusion map $$i:\mathbf{A}^{\rho}\rightarrow \prod_{\sigma \in \mathcal{E}^{\ell}}\mathbf{A}^{\sigma}.$$ 
If $d$ denotes the dimension of the Lie algebra of $\mathbf{A}$, we obtain
$$F\circ i = \mathrm{tr(\mathrm{Ad}_{\mathbf{A}^{\rho}})}+(|\mathcal{E}^{\ell}_{nc}|-1)\cdot d,$$ while
$$F_{\eta(\mathcal{E}^{\ell}_{nc})}\circ i=|\mathcal{E}^{\ell}_{nc}|\cdot d.$$ Then the equality $F=F_{\eta(\mathcal{E}^{\ell}_{nc})}$ forces $\mathrm{tr}(\mathrm{Ad}_{\mathbf{A}^{\rho}})$ to be constant and equal to $d$. However a nontrivial semisimple Lie group has non-constant adjoint character, resulting in a contradiction.

This proves that $\mathcal{E}^{\ell}_{nc}$ is invariant under the action of $\mathrm{Gal}(\overline{\ell}/k)$, therefore $\mathrm{Gal}(\overline{\ell}/k)<\mathrm{Gal}(\overline{\ell}/k')$ and by the Galois correspondence $k'\subset k$.

Finally, we prove that $\mathbf{V}$ is $k$-isomorphic to $\mathbf{D}$. Both groups $\mathbf{V}$ and $\mathbf{D}$ are $\mathbb{R}$-isomorphic to the real algebraic group $\mathbf{G}$. Moreover the group $\Gamma$ is realized as a subgroup of both $\mathbf{V}(k)$ and $\mathbf{D}(k)$. Let us specify an $\mathbb{R}$-isomorphism $\phi:\mathbf{D}\rightarrow \mathbf{V}$ such that $\phi(\gamma)=\gamma$ for every $\gamma \in \Gamma$.  Since the Zariski-dense group $\Gamma$ sits in the $k$-points of both groups, it follows that $\phi$ is equivariant with respect to the action of $\mathrm{Gal}(\mathbb{C}/k)$ on $\mathbf{V}$ and $\mathbf{D}$,  and is thus defined over $k$.
\end{proof}

\begin{remark}\label{rem:invariants-in-the-general-case}
Up to this point we have introduced the field of definition $\ell$, the trace field $k$, the group of definition $\mathbf{A}$ and the ambient group $\mathbf{V}$ only for irreducible arithmetic lattices in connected, adjoint semisimple Lie groups with no compact factors. If $\Gamma$ is an irreducible arithmetic lattice in a Lie group $G$ with no compact factors, we first reduce to the connected case by considering the finite index sublattice $\Gamma^{\circ}=\Gamma \cap G^{\circ}$. We then reduce to the adjoint case by considering the projection $\overline{\Gamma^{\circ}}$ of $\Gamma^{\circ}$ to the adjoint group $\overline{G^{\circ}}$ of $G^{\circ}$, and define the field of definition, the trace field, the group of definition and the ambient group of $\Gamma$ as those of $\overline{\Gamma^{\circ}}$. Notice that the group of definition and the ambient group are always, by this definition, connected adjoint algebraic groups.
\end{remark}

\begin{remark}\label{rem:absolutely-simple-case}
If $\Gamma<\mathbf{G}(\mathbb{R})^{\circ}$ is an arithmetic lattice with $\mathbf{G}$ an absolutely simple group, then $\Gamma$ is irreducible and moreover the decomposition \eqref{eq:ambient-group-absolutely-simple-decomposition} of the ambient group $\mathbf{V}$ consists of a single factor (equivalently the set $\mathcal{E}_{nc}^{\ell}$ consists of a single real embedding $\sigma_0:\ell \rightarrow \mathbb{R}$). In this case we may identify the (totally real) field of definition $\ell$ with its image under $\sigma_0$, which by Lemma \ref{prop:characterise-trace-field} coincides with the trace field $k$. We can also identify the group of definition $\mathbf{A}$ with $\mathbf{A}^{\sigma_0}=\mathbf{V}$.

Therefore in this setting we obtain that the field of definition $\ell$ and the trace field $k$ coincide, in agreement with \cite[Lemma 2.6]{PR09}. Moreover, the group of definition $\mathbf{A}$ coincides with the ambient group $\mathbf{V}$.
\end{remark}

\begin{remark}\label{rem:trace-field-reducible-case}
If $G=\mathbf{G}(\mathbb{R})^{\circ}$ is an adjoint, semisimple Lie group of non-compact type and $\Gamma<G$ is an arithmetic lattice then we may assume that $G$ admits a direct product decomposition $G=G_1\times\dots \times G_r$ and $\Gamma$ is commensurable with $\Gamma_1 \times\dots\times \Gamma_r$ with $\Gamma_i<G_i$ irreducible and arithmetic.

Each irreducible factor $\Gamma_i$, $i=1\dots r$, has its associated field of definition $\ell_i$ and trace field $k_i$, as well as its group of definition $\mathbf{A}_i$ and ambient group $\mathbf{V}_i$. It is clear that
\begin{itemize}
\item The algebraic $\mathbb{Q}$-group $$\mathbf{L}=\prod_{i=1}^{r}\mathrm{Res}_{\ell_i/\mathbb{Q}}\,\mathbf{A}_i$$ has the property that $\mathbf{L}(\mathbb{R})^{\circ}$ surjects onto the group $G$ with compact kernel, and $\Gamma$ is commensurable with the image of $\mathbf{L}(\mathbb{Z})$;
\item The $\mathbb{Q}$-simple factors of $\mathbf{L}$ are the groups of the form $\mathrm{Res}_{\ell_i/\mathbb{Q}}\,\mathbf{A}_i$, $i=1\dots r$, and are therefore in one-to-one correspondence with the irreducible factors  $\Gamma_i<G_i$;
\item the trace field of $\Gamma$ is the compositum $k=k_1\cdot \ldots \cdot k_r\subset \mathbb{R}$ of the trace fields of the irreducible factors;
\item the ambient group $\mathbf{V}$ of $\Gamma$ is the direct product $\mathbf{V}_1\times \dots\times \mathbf{V}_r$ (now seen as algebraic groups over the trace field $k$).

\end{itemize}
\end{remark}

\section{The arithmetic structure of totally geodesic subspaces}\label{sec:arith-geodesic-subspaces}

\subsection{Rational subgroups and geodesic subspaces}\label{sec:rational-subgroups}
Throughout this section $\Gamma$ is an arithmetic lattice in a connected, semisimple algebraic Lie group $G$ with trivial center and no compact factors, and $X$ is a symmetric space of non-compact type such that $\mathrm{Isom}(X)^{\circ}=G$.

According to Definition \ref{def:arithmetic-lattice}, we are given a connected, adjoint, semisimple algebraic $\mathbb{Q}$-group $\mathbf{L}$ and a surjective morphism with compact kernel $p:\mathbf{L}(\mathbb{R})^{\circ}\rightarrow G$ such that $\Gamma$ is commensurable with $p(\mathbf{L}(\mathbb{Z})\cap \mathbf{L}(\mathbb{R})^{\circ})$. 
The trace field of $\Gamma<G$ is denoted by $k$ and the ambient group is denoted by $\mathbf{V}$. The projection map $p$ is induced by a surjective morphism of real algebraic groups $p:\mathbf{L}\rightarrow \mathbf{V}$, the group $G=\mathbf{V}(\mathbb{R})^{\circ}$ is the quotient of $\mathbf{L}(\mathbb{R})^{\circ}$ by its maximal compact normal subgroup, and $\Gamma<\mathbf{V}(k)$.

We begin by showing that semisimple $\mathbb{Q}$-subgroups of $\mathbf{L}$ correspond to finite-volume totally geodesic subspaces in $\Gamma\backslash X$.

\begin{proposition}\label{prop:Q-subgroup-to-geodesic-subspace-2}
Let $\mathbf{N}$ be a connected, $\mathbb{Q}$-defined, semisimple subgroup of $\mathbf{L}$. 

\begin{enumerate}
\item The image of $\mathbf{N}(\mathbb{R})^{\circ}$ in $G$ acts on $X$ with a totally geodesic orbit $Y\subset X$, and the group $H=\mathrm{Isom}(Y)^{\circ}$ is isomorphic to the quotient of $\mathbf{N}(\mathbb{R})^{\circ}$ by its maximal compact normal subgroup. 
\item\label{item-2} The totally geodesic subspace $Y\subset X$ projects to an arithmetic, finite-volume, totally geodesic subspace $N=\Lambda \backslash Y \subset \Gamma \backslash X=M$. 
\end{enumerate}
\end{proposition}

\begin{proof}
Denote by $\mathbf{S}=p(\mathbf{N})$ the image of $\mathbf{N}$ inside the ambient group $\mathbf{V}$ of $\Gamma$. We have that $\mathbf{S}(\mathbb{R})^{\circ}$ is a connected, semisimple closed subgroup of $G=\mathbf{V}(\mathbb{R})^{\circ}$. By the Karpelevich--Mostow Theorem \ref{teo:Karpelevich}  the group $\mathbf{S}(\mathbb{R})^{\circ}$ acts on $X$ with a totally geodesic orbit $Y$ (defined up to parallelism), and we obtain the inclusions $T<\mathbf{S}(\mathbb{R})^{\circ}<S^{\circ}$, where $T$ is the group of transvections along $Y\subset X$ and $S$ is the stabilizer of $Y$ in $\mathrm{Isom}(X)^{\circ}$.

We now consider the map
\begin{equation}\label{eq:Q-morphism-to-isometry-group-subspace-3}\phi:\mathbf{N}(\mathbb{R})^{\circ}\xrightarrow{p} \mathbf{S}(\mathbb{R})^{\circ}\xrightarrow{\pi}H=\mathrm{Isom}(Y)^{\circ}, \end{equation}
where $p$ is the restriction of the projection map $p:\mathbf{L}(\mathbb{R})^{\circ}\rightarrow G$ and $\pi$ is the quotient by the maximal compact normal subgroup of $\mathbf{S}(\mathbb{R})^{\circ}$. 

The kernel of $\phi:\mathbf{N}(\mathbb{R})^{\circ}\rightarrow H$ is clearly compact, since the kernels of both $p$ and $\pi$ are.
Moreover, both maps $p:\mathbf{N}(\mathbb{R})^{\circ}\rightarrow \mathbf{S}(\mathbb{R})^{\circ}$ and $\pi:\mathbf{S}(\mathbb{R})^{\circ}\rightarrow H$ are surjective, and therefore $\phi$ is surjective. This implies that $H$ is isomorphic to the quotient of $\mathbf{N}(\mathbb{R})^{\circ}$ by the compact kernel of $\phi$.  
Since $H$ is the identity component of the isometry group of a symmetric space of non-compact type, it has no non-trivial compact normal subgroups and therefore $\mathrm{ker}(\phi)$ is the maximal compact normal subgroup of $\mathbf{N}(\mathbb{R})^{\circ}$.

If $\Gamma< G$ is commensurable with $p(\mathbf{L}(\mathbb{Z})\cap \mathbf{L}(\mathbb{R})^{\circ})$, then up to passing to a finite-index subgroup of $\Gamma$, we may assume that there exists a group $\widehat{\Gamma}$ of finite index in $\mathbf{L}(\mathbb{Z})\cap \mathbf{L}(\mathbb{R})^{\circ}$ and that the map $p$ induces an isomorphism between $\widehat{\Gamma}$ and $\Gamma$. The group $\widehat{\Gamma} \cap \mathbf{N}(\mathbb{R})^{\circ}$ is then a finite-index subgroup of $\mathbf{N}(\mathbb{Z})\cap \mathbf{N}(\mathbb{R})^{\circ}$. The map $\phi:\mathbf{N}(\mathbb{R})^{\circ} \rightarrow H$ in \eqref{eq:Q-morphism-to-isometry-group-subspace-3} is surjective and has compact kernel, and this implies that the image $\Lambda$ of $\widehat{\Gamma}\cap \mathbf{N}(\mathbb{R})^{\circ}$ is an arithmetic lattice in $H=\mathrm{Isom}(Y)^{\circ}$.
\end{proof}

\begin{remark}\label{rem:morphism-to-immersion}
In fact it is sufficient to exhibit a semisimple $\mathbb{Q}$-defined subgroup $\mathbf{N}<\mathbf{L}$ to construct geodesic immersions, in the sense that an appropriate choice of an arithmetic lattice $\Lambda$ in the commensurability class determined by $\mathbf{N}$ will automatically supply an arithmetic lattice $\Gamma$ in the commensurability class determined by $\mathbf{L}$, together with a geodesic immersion $N=\Lambda \backslash Y \subset \Gamma \backslash X=M$. 

Indeed, denoting by $\overline{\mathbf{N}}$ the adjoint group of $\mathbf{N}$, if $\Lambda<\overline{\mathbf{N}}(\mathbb{Q})$ is an arithmetic lattice then there exists a finite-index subgroup $\Lambda'$ of $\Lambda$ that lies in the image of the map $\mathbf{N}(\mathbb{Q}) \rightarrow \overline{\mathbf{N}}(\mathbb{Q}).$

Denote by $\widehat{\Lambda}<\mathbf{N}(\mathbb{Q})$ the preimage of $\Lambda'$ in $\mathbf{N}(\mathbb{Q})$.  By \cite[Proposition 2.1]{KRS18} there exists an arithmetic group $\Gamma<\mathbf{L}(\mathbb{Q})$ such that $\widehat{\Lambda}<\Gamma$. Applying Proposition \ref{prop:Q-subgroup-to-geodesic-subspace-2} yields the desired geodesic immersion. 
\end{remark}

Conversely, we now show that any finite-volume totally geodesic subspace in $M=\Gamma \backslash X$ corresponds to a semisimple $\mathbb{Q}$-group $\mathbf{N}<\mathbf{L}$ as in Proposition \ref{prop:Q-subgroup-to-geodesic-subspace-2}.

\begin{proposition}\label{prop:geodesic-subspace-to-Q-subgroup-2}
Let $M=\Gamma\backslash X$ be an arithmetic, locally symmetric space of non-compact type. Let $N=\Lambda \backslash Y \subset M$ be a totally geodesic, finite-volume, locally symmetric subspace of non-compact type. There exists a connected, semisimple $\mathbb{Q}$-subgroup $\mathbf{N}<\mathbf{L}$ such that the image of $\mathbf{N}(\mathbb{R})^{\circ}$ in $G=\mathrm{Isom}(X)^{\circ}$ acts on $X$ with totally geodesic orbit equal to $Y$.
\end{proposition}

\begin{proof}
Consider the projection map
\begin{equation}\label{eq:projection-map-ambient-group-2}
p:\mathbf{L}(\mathbb{R})^{\circ}\rightarrow G.\end{equation}
 Up to passing to a finite-index subgroup of $\Gamma$, we may assume that there exists a group $\widehat{\Gamma}$ of finite index in $\mathbf{L}(\mathbb{Z})\cap \mathbf{L}(\mathbb{R})^{\circ}$ and that the map $p$ induces an isomorphism between $\widehat{\Gamma}$ and $\Gamma$.

Let $\widehat{\Gamma}_Y=p^{-1}(\Gamma \cap S^{\circ})\subset \widehat{\Gamma}$ be the subgroup of $\widehat{\Gamma}$ that corresponds to $\Gamma_Y = \Gamma \cap S^{\circ}$. Denote by $\widehat{\mathbf{N}}<\mathbf{L}$ the identity component of the real Zariski closure of $\widehat{\Gamma}_Y$. Then $\widehat{\mathbf{N}}$ is a connected $\mathbb{Q}$-subgroup of $\mathbf{L}$, since it is defined as the identity component of the Zariski closure of a subgroup of $\mathbf{L}(\mathbb{Z})$.

Let us denote by $k$ the trace field of $\Gamma$ and by $\mathbf{V}$ its ambient group, so that $G=\mathbf{V}(\mathbb{R})^{\circ}$ and $\Gamma<\mathbf{V}(k)$.
We consider the $k$-group $\widehat{\mathbf{S}}=p(\widehat{\mathbf{N}})< \mathbf{V}$, and notice that this group is the identity component (in the algebraic groups sense) of the Zariski closure of $\Gamma_Y= p(\widehat{\Gamma}_Y)=\Gamma \cap S^{\circ}<\mathbf{V}(k)$. Indeed, since the map $p$ is Zariski-continuous we have that $\widehat{\mathbf{S}}$ is contained in the identity component of the Zariski closure of $\Gamma_Y$. The opposite inclusion follows from the fact that the image of a connected algebraic group under a morphism is a connected algebraic group, and is therefore Zariski-closed \cite[Corollary 1.4]{Borel-linalg}. Since the full stabilizer $S$ is Zariski-closed in $G$, we also see that $\widehat{\mathbf{S}}(\mathbb{R})^{\circ}<S^{\circ}$.

Denote by $\mathbf{W}$ the ambient group of the lattice $\Lambda<H=\mathrm{Isom}(Y)^{\circ}$, so that $H=\mathbf{W}(\mathbb{R})^{\circ}$.
Set $\Gamma^0_Y=\Gamma \cap \widehat{\mathbf{S}}(\mathbb{R})^{\circ}$. This is a finite index subgroup of $\Gamma_Y$, which implies that its image in $\mathrm{Isom}(Y)^{\circ}=H$ is a lattice and is therefore Zariski dense in $\mathbf{W}$ by Borel's Density Theorem \ref{teo:Borel-density}.
This implies that the composition
\begin{equation}\label{eq:Q-morphism-to-isometry-group-subspace}\phi:\widehat{\mathbf{N}}(\mathbb{R})^{\circ}\xrightarrow{p} \widehat{\mathbf{S}}(\mathbb{R})^{\circ}\xrightarrow{\pi}H\end{equation} 
is surjective, and
is obtained from a sequence $\phi:\widehat{\mathbf{N}}\xrightarrow{p} \widehat{\mathbf{S}}\xrightarrow{\pi}\mathbf{W}$ of surjective morphisms of real algebraic groups via restriction  to the identity components of the groups of real points. Let us denote by $\mathbf{K}$ the kernel of $\phi$, seen as a real algebraic group.

The kernel of $\phi:\widehat{\mathbf{N}}(\mathbb{R})^{\circ}\rightarrow H$ is compact by the same argument as in the proof of Proposition \ref{prop:Q-subgroup-to-geodesic-subspace-2}, which implies that $\mathbf{K}(\mathbb{R})$ is compact and therefore the unipotent radical of $\mathbf{K}$ is trivial. 
Since $\mathbf{W}$ is semisimple, its unipotent radical is trivial, therefore the unipotent radical of $\widehat{\mathbf{N}}$ is contained in $\mathbf{K}$ and is therefore trivial, i.e.\ $\widehat{\mathbf{N}}$ is a reductive algebraic group.

It follows by \cite[Theorem 2.4]{PR-book} that $\widehat{\mathbf{N}}$ is an almost direct product of its radical $\mathbf{Z}$ (which is defined over $\mathbb{Q}$, and coincides with the identity component of its center) and its commutator subgroup $\mathbf{N}=[\widehat{\mathbf{N}},\widehat{\mathbf{N}}]$, which is $\mathbb{Q}$-defined and semisimple.

Since the group $\mathbf{W}$ is semisimple its radical is trivial, the morphism $\phi:\widehat{\mathbf{N}}\rightarrow \mathbf{W}$ is trivial on $\mathbf{Z}$, and thus it restricts to a surjective morphism $\phi:\mathbf{N}\rightarrow \mathbf{W}$. 

Set $\mathbf{S}=p(\mathbf{N})<\mathbf{V}$. It is obvious that $\mathbf{S}$ is semisimple, since it is the image of a semisimple group under a morphism of algebraic $\mathbb{R}$-groups. We have that $\pi: \mathbf{S}(\mathbb{R})^{\circ}\rightarrow H$ is surjective, and thus $\mathbf{S}(\mathbb{R})^{\circ}$ acts on $X$ with totally geodesic orbit equal to $Y$.
\end{proof}

\begin{definition}\label{def:rational-stabilisers}
Let $M=\Gamma\backslash X$ be an arithmetic, locally symmetric space of non-compact type and $N=\Lambda \backslash Y \subset M$ a totally geodesic, finite-volume, locally symmetric subspace of non-compact type. The algebraic $\mathbb{Q}$-groups $\widehat{\mathbf{N}}$ and $\mathbf{N}$ constructed in the proof of Proposition \ref{prop:geodesic-subspace-to-Q-subgroup-2} are called, respectively the \emph{reductive rational stabiliser} and the \emph{semisimple rational stabiliser} of the geodesic sublattice $\Lambda$.
\end{definition}

We now apply Propositions \ref{prop:Q-subgroup-to-geodesic-subspace-2} and \ref{prop:geodesic-subspace-to-Q-subgroup-2} to prove that arithmeticity is inherited by totally geodesic subspaces.

\begin{theorem}\label{teo:subspaces-arithmetic-2}
Let $M=\Gamma\backslash X$ be an arithmetic, locally symmetric space of non-compact type and $N=\Lambda \backslash Y \subset M$ a totally geodesic, finite-volume, locally symmetric subspace of non-compact type. Then the lattice $\Lambda$ is arithmetic. 
\end{theorem}

\begin{proof}
Let $\mathbf{N}<\mathbf{L}$ be the semisimple rational stabiliser of the lattice  $\Lambda$.  By Proposition~\ref{prop:geodesic-subspace-to-Q-subgroup-2} the image of $\mathbf{N}(\mathbb{R})^{\circ}$ in $G=\mathrm{Isom}(X)^{\circ}$ acts on $X$ with totally geodesic orbit $Y \subset X$.

Since the lattice $\Gamma$ is arithmetic, it is commensurable with the image of  the group $\mathbf{L}(\mathbb{Z})$ under the map $p:\mathbf{L}\rightarrow \mathbf{V}$. By Proposition \ref{prop:Q-subgroup-to-geodesic-subspace-2} the lattice $\Lambda$ is arithmetic, and $N=\Lambda\backslash Y$ is an arithmetic totally geodesic subspace of $M$.
\end{proof}

In essence, Propositions \ref{prop:Q-subgroup-to-geodesic-subspace-2} and \ref{prop:geodesic-subspace-to-Q-subgroup-2}, together with Remark \ref{rem:morphism-to-immersion} give a correspondence between commensurability classes of totally geodesic immersions $N=\Lambda \backslash Y \subset \Gamma \backslash X=M$ and semisimple $\mathbb{Q}$-subgroups of the semisimple $\mathbb{Q}$-group $\mathbf{L}$ which defines the arithmetic structure of the lattice $\Gamma$.

 \subsection{Rational morphisms and Galois patterns}\label{sec:rational-morphisms}

In this section we show how one can associate to any morphism $\mu:\mathbf{N}\rightarrow \mathbf{L}$ of semisimple $\mathbb{Q}$-groups a $\mathrm{Gal}(\overline{\mathbb{Q}}/\mathbb{Q})$-invariant collection of morphisms from the absolutely almost simple factors of the corresponding universal covers. This type of analysis will enable us to construct totally geodesic immersions between finite-volume locally symmetric spaces and control their geometric properties.

A $\mathbb{Q}$-morphism $\mu:\mathbf{N}\rightarrow \mathbf{L}$ lifts to a $\mathbb{Q}$-morphism $\widetilde{\mu}:\widetilde{\mathbf{N}}\rightarrow\widetilde{\mathbf{L}}$ from the universal cover $\widetilde{\mathbf{N}}$ of $\mathbf{N}$ into the universal cover $\widetilde{\mathbf{L}}$ of $\mathbf{L}$. The morphism $\widetilde{\mu}$ maps the kernel of the isogeny $\widetilde{\mathbf{N}}\rightarrow \mathbf{N}$ into the kernel of the isogeny $\widetilde{\mathbf{L}}\rightarrow \mathbf{L}$. 
Conversely, any $\mathbb{Q}$-morphism $\widetilde{\mu}:\widetilde{\mathbf{N}}\rightarrow\widetilde{\mathbf{L}}$ that maps the kernel of $\widetilde{\mathbf{N}}\rightarrow \mathbf{N}$ into the kernel of $\widetilde{\mathbf{L}}\rightarrow \mathbf{L}$ descends to a morphism $\mu:\mathbf{N}\rightarrow \mathbf{L}$. 

We may therefore assume that $\mathbf{N}$ and $\mathbf{L}$ are simply connected algebraic $\mathbb{Q}$-groups.
We now consider the decompositions of $\mathbf{N}$ and $\mathbf{L}$ as a direct product of (simply connected) almost $\mathbb{Q}$-simple factors:
\begin{equation}\label{eq:R-into-L-Q-simple-factors}
\mathbf{L}=\prod_{k=1}^r{\mathbf{L}}_k,\; \mathbf{N}=\prod_{j=1}^s{\mathbf{N}}_j.
\end{equation}

We now decompose $\mu$ along the almost $\mathbb{Q}$-simple factors of the decomposition \ref{eq:R-into-L-Q-simple-factors}. For $j=1\dots s$, let us denote by $i_j:\mathbf{N}_j\rightarrow \mathbf{N}$ the natural inclusion maps of the almost $\mathbb{Q}$-simple factors of $\mathbf{N}$. Similarly, for $k=1,\dots,r$,  we denote by $p_k:\mathbf{L}\rightarrow \mathbf{L}_k$ the projection maps onto the $\mathbb{Q}$-simple factors of $\mathbf{L}$.

For each $j=1,\dots,s$, $k=1,\dots,r$, we obtain a $\mathbb{Q}$-defined map
 $$\mu_{j,k}=p_{k} \circ \mu \circ i_{j}:\mathbf{N}_j\rightarrow \mathbf{L}_k.$$ 
Notice that for every $k\in \{1,\dots,r\}$ and every $j_1\neq j_2 \in \{1,\dots,s\}$ the images in $\mathbf{L}_k$ of the morphisms $\mu_{j_1,k}$ and $\mu_{j_2,k}$ commute.
Conversely, the choice of a collection of $\mathbb{Q}$-morphisms $\mu_{j,k}:\mathbf{N}_j \rightarrow \mathbf{L}_k$ for $j=1,\dots,s$, $k=1,\dots,r$ such that $\mu_{j_1,k}(\mathbf{N}_{j_1})$ commutes with $\mu_{j_2,k}(\mathbf{N}_{j_2})$ for every $j_1 \neq j_2 \in \{1,\dots,s\}$ and every $k \in \{1,\dots,r\}$ defines a unique $\mathbb{Q}$-morphism $\mu:\mathbf{N}\rightarrow \mathbf{L}$ via the rule $p_k\circ \mu\circ i_j=\mu_{j,k}$.

Therefore, we are left with the task of understanding the structure of $\mathbb{Q}$-morphisms of simply connected, almost $\mathbb{Q}$-simple groups. So, let us now assume that $\mu:\mathbf{N} \rightarrow \mathbf{L}$ is such  a morphism.
We may write  
\begin{equation}\label{eq:R-into-L-Q-simple-factors-as-res-of-scalars}
\mathbf{L}=\mathrm{Res}_{\ell/\mathbb{Q}}\,\mathbf{A},\;\mathbf{N}=\mathrm{Res}_{L/\mathbb{Q}}\,\mathbf{B},
\end{equation}
where $\ell$ and $L$ are abstract algebraic number fields, $\mathbf{A}$ is an absolutely almost simple $\ell$-group  and $\mathbf{B}$ is an absolutely almost simple $L$-group.

The absolute Galois group $\mathcal{G}=\mathrm{Gal}(\overline{\mathbb{Q}}/\mathbb{Q})$ naturally acts via post-compositions on the sets $\mathcal{E}^{L}$ and $\mathcal{E}^{\ell}$ of embeddings of the fields $L$ and $\ell$, and therefore it acts naturally on the factors of the decompositions as a direct product of absolutely almost simple factors 
\begin{equation}\label{eq:R-into-L-absolutely-simple-factors}
\mathbf{L}=\prod_{\sigma \in \mathcal{E}^{\ell}}\mathbf{A}^{\sigma},\; \mathbf{N}=\prod_{\tau \in\mathcal{E}^{L}}\mathbf{B}^{\tau}.
\end{equation}
The action of $\mathcal{G}$ on $\mathcal{E}^{L} \times\mathcal{E}^{\ell}$ is obviously not faithful. Its kernel is given by $\mathrm{Gal}(\overline{\Q}/\overline{L\ell})$, where $\overline{L\ell}$ denotes the compositum of the Galois closures of $L$ and $\ell$. It follows that the $\mathcal{G}$-action descends to a faithful action of $\mathrm{Gal}(\overline{L\ell}/\mathbb{Q})$ on $\mathcal{E}^{L} \times\mathcal{E}^{\ell}$.

For $\tau \in \mathcal{E}^{L}$, let us denote by $i_{\tau}:\mathbf{B}^{\tau}\rightarrow \mathbf{N}$ the natural inclusion map. Similarly, for $\sigma \in \mathcal{E}^{\ell}$ we denote by $p_{\sigma}:\mathbf{L}\rightarrow \mathbf{A}^{\sigma}$ the natural projection map.

For a pair $(\tau,\sigma) \in \mathcal{E}^L\times \mathcal{E}^{\ell}$ we consider the map 
\begin{equation}\label{eq:morphism-restriction-absolutely-simple-factors}\mu_{\tau,\sigma}=p_{\sigma} \circ \mu \circ i_{\tau}:\mathbf{B}^{\tau}\rightarrow \mathbf{A}^{\sigma},\end{equation} which is defined over the compositum $\overline{L\ell}$ of the Galois closures of the fields $\tau(L)$ and $\sigma(\ell)$.

Since the morphism $\mu:\mathbf{N} \rightarrow \mathbf{L}$ 
is $\mathbb{Q}$-defined, it commutes with the action of $\mathcal{G}$. This translates to the fact that the collection of morphisms in \eqref{eq:morphism-restriction-absolutely-simple-factors} is equivariant under the action of $\mathcal{G}$. More precisely, given an $\overline{L\ell}$-morphism $\mu_{\tau,\sigma}:\mathbf{B}^{\tau}\rightarrow \mathbf{A}^{\sigma}$ and $\eta \in \mathcal{G}$, there is a natural $\overline{L\ell}$-defined morphism $$\mu_{\tau,\sigma}^{\eta}:\mathbf{B}^{\eta\circ\tau}\rightarrow \mathbf{A}^{\eta \circ\sigma}$$ obtained by conjugating via $\eta:\overline{\mathbb{Q}}\rightarrow \overline{\mathbb{Q}}$ the polynomial expression for $\mu_{\tau,\sigma}$. The $\mathcal{G}$-equivariance of the morphisms $\mu_{\tau,\sigma}$ translates to the condition
\begin{equation}\label{eq:Galois-group-invariance}
\mu_{\eta\circ\tau,\eta\circ\sigma}=\mu_{\tau,\sigma}^{\eta} 
\end{equation} for all $(\tau,\sigma)\in \mathcal{E}^{L} \times \mathcal{E}^{\ell}$ and $\eta \in \mathcal{G}$. Moreover, for every $\sigma \in \mathcal{E}^{\ell}$ and any $\tau_1 \neq \tau_2 \in \mathcal{E}^{L}$, we have that $\mu_{\tau_1,\sigma}(\mathbf{B}^{\tau_1})$ commutes with $\mu_{\tau_2,\sigma}(\mathbf{B}^{\tau_2})$.

Conversely, given a $\mathcal{G}$-equivariant collection of $\overline{L\ell}$-morphisms $\mu_{\tau,\sigma}:\mathbf{B}^{\tau}\rightarrow\mathbf{A}^{\sigma}$, such that $\mu_{\tau_i,\sigma}(\mathbf{B}^{\tau_i})$ commutes with $\mu_{\tau_j,\sigma}(\mathbf{B}^{\tau_j})$ for every $\sigma \in \mathcal{E}^{\ell}$ and any $\tau_i \neq \tau_j \in \mathcal{E}^{L}$,  there is a unique $\mathbb{Q}$-morphism $\mu:\mathbf{N}\rightarrow \mathbf{L}$ which satisfies \eqref{eq:morphism-restriction-absolutely-simple-factors}.

Therefore in order to specify a morphism $\mu:\mathbf{N}\rightarrow \mathbf{L}$ of simply connected, almost $\mathbb{Q}$-simple algebraic $\mathbb{Q}$-groups it is sufficient to:
\begin{enumerate}
\item View $\mathbf{L}$ and $\mathbf{N}$ as groups obtained via restriction of scalars from absolutely almost simple groups $\mathbf{A}$ and $\mathbf{B}$ defined over fields $\ell$ and $L$ respectively;
\item Compute the Galois action of $\mathcal{G}=\mathrm{Gal}(\overline{\mathbb{Q}}/\mathbb{Q})$ on $\mathcal{E}^{L}\times \mathcal{E}^{\ell}$ and, for each orbit, choose a representative $(\tau,\sigma)$. Since the group $\mathcal{G}$ acts transitively on $\mathcal{E}^{\ell}$, it is possible to choose a list of representatives of the form $(\tau_i,\sigma_0)$, $i=1,\dots, s$, i.e. we can fix one $\sigma_0\in \mathcal{E}^{\ell}$ as the second factor of our list of representatives;
\item For each orbit and each chosen representative $(\tau_i,\sigma_0)$, define a $\tau_i(L)\sigma_0(\ell)$-morphism $\mu_{\tau_i,\sigma_0}:\mathbf{B}^{\tau_i} \rightarrow \mathbf{A}^{\sigma_0}$ in such a way that, for every distinct $\tau,\rho \in \mathcal{E}^{L}$, $\mu_{\tau,\sigma_0}(\mathbf{B}^{\tau})$ commutes with $\mu_{\rho,\sigma_0}(\mathbf{B}^{\rho})$.
\end{enumerate}
The morphisms $\mu_{\tau,\sigma}$ are then defined on the other absolutely almost simple factors by ``push-forward'' via the $\mathcal{G}$-action, and this collection of morphisms defines the $\mathbb{Q}$-morphism $\mu:\mathbf{N}\rightarrow \mathbf{L}$ via \eqref{eq:morphism-restriction-absolutely-simple-factors}.

For each $\tau \in \mathcal{E}^{L}$ and $\sigma \in \mathcal{E}^{\ell}$, the kernel of $\mu_{\tau,\sigma}$ is a normal subgroup of the almost simple group $\mathbf{B}^{\tau}$, and as such there are only two mutually exclusive possibilities:
\begin{enumerate}
\item the morphism $\mu_{\tau,\sigma}$ is trivial;
\item the kernel of $\mu_{\tau,\sigma}$ is finite, and $\mathbf{B}^{\tau}$ is isogenous to its image.
\end{enumerate}
Motivated by this fact, we give the following definition:
\begin{definition}\label{def:Galois-pattern}
Let $\mu:\mathbf{N}\rightarrow \mathbf{L}$ be a morphism of simply connected almost $\mathbb{Q}$-simple groups. Assume that $\mathbf{L}=\mathrm{Res}_{\ell/\mathbb{Q}}\,\mathbf{A},\;\mathbf{N}=\mathrm{Res}_{L/\mathbb{Q}}\,\mathbf{B}$ and consider the associated collection of morphisms $\mu_{\tau,\sigma}:\mathbf{B}^{\tau}\rightarrow \mathbf{A}^{\sigma}$ between their absolutely simple factors as in \eqref{eq:morphism-restriction-absolutely-simple-factors}.
The \emph{Galois pattern} of $\mu$  is the set $\mathcal{P} \subset \mathcal{E}^{L} \times \mathcal{E}^{\ell}$ defined via the rule
$$
(\tau,\sigma) \in \mathcal{P} \Leftrightarrow \mu_{\tau,\sigma} \textrm{ is an isogeny onto its image}.
$$    
For an arbitrary morphism $\mu:\mathbf{N}\rightarrow \mathbf{L}$ of almost $\mathbb{Q}$-simple groups, we define its Galois pattern as the Galois pattern of its lift to the universal covers of $\mathbf{N}$ and $\mathbf{L}$.
\end{definition}

In the case where $\mathbf{N}$ and $\mathbf{L}$ are almost $\mathbb{Q}$-simple it is easy to see that the $\mathbb{Q}$-morphism $\mu:\mathbf{N}\rightarrow \mathbf{L}$ is trivial if and only if the Galois pattern $\mathcal{P}$ is empty. On the other hand if the morphism is non-trivial the Galois pattern $\mathcal{P}$ has several properties:

\begin{proposition}\label{prop:properties-of-S} If $\mu:\mathbf{N}\rightarrow \mathbf{L}$ is a non-trivial morphism of almost $\mathbb{Q}$-simple groups, its Galois pattern $\mathcal{P}$ satisfies the following properties:
\begin{enumerate}
    \item It is invariant under the natural action of $\mathcal{G}=\mathrm{Gal}(\overline{\mathbb{Q}}/\mathbb{Q})$ on $\mathcal{E}^{L} \times \mathcal{E}^{\ell}$;
    \item For any $\tau \in \mathcal{E}^L$ there exists at least one $\sigma\in \mathcal{E}^{\ell}$ such that $(\tau,\sigma) \in \mathcal{P}$; 
    \item If $\tau \in \mathcal{E}^L_{nc}$ and $\sigma \in \mathcal{E}^{\ell}_c$, then $(\tau,\sigma) \not \in \mathcal{P}$;
    \item For any $\sigma \in \mathcal{E}^{\ell}$ there exists at least one $\tau \in \mathcal{E}^{L}$ such that $(\tau,\sigma) \in \mathcal{P}$.
    \item For any $\tau \in \mathcal{E}^L_{nc}$ there exists at least one $\sigma\in \mathcal{E}^{\ell}_{nc}$ such that $(\tau,\sigma) \in \mathcal{P}$;
\end{enumerate}
\end{proposition}

\begin{proof}
We may assume that both $\mathbf{N}$ and $\mathbf{L}$ are simply connected.
The morphism $\mathbf{N} \rightarrow \mathbf{L}$ is $\mathbb{Q}$-defined, therefore it commutes with the action of $\mathcal{G}=\mathrm{Gal}(\overline{\mathbb{Q}}/\mathbb{Q})$. This means that for any $\eta \in \mathcal{G}$ the map $\mu_{\eta \circ\tau,\eta \circ\sigma}:\mathbf{B}^{\eta\circ\tau}\rightarrow \mathbf{A}^{\eta\circ\sigma}$ is equal to the $\eta$-conjugate $\mu_{\tau,\sigma}^{\eta}$ of $\mu_{\tau,\sigma}:\mathbf{B}^{\tau}\rightarrow\mathbf{A}^{\sigma}$, and it is trivial (resp.\ an isogeny onto its image) if and only if $\mu_{\tau,\sigma}:\mathbf{B}^{\tau}\rightarrow \mathbf{A}^{\sigma}$ is. This proves {\itshape (1)}.

Since the map $\mu$ is non-trivial, the Galois pattern $\mathcal{P}$ is non-empty. Choose a pair $(\tau,\sigma) \in \mathcal{P}$. Due to the transitivity of the action of $\mathcal{G}$ on the embeddings of $L$ and $\ell$, the $\mathcal{G}$-orbit of $(\tau,\sigma)$ projects surjectively to both $\mathcal{E}^{\ell}$ and $\mathcal{E}^L$. Together with {\itshape (1)}, this proves {\itshape (2)} and {\itshape (4)}.

For {\itshape (3)}, we argue by contradiction. If $(\tau,\sigma) \in \mathcal{E}^L_{nc} \times \mathcal{E}^{\ell}_{c}$ belongs to  $\mathcal{P}$, we obtain that the non-compact Lie group $\mathbf{B}^{\tau}(L_{\tau})$ is isogenous to a closed subgroup of the compact Lie group $\mathbf{A}^{\sigma}(\ell_{\sigma})$, which is clearly impossible.

Item {\itshape (5)} follows by combining {\itshape (2)} and {\itshape (3)}.

\end{proof}

\subsection{Representing Galois patterns}\label{sec:representing-Galois-patterns}
For convenience, we will represent the Galois patterns as follows. Given the Galois pattern $\mathcal{P}$ of a morphism $\mu \colon \mathbf{N} \to \mathbf{L}$, we consider a table (or a matrix) $(s_{\tau,\sigma})$ whose rows are labeled by $\tau \in \mathcal{E}^L$ and columns by $\sigma \in \mathcal{E}^{\ell}$. The matrix entry $s_{\tau, \sigma}=1$ if $(\tau, \sigma) \in \mathcal{P}$, otherwise $s_{\tau, \sigma}=0$. 

Moreover, we divide the matrix $(s_{\tau,\sigma})$ into four corner submatrices as follows. We arrange the rows and columns in such a way that the top rows correspond to non-compact embeddings $\tau \in \mathcal{E}^L_{nc}$ and the rows at the bottom are assigned to compact embeddings $\tau \in \mathcal{E}^L_c$, and similarly we do for columns, i.e. the left columns correspond to non-compact embeddings $\sigma \in \mathcal{E}^{\ell}_{nc}$ and the right columns to compact $\sigma \in \mathcal{E}^{\ell}_{c}$. 
The rows and the columns of the matrix are labeled in order to highlight whether the pairs of embeddings corresponding to each block are compact or non-compact, and bold lines are drawn to separate the two groups of rows and columns.

Notice that Proposition \ref{prop:properties-of-S}, property {\itshape (3)}, implies that the entries in the top-right block corresponding to $\mathcal{E}^L_{nc} \times \mathcal{E}^{\ell}_c$ are all zero. Moreover the transitivity of the Galois action of $\mathrm{Gal}(\overline{\ell L}/\mathbb{Q})$ on the embeddings of the fields $\ell$ and $L$ implies that all rows have the same number of $1$ entries and the same property holds for the columns.

In order to label the rows and columns we need to label the embeddings of the fields $\ell$ and $L$. In order to do so, we represent each field as the quotient $\mathbb{Q}[t]/(p(t))$ of the algebra $\mathbb{Q}[t]$ of polynomials with rational coefficients in the variable $t$ by the ideal generated by an irreducible polynomial $p(t)$. Each embedding of the corresponding abstract field is then induced by an assignment $t\mapsto \alpha$, where $\alpha$ is a root of $p(t)$. The corresponding row or column of the Galois pattern is then labeled by the root $\alpha$.

Finally, we color the matrix/table entries by assigning the same color to all the entries belonging to the same Galois orbit. We note that all entries of the same color are equal to each other.

We now provide three simple examples illustrating the representation of Galois patterns and the associated geodesic embeddings.

\begin{example}\label{ex:subform}
    Let $\ell$ be the abstract field $\Q[t]/(t^2-2)$ and consider the quadratic form on $\ell^{n+1}$ given by $$f_n(x)=-t\cdot x_0^2+x_1^2+\dots+x_n^2.$$

    Now we choose two integers $2\leq m<n$ with $m,n \neq 3$,   set $L=\ell$ and
    $$
    \mathbf{L} = \mathrm{Res}_{\ell/\Q}\, \mathbf{SO}(f_n),\ \mathbf{N} = \mathrm{Res}_{L/\Q}\, \mathbf{SO}(f_m).
    $$ 
    Notice that $\ell$ is a Galois extension of $\mathbb{Q}$ with two  embeddings defined by 
    $
    t\rightarrow \pm\sqrt{2},
    $ so that for both the absolutely simple groups $\mathbf{A} = \mathbf{SO}(f_n)$ and $\mathbf{B} = \mathbf{SO}(f_m)$ we have that  $t\mapsto \sqrt{2}$ belongs to $\mathcal{E}^{\ell}_{nc}=\mathcal{E}^L_{nc}$ while $t\mapsto -\sqrt{2}$ belongs to $\mathcal{E}^{\ell}_c=\mathcal{E}^{L}_c$.
    We now define a morphism $\mu:\mathbf{N}\rightarrow \mathbf{L}$ of algebraic $\mathbb{Q}$-groups that realises the following Galois pattern:

\begin{center}

    \begin{tabular}{| >{\centering\arraybackslash}p{0.8cm} | >{\centering\arraybackslash}p{0.8cm}
                    !{\vrule width 1.5pt} >{\centering\arraybackslash}p{0.8cm} 
                    | >{\centering\arraybackslash}p{0.8cm}
                    |}
        \hline
        \rule{0pt}{14pt}  & $\mathcal{E}^{\ell}_{nc}$ & $\mathcal{E}^{\ell}_{c}$ &  \\
        \hline
        \rule{0pt}{14pt} $\mathcal{E}^{L}_{nc}$ & \cellcolor{teal7} 1 & \cellcolor{yellow} 0&  $\sqrt{2}$ \\
        \noalign{\hrule height 1.5pt}
        \rule{0pt}{14pt} $\mathcal{E}^{L}_{c}$ & \cellcolor{yellow}  0 & \cellcolor{teal7} 1& $-\sqrt{2}$  \\ 
        \hline
        \rule{0pt}{14pt}   &$\sqrt{2}$ & $-\sqrt{2}$  &   \\ 
        \hline
    \end{tabular}
\end{center}

We fix as embedding $\sigma_0 \in \mathcal{E}^{\ell}$ the one determined by $t \rightarrow \sqrt{2}$. From this embedding, we obtain the absolutely almost-simple group $\mathbf{A}^{\sigma_0}=\mathbf{SO}(f_n^{\sigma_0})$, where
$$f_n^{\sigma_0}(x)=-\sqrt{2}\cdot x_0^2+x_1^2+\ldots+x_n^2.$$

We denote by $\tau_0=\sigma_0\colon t\mapsto \sqrt{2}$ and $\tau_1=\sigma_1 \colon t\mapsto-\sqrt{2}$ the two embeddings of $L$. The corresponding absolutely almost-simple groups are  $\mathbf{B}^{\tau_0}=\mathbf{SO}(f_m^{\tau_0})$ (whose group of real points is non-compact) and $\mathbf{B}^{\tau_1}=\mathbf{SO}(f_m^{\tau_1})$ (with compact group of real points). The pairs $(\tau_0,\sigma_0)$ and $(\tau_1,\sigma_0)$ are a set of representatives for the two orbits of the Galois action on $\mathcal{E}^L \times \mathcal{E}^{\ell}$.
In order to define a morphism $\mu:\mathbf{N}\rightarrow\mathbf{L}$ we therefore need to define a pair of $\ell$-morphisms:
$$\mu_{\tau_0,\sigma_0}:\mathbf{SO}(f_m^{\tau_0})\rightarrow \mathbf{SO}(f_n^{\sigma_0}),\; \mu_{\tau_1,\sigma_0}:\mathbf{SO}(f_m^{\tau_1})\rightarrow \mathbf{SO}(f_n^{\sigma_0})$$ with commuting images. We take $\mu_{\tau_1,\sigma_0}$ to be the trivial morphism, and $\mu_{\tau_0,\sigma_0}$ to be defined by

$$\mathbf{SO}(f_m^{\tau_0})\ni M \rightarrow \begin{pmatrix}M& 0 \\0 &\mathrm{id}\end{pmatrix} \in \mathbf{SO}(f_n^{\sigma_0}).$$ This morphism is clearly injective. By pushing forward via the action of $\mathrm{Gal}(\mathbb{Q}(\sqrt{2})/\mathbb{Q})$ we obtain a morphism $\mu:\mathbf{N}\rightarrow \mathbf{L}$ that realizes the Galois pattern above.

The connected, adjoint Lie groups corresponding to the quotients of $\mathbf{N}(\mathbb{R})^{\circ}$ and $\mathbf{L}(\mathbb{R})^{\circ}$ by their maximal compact normal subgroups are isomorphic to $\mathrm{PSO}_{m,1}^{\circ}$ and $\mathrm{PSO}_{n,1}^{\circ}$ respectively, the group $\Gamma=\mathbf{PSO}(f_n^{\sigma_0},\mathbb{Z}[\sqrt{2}])$ is an arithmetic lattice of simplest type acting on the hyperbolic $n$-space $\mathbb{H}^n$, and similarly the group $\Lambda=\mathbf{PSO}(f_m^{\tau_0},\mathbb{Z}[\sqrt{2}])$ is an arithmetic lattice of simplest type acting on $\mathbb{H}^m$. Both lattices are co-compact with trace field $k=K=\mathbb{Q}(\sqrt{2})$. The $\mathbb{Q}$-morphism $\mu:\mathbf{N}\rightarrow \mathbf{L}$ defined above corresponds to a commensurability class of totally geodesic immersions of hyperbolic $m$-orbifolds commensurable with $\Lambda\backslash\mathbb{H}^m$ into hyperbolic $n$-orbifolds commensurable with $\Gamma\backslash \mathbb{H}^n$. 
\end{example}

\begin{remark}
Example~\ref{ex:subform} is a particular instance of a more general phenomenon. Assume that $\ell=\mathbb{Q}[t]/(p(t))$ is an algebraic number field, $\mathbf{A}$ and $\mathbf{B}$ are simply connected, absolutely almost-simple algebraic $\ell$-groups, and $\mu:\mathbf{B}\rightarrow \mathbf{A}$ is an injective morphism. Restriction of scalars to the field of rational numbers $\mathbb{Q}$ is a covariant functor, therefore we obtain an injective morphism of almost $\mathbb{Q}$-simple algebraic $\mathbb{Q}$-groups  
$$\mathrm{Res}_{\ell/\mathbb{Q}}\,\mu\colon \mathrm{Res}_{\ell/\mathbb{Q}}\,\mathbf{B} \rightarrow \mathrm{Res}_{\ell/\mathbb{Q}}\,\mathbf{A}.$$

The decompositions of the groups $\mathrm{Res}_{\ell/\mathbb{Q}}\,\mathbf{B}$ and $\mathrm{Res}_{\ell/\mathbb{Q}}\,\mathbf{A}$ into absolutely almost-simple factors are given by
$$
\mathrm{Res}_{\ell/\mathbb{Q}}\,\mathbf{B}=\prod_{\tau \in \mathcal{E}^{\ell}} \mathbf{B}^{\tau},\quad \mathrm{Res}_{\ell/\mathbb{Q}}\,\mathbf{A}=\prod_{\sigma \in \mathcal{E}^{\ell}} \mathbf{A}^{\sigma},$$
and the resulting Galois pattern $\mathcal{P}\subset \mathcal{E}^{\ell} \times \mathcal{E}^{\ell}$ is ``diagonal'' in the sense that $(\tau, \sigma) \in \mathcal{P}$ if and only if $\sigma=\tau$.
\end{remark}

\begin{example}\label{ex:extension}
We now use extension of scalars to construct another well-known example of geodesic embedding. Set $\ell=\mathbb{Q}[t]/(t^2-2)$ with embeddings $t\xmapsto{\sigma_0}\sqrt{2}$ and $t\xmapsto{\sigma_1}-\sqrt{2}$, and $L=\mathbb{Q}$. As for the groups of definition, we choose an integer $n>1$ such that $n\neq 3$ and set $\mathbf{B}=\mathbf{PSO}_{n,1}$ (seen as an algebraic $\mathbb{Q}$-group) and $\mathbf{A}=\mathrm{Ext}_{\ell/\Q}\mathbf{PSO}_{n,1}$ (that is, $\mathbf{PSO}_{n,1}$ seen as an algebraic $\ell$-group). We assume $n\neq 3$ so that both groups are absolutely simple. We set $\mathbf{L}=\mathrm{Res}_{\ell/\mathbb{Q}}\,\mathbf{A}$ and $\mathbf{N}=\mathbf{B}$. 

Clearly the groups $\mathbf{A}$ and $\mathbf{B}$ are isomorphic over the field $\ell$, as the first is obtained from the second via extension of scalars. We can rephrase the observation above by saying that the identity map from $\mathbf{B}$ to $\mathbf{A}$ is defined over $\ell$, and the pair of maps $\mu_0:\mathbf{B}\rightarrow \mathbf{A}^{\sigma_{0}}$ and $\mu_1:\mathbf{B}\rightarrow \mathbf{A}^{\sigma_{1}}$ induced by embedding $\ell$ in $\mathbb{R}$ via $\sigma_0$ and $\sigma_1$ yields a $\mathrm{Gal}(\mathbb{Q}(\sqrt{2})/\mathbb{Q})$-invariant collection of morphisms from the absolutely simple factors of $\mathbf{N}$ to those of $\mathbf{L}$, thus defining a $\mathbb{Q}$-morphism $\mu:\mathbf{N} \rightarrow \mathbf{L}$ that realises the following Galois pattern:

\begin{center}
\renewcommand{\arraystretch}{1.3}
\begin{tabular}{!{\vrule width 0.8pt}c!{\vrule width 0.8pt} >{\centering\arraybackslash}p{1cm} |
                    >{\centering\arraybackslash}p{1cm}
                    !{\vrule width 0.8pt}
                    >{\centering\arraybackslash}p{1.3cm}
                    !{\vrule width 0.8pt}
                    >{\centering\arraybackslash}p{0.8cm}
                    !{\vrule width 0.8pt}}
    \noalign{\hrule height 0.8pt}
    & \multicolumn{2}{c!{\vrule width 0.8pt}}{$\mathcal{E}^\ell_{nc}$}   \\
    \noalign{\hrule height 0.8pt}
    $\mathcal{E}^L_{nc}$ & \cellcolor{purple7} 1 & \cellcolor{purple7} 1 \\
    \noalign{\hrule height 0.8pt}
    &$\sqrt{2}$ &$-\sqrt{2}$  \\
    \noalign{\hrule height 0.8pt}
\end{tabular}
\end{center}

The connected adjoint Lie groups corresponding to the quotients of $\mathbf{N}(\mathbb{R})^{\circ}$ and $\mathbf{L}(\mathbb{R})^{\circ}$ by their maximal compact normal subgroups are isomorphic to $\mathrm{PSO}_{n,1}^{\circ}$ and $\mathrm{PSO}_{n,1}^{\circ}\times \mathrm{PSO}_{n,1}^{\circ} $, respectively. The group $\Lambda=\mathbf{PSO}_{n,1}(\mathbb{Z})$ corresponds to an arithmetic lattice in $\mathrm{Isom}(\mathbb{H}^n)$, while $\Gamma=\mathbf{PSO}_{n,1}(\mathbb{Z}[\sqrt{2}])$ is an irreducible arithmetic lattice in $\mathrm{Isom}(\mathbb{H}^n)\times \mathrm{Isom}(\mathbb{H}^n)$. Both lattices have trace field equal to the field $\mathbb{Q}$ of rational numbers.

The $\mathbb{Q}$-morphism $\mu:\mathbf{N}\rightarrow \mathbf{L}$ defined above corresponds to totally geodesic embeddings of hyperbolic $n$-orbifolds commensurable with $N=\Lambda\backslash\mathbb{H}^n$ into $2n$-orbifolds commensurable with $M=\Gamma\backslash (\mathbb{H}^n \times \mathbb{H}^n)$.
\end{example}
\begin{remark}
The example that we have just discussed admits an obvious generalization. Assume that $\mathbf{B}$ is an absolutely simple algebraic $L$-group for some abstract algebraic number field $L$. Choose a finite field extension $\ell$ of $L$ and set $\mathbf{A}=\mathrm{Ext}_{\ell/L}\, \mathbf{B}$. Set $\mathbf{L}=\mathrm{Res}_{\ell/\mathbb{Q}}\, \mathbf{A}$ and $\mathbf{N}=\mathrm{Res}_{L/\mathbb{Q}}\, \mathbf{B}$. There is a natural $\mathbb{Q}$-morphism $\mu: \mathbf{N}\rightarrow \mathbf{L}$ induced by the natural inclusion $\mathbf{B}(\mathcal{O}_{L})<\mathbf{A}(\mathcal{O}_{\ell})$. 

Denoting by $X$ and $Y$ the symmetric spaces of noncompact type corresponding to $\mathbf{L}(\mathbb{R})^{\circ}$ and $\mathbf{N}(\mathbb{R})^{\circ}$ respectively, we obtain a totally geodesic immersion of finite volume locally symmetric spaces commensurable with $N=\Lambda \backslash Y$ into finite volume locally symmetric spaces commensurable with $M=\Gamma \backslash X$. The Galois pattern for $\mu$ is represented by a $d\times d$ block-diagonal matrix, where $d=[L:\mathbb{Q}]$. Each diagonal block corresponds to pairs of the form $(\tau,\sigma) \in \mathcal{E}^{L} \times \mathcal{E}^{\ell}$ where $\sigma_{|L}=\tau$, and is a row matrix of order $1 \times [\ell:L]$ with all entries equal to $1$.
\end{remark}

\begin{example}\label{ex:weil-res}
The following example makes a more sophisticated use of the restriction of scalars functor.
Set $L=\mathbb{Q}[t]/(t^2-2)$, and consider the quadratic form 
$$ f(x)=-t\cdot x_0^2+x_1^2+x_2^2.$$ The two quadratic forms over $\mathbb{Q}(\sqrt{2})$ corresponding to the field embeddings $t\xmapsto{\tau_0} \sqrt{2}$ and $t\xmapsto{\tau_1} -\sqrt{2}$ are $$f^{\tau_0}=-\sqrt{2}\cdot x_0^2+x_1^2+x_2^2 $$ and $$f^{\tau_1}=\sqrt{2}\cdot x_0^2+x_1^2+x_2^2,$$ respectively.

Now, consider the quadratic form $g$ on $\mathbb{Q}^6$ with signature $(5,1)$ whose matrix representation with respect to the standard basis is given by the following block diagonal matrix:
\begin{equation}\label{eq:g-decomposition} g=\begin{pmatrix} 0& -4 \\ -4 & 0 \end{pmatrix}\oplus \begin{pmatrix} 2& 0 \\ 0 & 4 \end{pmatrix}\oplus \begin{pmatrix} 2& 0 \\ 0 & 4 \end{pmatrix}.\end{equation}

We claim that the rational form $g$ is equivalent over the field $\mathbb{Q}(\sqrt{2})$ to the orthogonal direct sum
\begin{equation}\label{eq:form-decomposition} 
f^{\tau_0} \oplus f^{\tau_1}= \begin{pmatrix} -\sqrt{2}& 0 \\ 0 & \sqrt{2} \end{pmatrix}\oplus \begin{pmatrix} 1& 0 \\ 0 & 1 \end{pmatrix}\oplus \begin{pmatrix} 1& 0 \\ 0 & 1 \end{pmatrix}.\end{equation}

This is easily seen by noticing that the change of basis from the standard basis to the basis

$$\mathcal{B}=\left( \begin{pmatrix} 1/2 \\ 1/(2\sqrt{2}) \end{pmatrix}, \begin{pmatrix} 1/2 \\ -1/(2\sqrt{2}) \end{pmatrix}\right)$$
transforms the $2 \times 2$ blocks in \eqref{eq:g-decomposition} to those of \eqref{eq:form-decomposition}. Moreover, the Galois action of $\mathrm{Gal}(\mathbb{Q}(\sqrt{2})/\mathbb{Q})$ exchanges $\sqrt{2}$ and $-\sqrt{2}$, thereby exchanging the vectors of $\mathcal{B}$ as well as the quadratic subspaces of $\mathbb{Q}^6 \otimes \mathbb{Q}(\sqrt{2})$ corresponding to the decomposition $g=f^{\tau_0} \oplus f^{\tau_1}$.

Now, set $\ell=\mathbb{Q}$, $\mathbf{N}=\mathrm{Res}_{L/\mathbb{Q}}\,\mathbf{SO}(f)$ and $\mathbf{L}=\mathbf{SO}(g)$. We make use of the considerations above to construct an injective morphism of algebraic $\mathbb{Q}$-groups $\mu:\mathbf{N}\rightarrow \mathbf{L}$ that realises the following Galois pattern: 

\begin{table}[h]
\centering
\begin{tabular}{!{\vrule width 0.8pt} >{\centering\arraybackslash} c !{\vrule width 0.8pt} >{\centering\arraybackslash}c 
                    !{\vrule width 1.5pt} >{\centering\arraybackslash}c 
                    !{\vrule width 0.8pt} >{\centering\arraybackslash}c
                    !{\vrule width 0.8pt} >{\centering\arraybackslash}m{1.5cm} }
        
        \noalign{\hrule height 0.8pt}
         \rule{0pt}{14pt}   &$\mathcal{E}^{\ell}_{nc}$  & \\
        \noalign{\hrule height 0.8pt}
        \rule{0pt}{14pt} $\mathcal{E}^{L}_{nc}$  & \cellcolor{yellow}  1 & $\sqrt{2}$ \\
        \noalign{\hrule height 1.5pt}
        \rule{0pt}{14pt} $\mathcal{E}^{L}_{c}$ & \cellcolor{yellow}  1  & $-\sqrt{2}$ \\ 
         \noalign{\hrule height 0.8pt}
    \end{tabular}
\end{table}

The set $\mathcal{E}^{\ell}$ of field embeddings of $\ell=\mathbb{Q}$ consists only of the identity embedding and there is obviously a unique orbit for the Galois action on $\mathcal{E}^{L}\times \mathcal{E}^{\ell}\cong \mathcal{E}^{L}$. We choose as a representative the embedding $\tau_0:t\mapsto \sqrt{2}$, and notice that the decomposition $g=f^{\tau_0}\oplus f^{\tau_1}$ (which holds over the field $\mathbb{Q}(\sqrt{2})$) implies the existence of a $\mathbb{Q}(\sqrt{2})$-defined morphism $\mu_{\tau_0}:\mathbf{SO}(f^{\tau_0}) \rightarrow \mathbf{SO}(g)$ defined by
$$ 
\mathbf{SO}(f^{\tau_0}) \ni M \mapsto 
B^{-1}\begin{pmatrix} 
M & 0 \\ 
0 & \mathrm{I}_3 
\end{pmatrix}B,$$ 
where $\mathrm{I}_3$ denotes the $3 \times 3$ identity matrix and $B$ is the base change matrix. Moreover, denoting by $\eta$ the non-trivial element of $\mathrm{Gal}(\mathbb{Q}(\sqrt{2})/\mathbb{Q})$, we see that the push-forward $\mu_{\tau_0}^{\eta}$ is the morphism $\mu_{\tau_1}\colon\mathbf{SO}({f^{\tau_1}})\rightarrow \mathbf{SO}(g)$ defined by
$$ 
\mathbf{SO}(f^{\tau_1}) \ni M^{\eta} \mapsto B^{-1}\begin{pmatrix} \mathrm{I}_3 & 0 \\ 0 & M^{\eta} \end{pmatrix}B,$$ so that the images of $\mu_{\tau_0}$ and $\mu_{\tau_1}$ commute. This means that the push-forward of $\mu_{\tau_0}$ by the Galois action defines a $\mathbb{Q}$-morphism $\mu:\mathbf{N}\rightarrow \mathbf{L}$ that is injective on both  absolutely simple factors of $\mathbf{N}$. 

Concretely, the morphism $\mu$ can be described by its behavior on the rational points. We have that $$\mathbf{N}(\mathbb{Q})=\{(M^{\tau_0},M^{\tau_1})|\, M \in \mathbf{SO}(f)\}$$ and
$$
\mathbf{N}(\mathbb{Q})\ni (M^{\tau_0},M^{\tau_1}) \overset{\mu}{\longmapsto} B^{-1}\begin{pmatrix} M^{\tau_0} & 0 \\ 0 & M^{\tau_1} \end{pmatrix} B \in \mathbf{SO}(g,\mathbb{Q}). $$

\noindent The connected adjoint Lie groups corresponding to the quotients of $\mathbf{N}(\mathbb{R})^{\circ}$ and $\mathbf{L}(\mathbb{R})^{\circ}$ by their maximal compact normal subgroups are isomorphic to $\mathrm{PSO}_{2,1}^{\circ}$ and $\mathrm{PSO}_{5,1}^{\circ}$, respectively. The group $\Gamma=\mathbf{PSO}(g,\mathbb{Z})$ is a non-uniform arithmetic lattice of simplest type acting on $\mathbb{H}^5$ with trace field $\mathbb{Q}$, while the group $\Lambda=\mathbf{PSO}(f^{\tau_0},\mathbb{Z}[\sqrt{2}])$ is a cocompact arithmetic lattice of simplest type acting on $\mathbb{H}^2$ with trace field $\mathbb{Q}(\sqrt{2})$. The $\mathbb{Q}$-morphism $\mu:\mathbf{N}\rightarrow \mathbf{L}$ defined above corresponds to a commensurability class of totally geodesic immersions of hyperbolic $2$-orbifolds commensurable with $\Lambda\backslash\mathbb{H}^2$ into hyperbolic $5$-orbifolds commensurable with $\Gamma\backslash \mathbb{H}^5$.
\end{example}

\begin{remark}
Once more, Example \ref{ex:weil-res} is a particular instance of a more general phenomenon as explained with full details in \cite[\S 4.2]{BBKS}. In general, if $K/k$ is a degree $d$ extension of totally real algebraic number fields and $f$ denotes an admissible $K$-form of signature $(n,1)$, there exists an admissible $k$-form $g$ of signature $(d(n+1)-1,1)$ which can be thought of as being obtained from $f$ via restriction of scalars from $K$ to $k$. Moreover there is a natural injective $k$-morphism $\mathrm{Res}_{K/k}\,\mathbf{SO}(f)\rightarrow \mathbf{SO}(g)$ that induces a totally geodesic immersion of hyperbolic $n$-orbifolds commensurable with $N=\Lambda\backslash \mathbb{H}^n$ into hyperbolic $m$-orbifolds commensurable with $M=\Gamma\backslash \mathbb{H}^m$, where 
$m=d(n+1)-1$, $\Lambda=\mathbf{PSO}(f,\mathcal{O}_K)$ and $\Gamma=\mathbf{PSO}(g,\mathcal{O}_k)$.
\end{remark}

\section{Subform subspaces and diagonal subspaces}\label{sec:subform-diagonal-spaces}

\subsection{Subform subspaces}\label{sec:subform-spaces}
Suppose that we are in the setting of Theorem \ref{teo:subspaces-arithmetic-2} and that $\mathrm{Isom}(X)^{\circ}=G=\mathbf{G}(\mathbb{R})^{\circ}$. Let $T<G$ be the transvection subgroup associated to the geodesic subspace $Y\subset X$ (see Definition~\ref{def:standard sbgrp}), while $S$ is the stabiliser of $Y$ in $\mathrm{Isom}(X)$ and $C<S$ is the centraliser of $Y$. We are given the almost direct product decomposition $S^{\circ}=T\cdot C^{\circ}$ as in Section \ref{sec:geodesic-subspaces}. We have that $\Gamma_Y=\Gamma \cap S^{\circ}$ is a lattice in $S^{\circ}$ and there are two mutually exclusive possibilities:

\begin{enumerate}
\item the lattice $\Gamma_Y$ is reducible with respect to the decomposition $S^{\circ}=T\cdot C^{\circ}$, so that $\Gamma \cap T$ is a lattice and $\Gamma \cap S^{\circ}$ projects to a finite subgroup inside the compact group $C^{\circ}/(T\cap C^{\circ})$;
\item the lattice $\Gamma_Y$ is irreducible with respect to the decomposition $S^{\circ}=T\cdot C^{\circ}$, in the sense that $\Gamma \cap T$ has infinite co-volume and $\Gamma \cap S^{\circ}$ projects to an infinite subgroup inside the group $C^{\circ}/(T\cap C^{\circ})$.
\end{enumerate}

This dichotomy motivates the following definition.

\begin{definition}\label{def:subform-space}
Let $M=\Gamma \backslash X$ be a locally symmetric space of non-compact type and $N=\Lambda \backslash Y \subset M$ a finite-volume, totally geodesic subspace of non-compact type. Let $T$ be the transvection subgroup associated to $Y \subset X$. If $\Gamma\cap T$ is a lattice in $T$ we say that $N$ is a \emph{subform subspace} of $M$, that $N \subset M$ is a \emph{subform embedding}, and that $\Lambda$ is a \emph{subform sublattice} of $\Gamma$.
\end{definition}
Notice how the property of being subform is an invariant of the commensurability class of the totally geodesic immersion $N\subset M$.
We wish to characterize algebraically the property of being a subform subspace in the setting where $\Gamma$ is arithmetic. This can be done by analysing the relation between the algebraic invariants of the ambient space and those of the totally geodesic subspace. 
Our first step is to show that the semisimple algebraic $\mathbb{Q}$-group that defines the arithmetic structure of the geodesic sublattice $\Lambda$ is isogenous to a $\mathbb{Q}$-subgroup of the semisimple rational stabiliser $\mathbf{N}<\mathbf{L}$.

For the time being we assume that both $\Gamma$ and $\Lambda$ are irreducible lattices, and we carry over all notation and terminology from Section \ref{sec:rational-subgroups}.
In particular:
\begin{enumerate}
\item $M=\Gamma \backslash X$ and $N=\Lambda \backslash Y$ are irreducible arithmetic locally symmetric spaces of non-compact type such that $\mathrm{Isom}(X)^{\circ}\cong G$ and $\mathrm{Isom}(Y)^{\circ}\cong H$   for some semisimple real Lie groups $G$ and $H$;
\item $\mathbf{A}$ (resp.\ $\mathbf{B}$) denotes the connected, adjoint, absolutely simple group of definition of the lattice $\Gamma$ (resp.\ $\Lambda$);
\item $\mathbf{L}=\mathrm{Res}_{\ell/\mathbb{Q}}\,\mathbf{A}$ and $\mathbf{M}=\mathrm{Res}_{L/\mathbb{Q}}\,\mathbf{B}$ are semisimple algebraic $\mathbb{Q}$-groups such that $\mathbf{L}(\mathbb{R})^{\circ}$ surjects onto $G$ and $\mathbf{M}(\mathbb{R})^{\circ}$ surjects onto $H$, with both morphisms having compact kernel;
\item the group $$\mathbf{V}=\prod_{\sigma \in \mathcal{E}^{\ell}_{nc}}\mathbf{A}^{\sigma}$$ is the ambient group of $\Gamma$, defined over its adjoint trace field $k$, while $$\mathbf{W}=\prod_{\tau \in \mathcal{E}^L_{nc}} \mathbf{B}^{\tau}$$ is the ambient group of $\Lambda$, defined over its adjoint trace field $K$;
\item $\mathbf{N}<\mathbf{L}$ is the semisimple rational stabiliser  associated to the finite-volume geodesic subspace $N \subset M$, and $\mathbf{S}<\mathbf{V}$ is the image of $\mathbf{N}$ under the projection map $p:\mathbf{L} \rightarrow \mathbf{V}$. 
\end{enumerate}

From the proof of Proposition \ref{prop:geodesic-subspace-to-Q-subgroup-2}, we have a surjective morphism of real algebraic groups $\phi:\mathbf{N}\xrightarrow{p} \mathbf{S}\xrightarrow{\pi}\mathbf{W}$, where the morphism $\pi$ is induced by the projection $S^{\circ}\rightarrow H$ in~\eqref{eq:sequence}. 

By Theorem \ref{teo:subspaces-arithmetic-2} the irreducible lattice $\Lambda$ is arithmetic. We may therefore apply Proposition \ref{prop:arithmetic-irreducible-absolutely-simple} and associate to $\Lambda$ its field of definition $L$ and its group of definition $\mathbf{B}$. We have a projection map:

\begin{equation}\label{eq:projection-map-ambient-group-subspace}
p':\mathbf{M}=\prod_{\tau \in \mathcal{E}^{L}} \mathbf{B}^{\tau}\rightarrow \prod_{\tau \in \mathcal{E}^{L}_{nc}} \mathbf{B}^{\tau}= \mathbf{W},
\end{equation} which is defined over the trace field $K$ of $\Lambda$. 
With this setup, we can prove the following result:

\begin{proposition}\label{prop:existence-rational-morphism}
Consider the projections $p:\mathbf{N} \rightarrow \mathbf{S}$, $p':\mathbf{M} \rightarrow \mathbf{W}$, and the projection $\pi:\mathbf{S}\rightarrow \mathbf{W}$ induced by the natural projection map $S^{\circ}\rightarrow H$ in \eqref{eq:sequence}. There exists a unique, $\mathbb{Q}$-defined, surjective morphism $\widetilde{\pi}:\mathbf{N}\rightarrow \mathbf{M}$ that lifts the morphism $\pi:\mathbf{S}\rightarrow \mathbf{W}$.
\end{proposition}

\begin{proof}
Recall that up to passing to a finite-index subgroup of $\Gamma$, we may assume that there exists a group $\widehat{\Gamma}$ of finite index in $\mathbf{L}(\mathbb{Z})\cap \mathbf{L}(\mathbb{R})^{\circ}$ and that the projection map $\mathbf{L}(\mathbb{R})^{\circ}\rightarrow G$ induces an isomorphism between $\widehat{\Gamma}$ and $\Gamma$. Consider the diagram in Figure \ref{fig:commdiagram}.
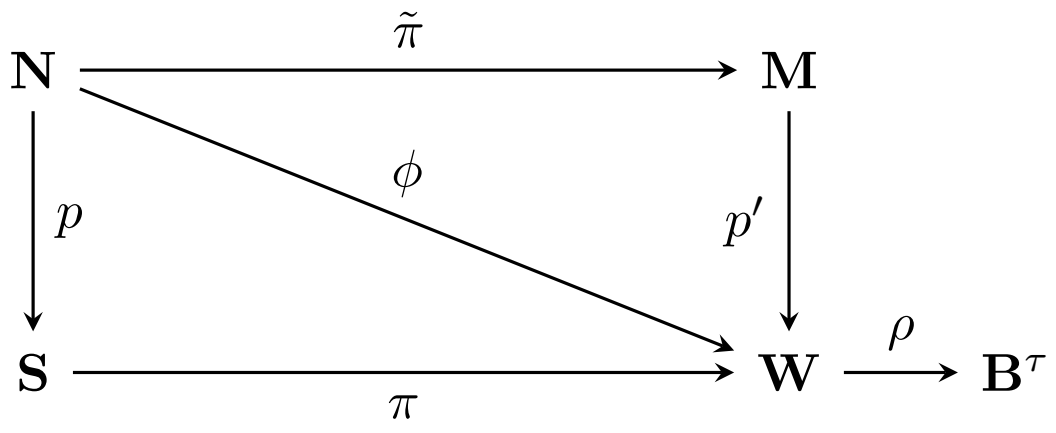
\begin{figure}[h]
    \centering
    \begin{tikzpicture}[>=stealth, line width=0.6pt,
                    every node/.style={inner sep=4pt}]
    \node (N) at (0,0)    {$\mathbf{N}$};
    \node (M) at (5,0)    {$\mathbf{M}$};
    \node (S) at (0,-2)   {$\mathbf{S}$};
    \node (W) at (5,-2)   {$\mathbf{W}$};
    \node (B) at (6.5,-2) {$\mathbf{B}^{\tau}$};

    \draw[->] (N) -- node[above] {$\tilde{\pi}$} (M);
    \draw[->] (N) -- node[right] {$p$} (S);
    \draw[->] (M) -- node[left]  {$p'$} (W);
    \draw[->] (N) -- node[above] {$\phi$} (W);
    \draw[->] (S) -- node[below] {$\pi$} (W);
    \draw[->] (W) -- node[above] {$\rho$} (B);
    \end{tikzpicture}
    \caption{A commutative diagram of algebraic groups and morphisms. The map $\widetilde{\pi}$ is defined over $\mathbb{Q}$ as the lift of the morphism $\rho\circ\phi$ via the universal property of the restriction of scalars.}
   \label{fig:commdiagram}
\end{figure}
Let us fix one embedding $\tau: L\rightarrow \mathbb{C}$ such that $\tau \in \mathcal{E}^L_{nc}$. We obtain a projection map $\rho:\mathbf{W} \rightarrow \mathbf{B}^{\tau}\cong \mathbf{B}$ and we may consider the composition $$\rho \circ \pi\circ p=\rho \circ \phi:\mathbf{N} \rightarrow \mathbf{B}.$$ 

Set $\widehat{\Gamma}_Y= \widehat{\Gamma} \cap \mathbf{N}(\mathbb{R})^{\circ} \subset \mathbf{N}(\mathbb{Z})$.
We have that $\rho(\phi(\widehat{\Gamma}_Y))=\rho(\Lambda) \subset \mathbf{B}(L)$. Since $\widehat{\Gamma}_Y < \mathbf{N}(\mathbb{Z}) $ is Zariski-dense in $\mathbf{N}$ the morphism $\rho \circ \phi$ commutes with the action of $\mathrm{Gal}(\overline{\mathbb{Q}}/L)$ by the same argument as in the proof of Lemma \ref{prop:characterise-trace-field}, and as such it is defined over $L$.

By the universal property of the restriction of scalars \cite[\S 1.7]{Margulis-book}, there exists a unique $\mathbb{Q}$-defined morphism $\widetilde{\pi}:\mathbf{N}\rightarrow \mathbf{M}$ such that the diagram in Figure \ref{fig:commdiagram} commutes.
We conclude by noticing that the morphism $\widetilde{\pi}$ is surjective. Indeed its image contains the preimage of the arithmetic group $\Lambda<\mathbf{B}(L)$ under the morphism $\rho\circ p'$. This group is commensurable with the arithmetic group $\mathbf{M}(\mathbb{Z})$ and is therefore Zariski-dense.  
Since the image of $\widetilde{\pi}$ is Zariski-closed it is all of $\mathbf{M}$.
\end{proof}

We use  the morphism $\widetilde{\pi}:\mathbf{N} \rightarrow \mathbf{M}$ from Proposition \ref{prop:existence-rational-morphism}  in order to prove the following result:
\begin{proposition}\label{prop:geodesic-subspace-to-Q-simple-subgroup}
    There is a connected, $\mathbb{Q}$-defined subgroup $\mathbf{N}_0<\mathbf{L}$ which is isogenous to $\mathbf{M}$. Moreover, $\mathbf{N}_0$ is a normal subgroup of the semisimple rational stabiliser $\mathbf{N}$.
\end{proposition}

\begin{proof}
Let us consider the semisimple rational stabiliser $\mathbf{N}$ and its adjoint group $\overline{\mathbf{N}}$. By \cite[Theorem 2.6]{PR-book} we obtain a decomposition of $\overline{\mathbf{N}}$ as a product of adjoint $\mathbb{Q}$-simple factors:
\begin{equation}\label{eq:Q-simple-decomposition}
\overline{\mathbf{N}}=\prod_{i=0}^m \overline{\mathbf{N}}_i.\end{equation}
Since the group $\mathbf{M}$ is adjoint, the morphism $\widetilde{\pi}$ descends to a $\mathbb{Q}$-defined surjective morphism $\widetilde{\pi}':\overline{\mathbf{N}} \rightarrow \mathbf{M}$. The kernel of $\widetilde{\pi}'$ is a normal $\mathbb{Q}$-subgroup of $\overline{\mathbf{N}}$, and by \cite[\S A.1, Exercises 4-6]{Morris} it is isomorphic to a product of $\mathbb{Q}$-simple factors in \eqref{eq:Q-simple-decomposition}. However the group $\mathbf{M}$ is $\mathbb{Q}$-simple, which implies that it is isomorphic to one of the factors of the decomposition \eqref{eq:Q-simple-decomposition}. We denote this factor by $\overline{\mathbf{N}}_0$.  

The group $\mathbf{N}_0$ is then defined as the identity component of the preimage of $\overline{\mathbf{N}}_0$ under the adjoint projection of $\mathbf{N}$. It is isogenous to $\mathbf{M}$ by construction, and it is normal in $\mathbf{N}$ because it corresponds to a factor of the decomposition of $\mathbf{N}$ as an almost direct product of  almost $\mathbb{Q}$-simple groups.

\end{proof}

Proposition \ref{prop:geodesic-subspace-to-Q-simple-subgroup} essentially states that, up to isogeny, the group $\mathbf{M}$ is identified with a $\mathbb{Q}$-subgroup $\mathbf{N}_0$ of $\mathbf{L}$. This identification determines the geometric properties of the totally geodesic immersion of $N$ into $M$, as we now proceed to explain.

We apply the arguments of Section \ref{sec:rational-morphisms} to the inclusion morphism $\mu:\mathbf{N}_{0}\rightarrow \mathbf{L}$.
The absolute Galois group $\mathcal{G}=\mathrm{Gal}(\overline{\mathbb{Q}}/\mathbb{Q})$ naturally acts via post-compositions on the sets $\mathcal{E}^{L}$ and $\mathcal{E}^{\ell}$ of embeddings of the fields $L$ and $\ell$, thus acting on the factors of the decompositions into absolutely almost simple factors of $\widetilde{\mathbf{N}}_0$ and $\widetilde{\mathbf{L}}$ respectively. 
We may thus associate to the morphism $\mu$ its Galois pattern $\mathcal{P} \subset \mathcal{E}^L \times \mathcal{E}^{\ell}$.

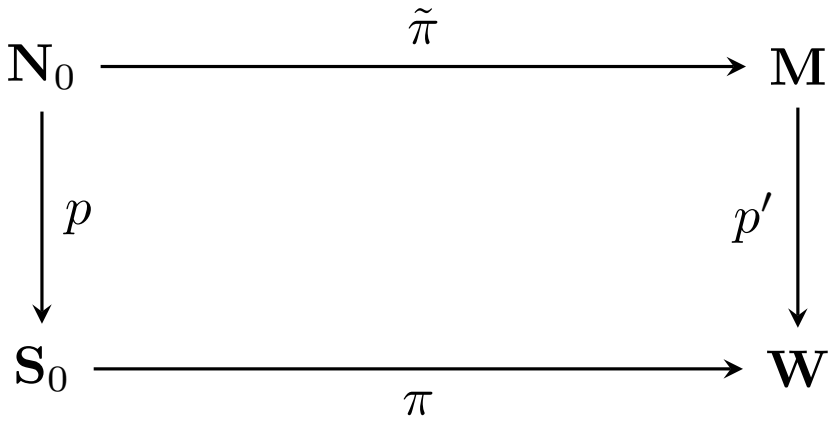
\begin{figure}[h]
    \centering
    \begin{tikzpicture}[>=stealth, line width=0.6pt,
                    every node/.style={inner sep=4pt}]
    \node (N) at (0,0)  {$\mathbf{N}_0$};
    \node (M) at (5,0)  {$\mathbf{M}$};
    \node (S) at (0,-2) {$\mathbf{S}_0$};
    \node (W) at (5,-2) {$\mathbf{W}$};

    \draw[->] (N) -- node[above] {$\tilde{\pi}$} (M);
    \draw[->] (N) -- node[right] {$p$} (S);
    \draw[->] (M) -- node[left]  {$p'$} (W);
    \draw[->] (S) -- node[below] {$\pi$} (W);
    \end{tikzpicture}
    \caption{The commutative diagram from Figure \ref{fig:commdiagram} restricted to the subgroup $\mathbf{N}_0$. The map $\widetilde{\pi}$ is an isogeny. The map $\pi$ is an isogeny if and only if $N$ is a subform subspace of $M$.}
   \label{fig:commdiagram-2}
\end{figure}

Now, let us denote by $\mathbf{S}_0$ the image of $\mathbf{N}_0$ under the map $p: \mathbf{L}\rightarrow \mathbf{V}$. The commutative diagram in Figure \ref{fig:commdiagram} restricts to the diagram in Figure \ref{fig:commdiagram-2}.
Notice that the restriction of $\widetilde{\pi}$ to $\mathbf{N}_0$ is an isogeny onto $\mathbf{M}$. Moreover, due to the surjectivity of the maps $p$ and $p'$, we see that the restriction of $\pi$ to $\mathbf{S}_0$ is surjective. 

\begin{theorem}\label{teo:criteria-for-subform}
Let $M=\Gamma \backslash X$ be an irreducible, arithmetic, locally symmetric space of non-compact type and $N=\Lambda \backslash Y \subset M$ an irreducible, finite-volume, totally geodesic subspace of non-compact type.
Consider the commutative diagram in Figure \ref{fig:commdiagram-2}. The following are equivalent:
\begin{enumerate}
\item For any $\tau \in \mathcal{E}^L_{c}$ and any $\sigma \in \mathcal{E}^{\ell}_{nc}$, the pair $(\tau,\sigma)$ does not belong to the Galois pattern $\mathcal{P}$ (i.e.\ $\mu_{\tau,\sigma}:\widetilde{\mathbf{B}}^{\tau}\rightarrow \mathbf{A}^{\sigma}$ is trivial);
\item The map $\pi:\mathbf{S}_0\rightarrow \mathbf{W}$ is an isogeny;
\item The group $\mathbf{S}_0(\mathbb{R})^{\circ}$ is isogenous to $H=\mathrm{Isom}(Y)^{\circ}$;
\item $N=\Lambda \backslash Y$ is a subform subspace of $M=\Gamma \backslash X$;
\end{enumerate}
\end{theorem}

\begin{proof}
Since $\mathbf{N}_0$ and $\mathbf{M}$ are isogenous to each other we may identify their universal covers $\widetilde{\mathbf{N}}_0$ and $\widetilde{\mathbf{M}}$. In particular both groups share the same decomposition as a direct product of simply connected, absolutely almost simple groups:
\begin{equation}\label{eq:decomposition-absolutely-simple-cover}
    \widetilde{\mathbf{N}}_0=\widetilde{\mathbf{M}}=\prod_{\tau \in \mathcal{E}^{L}} \widetilde{\mathbf{B}}^{\tau}.\end{equation}

We begin by proving that {\itshape(1)} and {\itshape(2)} are equivalent. 
Denote by $\mathbf{C}_0 < \mathbf{S}_0$ the kernel of the morphism $\pi$. The fact that the morphism $\pi:\mathbf{S}_0\rightarrow \mathbf{W}$ is an isogeny means that the group $\mathbf{C}_0$ is finite. Since $\mathbf{W}(\mathbb{R})^{\circ}$ is isogenous to the quotient of $\mathbf{N}_0(\mathbb{R})^{\circ}$ by its maximal compact normal subgroup, we see that $\mathbf{C}_0$ is finite if and only if all the compact factors of $\widetilde{\mathbf{N}}_0(\mathbb{R})$ map into the kernel of $p:\mathbf{N}_0(\mathbb{R}) \rightarrow \mathbf{S}_0(\mathbb{R})$ under the isogeny $\widetilde{\mathbf{N}}_0\rightarrow \mathbf{N}_0$.

The compact factors of $\widetilde{\mathbf{N}}_0(\mathbb{R})$ are the groups of the form $\widetilde{\mathbf{B}}^{\tau}(\mathbb{R})$ for some $\tau \in \mathcal{E}^L_{c}$, therefore the latter condition is equivalent to the fact that the map
 $\mu_{\tau,\sigma}:\widetilde{\mathbf{B}}^{\tau} \rightarrow \mathbf{A}^{\sigma}$ is trivial for all $\tau \in \mathcal{E}^{L}_c$ and $\sigma \in \mathcal{E}^{\ell}_{nc}$. Indeed, if this is the case one obtains that for any $\tau \in \mathcal{E}^L_c$ the image of $\widetilde{\mathbf{B}}^{\tau}$ in $\mathbf{N}_0$ lies in the kernel of the map $$p:\mathbf{N}_0\rightarrow \mathbf{V}=\prod_{\sigma \in \mathcal{E}^{\ell}_{nc}}\mathbf{A}^{\sigma}.$$

 It is easy to see that {\itshape(2)} implies {\itshape(3)}. 
 Recall that $\mathbf{W}(\mathbb{R})^{\circ}$ is isomorphic to $H$. If $\pi:\mathbf{S}_0\rightarrow \mathbf{W}$ is an isogeny of algebraic groups, it follows that $\mathbf{S}_0(\mathbb{R})^{\circ}$ is isogenous to $H$ as a Lie group. 
 Now for the opposite implication. 
 If {\itshape(3)} holds true, it follows that the groups of real points of the connected, real algebraic groups $\mathbf{S}_0$ and $\mathbf{W}$ are isogenous. Therefore the kernel of $\pi$ is discrete, and $\pi$ is an isogeny. 

We now prove that {\itshape(3)} implies {\itshape(4)}. Up to passing to a finite-index subgroup of $\Gamma$, we may assume that there exists a group $\widehat{\Gamma}$ of finite index in $\mathbf{L}(\mathbb{Z})\cap \mathbf{L}(\mathbb{R})^{\circ}$ and that the map $$p:\mathbf{L}(\mathbb{R})^{\circ}\rightarrow G=\mathrm{Isom}(X)^{\circ}$$ induces a one-to-one correspondence between $\widehat{\Gamma}$ and $\Gamma$.

Let us now denote by $\widehat{\Gamma}_Y$ the intersection of $\widehat{\Gamma}$ and $\mathbf{N}_0(\mathbb{R})^{\circ}$. Assumption {\itshape(3)} implies that the group $\mathbf{S}_0(\mathbb{R})^{\circ}$ equals the transvection group associated to the geodesic subspace $Y\subset X$, as both groups are connected subgroups of $G=\mathrm{Isom}(X)^{\circ}$ with the same Lie algebra. Since the map $p:\mathbf{N}_0(\mathbb{R})^{\circ}\rightarrow \mathbf{S}_0(\mathbb{R})^{\circ}$ has compact kernel, we see that $p(\widehat{\Gamma}_Y)<\Gamma \cap T$ is a lattice in $\mathbf{S}_0(\mathbb{R})^{\circ}=T$.

Finally, we prove that {\itshape(4)} implies {\itshape(1)}. We argue by contradiction, assuming that there exist $\tau \in \mathcal{E}^L_c$ and $\sigma \in \mathcal{E}^{\ell}_{nc}$ such that $\mu_{\tau,\sigma}:\widetilde{\mathbf{B}}^{\tau}\rightarrow \mathbf{A}^{\sigma}$ is an isogeny onto its image. This implies that $\widetilde{\mathbf{B}}^{\tau}(\mathbb{R})$ corresponds to an infinite compact normal subgroup of $\mathbf{S}_0(\mathbb{R})$. Now, consider as in Section \ref{sec:geodesic-subspaces} the almost direct product decomposition $S^{\circ}=T \cdot C^{\circ}$. Since $T$ has no compact factors, we see that $\widetilde{\mathbf{B}}^{\tau}(\mathbb{R})^{\circ}$ corresponds to a subgroup of the centraliser $C^{\circ}$ of $Y$, and we may decompose $\mathbf{S}_0(\mathbb{R})^{\circ}$ as $T \cdot C_0$, where $C_0$ is a closed, connected subgroup of $C^{\circ}$. There is a natural map $\widetilde{\mathbf{B}}^{\tau}(\mathbb{R})^{\circ}\rightarrow C_0$ which is an isogeny onto its image.    

Now we look into the decomposition \eqref{eq:decomposition-absolutely-simple-cover}
of the algebraic group $\mathbf{M}$ as a direct product of absolutely almost simple factors. An element $A \in \mathbf{B}(\mathcal{O}_L)$
corresponds to $$\mathrm{Res}(A)=\prod_{\tau\in \mathcal{E}^L}A^{\tau} \in \mathbf{M}(\mathbb{Z}).$$ 

Set $\Gamma_Y=\Gamma \cap S^{\circ}$ and $\widehat{\Gamma}_Y=\widehat{\Gamma}\cap
\mathbf{N}_0(\mathbb{R})^\circ$. The latter is an arithmetic subgroup
of $\mathbf{N}_0$, therefore $\pi (p(\widehat{\Gamma}_Y))$ is a lattice in $H=\mathrm{Isom}(Y)^{\circ}$ and has finite index in $\pi(\Gamma_Y)$. Since $\Gamma_Y \cap \mathrm{ker}(\pi)$ is finite, $p(\widehat{\Gamma}_Y)$ has finite index in $\Gamma_Y$.

Take $g\in\widehat{\Gamma}_Y$ such that $p(g)$ belongs to the transvection subgroup $T<S^{\circ}$, and write
$\widetilde{\pi}(g)=\mathrm{Res}(A)$ with $A\in\mathbf{B}(L)$.
The image of $p(g)$ in the adjoint group $\overline{\mathbf{S}}_0$ projects trivially to the $\mathbb{R}$-simple factor $\mathbf{B}^{\tau}<\overline{\mathbf{S}}_0$, therefore $A^\tau=1$, which gives $A=1$. Since the morphism $\widetilde{\pi}$ is an isogeny, $p(\widehat{\Gamma}_Y)\cap T$ is finite and has finite
index in $\Gamma\cap T$. Therefore, $\Gamma\cap T$ is finite and has infinite covolume in $T$.
\end{proof}

The following dichotomy follows from the proof of {\itshape(4)}$\Rightarrow${\itshape(1)} in Theorem \ref{teo:criteria-for-subform}.

\begin{corollary}\label{cor:transvection-dichotomy}
Let $M=\Gamma\backslash X$ be an irreducible arithmetic locally symmetric space of non-compact type and let $N=\Lambda\backslash Y\subset M$ be an irreducible finite-volume totally geodesic subspace of non-compact type.
Then $\Gamma\cap T$ is either finite or a lattice in $T$. The latter is equivalent to $N$ being a subform subspace of $M$.
\end{corollary}

In particular, when $\Gamma$ is torsion-free, the existence
of a single non-trivial element of $\Gamma$ in $T$ forces
$\Gamma\cap T$ to be a lattice in $T$.

\begin{remark}\label{rem:examples-subform-or-not}
We may apply Theorem \ref{teo:criteria-for-subform} in order to easily determine whether a totally geodesic subspace is subform or not by looking at the Galois pattern. With the convention described in Section \ref{sec:representing-Galois-patterns} a geodesic subspace is a subform subspace if and only if all the entries in the lower-left part of the matrix (corresponding to elements of $\mathcal{E}^L_{c} \times\mathcal{E}^{\ell}_{nc}$) are equal to zero. With this in mind it is immediate that the Examples \ref{ex:subform} and \ref{ex:extension} are subform subspaces, while Example \ref{ex:weil-res} is not a subform subspace.
\end{remark}

\subsection{Diagonal subspaces}\label{sec:diagonal}
In this section we define a particular class of totally geodesic subspaces for which we can prove the inclusion of trace fields $k\subset K$.

\begin{definition}\label{def:diagonal-subspace}
A totally geodesic subspace $Y$ of a symmetric space $X$ of non-compact type is \emph{diagonal} if the transvection subgroup $T<G=\mathrm{Isom}(X)^{\circ}$ projects to a non-compact subgroup inside every simple factor of $G$. If $M=\Gamma\backslash X$ is a locally symmetric space of non-compact type and $N=\Lambda \backslash Y \subset M$ is a totally geodesic subspace of $M$ such that $Y$ is diagonal in $X$, we say that $N$ is \emph{diagonal} in $M$, that $N\subset M$ is a \emph{diagonal embedding}, and that $\Lambda$ is a \emph{diagonal sublattice} of $\Gamma$.
\end{definition}
It is obvious that the property of being diagonal is an invariant of the commensurability class of the totally geodesic immersion, since it involves only a property of the lift $Y\subset X$ to the universal covers of the immersion $N\subset M$.

Geometrically speaking, if $Y\subset X$ is \emph{not} diagonal, then there exists a decomposition $X=X_1 \times X_2$ such that $Y$ is of the form $Y_1\times \{p\}$ for some totally geodesic subspace $Y_1\subset X_1$ and some point $p\in X_2$. Equivalently, we may identify $Y$ with a totally geodesic subspace in the cartesian product of some \emph{proper} subset of the irreducible factors in the De Rham decomposition of $X$. 

On the other hand if $Y\subset X$ is diagonal then $Y$ projects to a non-compact totally geodesic subspace inside every irreducible factor of the De Rham decomposition of $X$.
Obviously if the De Rham decomposition of $X$ has a single irreducible factor, or equivalently if the Lie group $G=\mathrm{Isom}(X)^{\circ}$ equals $\mathbf{G}(\mathbb{R})^{\circ}$ for some $\mathbb{R}$-simple group $\mathbf{G}$, then any non-compact geodesic subspace $Y\subset X$ is diagonal.

With the machinery of Galois patterns, we can easily characterize diagonal subspaces in the arithmetic setting:
\begin{proposition}\label{prop:diagonal-subspaces-Galois-pattern}
Let $M=\Gamma\backslash X$ be an irreducible, arithmetic, locally symmetric space of non-compact type and $N=\Lambda \backslash Y \subset M$ an irreducible, finite-volume, totally geodesic subspace of non-compact type. Then $N$ is diagonal in $M$ if and only if the Galois pattern $\mathcal{P}$ associated to the morphism $\mu:\mathbf{N}_0\rightarrow \mathbf{L}$ satisfies the following property: for every $\sigma \in \mathcal{E}^{\ell}_{nc}$ there exists $\tau \in \mathcal{E}^{L}_{nc}$ such that $(\tau,\sigma) \in \mathcal{P}$.
\end{proposition}

\begin{proof}
    The group $G=\mathrm{Isom}(X)^{\circ}$ is isomorphic to $\mathbf{V}(\mathbb{R})^{\circ}$ and corresponds to the product of the non-compact simple factors of the group $\mathbf{L}(\mathbb{R})^{\circ}$. The corresponding absolutely simple factors are of the form $\mathbf{A}^{\sigma}$ for $\sigma \in \mathcal{E}^{\ell}_{nc}$. In a similar way, the transvection subgroup $T$ associated to the geodesic subspace $Y \subset X$ is isogenous to $\mathbf{W}(\mathbb{R})^{\circ}$ and corresponds to the product of the noncompact factors of the Lie group $\mathbf{S}(\mathbb{R})^{\circ}$. The corresponding absolutely simple factors of $\mathbf{S}$ are isogenous to the groups of the form $\mathbf{B}^{\tau}$ for $\tau \in \mathcal{E}^{L}_{nc}$, therefore the condition that for every $\sigma \in \mathcal{E}^{\ell}_{nc}$ there exists $\tau \in \mathcal{E}^{L}_{nc}$ such that $(\tau,\sigma) \in \mathcal{P}$ is equivalent to the fact that $T$ projects to a non-compact subgroup inside every non-compact factor of $G=\mathrm{Isom}(X)^{\circ}$.
\end{proof}

\begin{proposition}\label{prop:diagonal-implies-trace-field-inclusion-1}
 Let $M=\Gamma\backslash X$ be an irreducible, arithmetic, locally symmetric space of non-compact type and $N=\Lambda \backslash Y \subset M$ an irreducible, finite-volume, totally geodesic subspace of non-compact type. If $N$ is a diagonal subspace of $M$, then the trace field $k$ of $\Gamma$ is contained in the trace field $K$ of $\Lambda$.  

\end{proposition}

\begin{proof}
 To prove this fact we argue by contradiction and assume that $k\not \subset K$. Then by the Galois correspondence $\mathrm{Gal}(\overline{\mathbb{Q}}/K)\not\subset \mathrm{Gal}(\overline{\mathbb{Q}}/k)$. We choose an element $\eta \in \mathrm{Gal}(\overline{\mathbb{Q}}/K) \setminus \mathrm{Gal}(\overline{\mathbb{Q}}/k).$ 

Since $\eta \not \in \mathrm{Gal}(\overline{\mathbb{Q}}/k)$, there exists $\sigma \in \mathcal{E}^{\ell}_{nc}$ such that $\eta \circ\sigma$ belongs to $\mathcal{E}^{\ell}_{c}$. Applying Proposition \ref{prop:diagonal-subspaces-Galois-pattern}  to the Galois pattern $\mathcal{P}$, we choose an element $\tau \in \mathcal{E}^L_{nc}$ such that $(\tau,\sigma) \in \mathcal{P}$. Since $\eta \in \mathrm{Gal}(\overline{\mathbb{Q}}/K)$, we see that $\eta \circ \tau \in \mathcal{E}^L_{nc}$. Applying Proposition \ref{prop:properties-of-S} {\itshape (1)} we obtain that $(\eta \circ \tau, \eta \circ \sigma)\in \mathcal{E}^L_{nc} \times \mathcal{E}^{\ell}_c$ belongs to $\mathcal{P}$, which contradicts  Proposition \ref{prop:properties-of-S} {\itshape (3)}.
\end{proof}

The converse statement to Proposition \ref{prop:diagonal-implies-trace-field-inclusion-1} is false in general. See Example \ref{ex:non-diagonal-same-trace-field} for a geodesic immersion $N\subset M$ such that $N$ is not diagonal in $M$ for which the trace fields coincide ($k=K$), or Example \ref{ex:non-diagonal-k<K} for the case where $k\subsetneq K$.

\begin{remark}\label{rem:diagonal-from-Galois-pattern}
    In the setting of Theorem \ref{teo:subspaces-arithmetic-2}, the property that $N$ is a diagonal totally geodesic subspace of $M$ can easily be read off from the matrix representing the Galois pattern $\mathcal{P}$ associated to the morphism $\mu:\mathbf{N}_0\rightarrow \mathbf{L}$. Indeed the condition for $N$ to be diagonal in $M$ expressed in Proposition \ref{prop:diagonal-subspaces-Galois-pattern} holds true if and only if in the upper left corner of the matrix (corresponding to pairs of the form $(\tau,\sigma)\in \mathcal{E}^{L}_{nc}\times \mathcal{E}^{\ell}_{nc}$) there is at least one non-zero entry per column. For instance, all the examples discussed in Section \ref{sec:representing-Galois-patterns} are diagonal subspaces.
\end{remark}

We now have the tools to prove the following result, which gives necessary conditions for a totally geodesic subspace to be a subform subspace:

\begin{proposition}\label{prop:necessary-for-subform}
Let $M=\Gamma\backslash X$ be an irreducible, arithmetic, locally symmetric space of non-compact type and $N=\Lambda \backslash Y \subset M$ an irreducible, finite-volume, totally geodesic subspace of non-compact type. If $N$ is a subform subspace of $M$ then it is a diagonal subspace and moreover the trace field $k$ of $\Gamma$ equals the trace field $K$ of $\Lambda$. 
\end{proposition}

\begin{proof}
We first notice that by Proposition \ref{prop:properties-of-S} {\itshape (4)} and Theorem \ref{teo:criteria-for-subform} {\itshape (1)} for any $\sigma \in \mathcal{E}^{\ell}_{nc}$ there exists $\tau \in \mathcal{E}^L_{nc}$ such that $(\tau,\sigma) \in \mathcal{P}$. Applying Propositions \ref{prop:diagonal-subspaces-Galois-pattern} and \ref{prop:diagonal-implies-trace-field-inclusion-1} we see that $N$ is a diagonal subspace of $M$ and that the inclusion $k\subseteq K$ holds true.

We now prove that $K\subseteq k$. By Theorem
\ref{teo:criteria-for-subform}, the map
$\pi\colon\mathbf{S}_0\to\mathbf{W}$ is an isogeny. Since
$\mathbf{W}$ is adjoint,  the kernel of $\pi$ equals the $k$-defined center of $\mathbf{S}_0$.
By commutativity of Figure \ref{fig:commdiagram-2} and surjectivity
of $\widetilde{\pi}$, we have
$$
  \mathrm{ker}(p')=\widetilde{\pi}\bigl(p^{-1}(Z(\mathbf{S}_0))\bigr).
$$
The right-hand side is defined over $k$, since
$p\colon\mathbf{N}_0\to\mathbf{S}_0$ and $Z(\mathbf{S}_0)$ are
defined over $k$ and $\widetilde{\pi}$ is defined over $\mathbb{Q}$.
By Lemma \ref{prop:characterise-trace-field}, the minimal field of
definition of $\ker p'$ is $K$. Thus $K\subseteq k$.
\end{proof}

At this point it is natural to wonder if the converse statement to Proposition \ref{prop:necessary-for-subform} holds, i.e.\ if the condition $k=K$ for a diagonal subspace $N\subset M$ implies that $N$ is a subform subspace in $M$. In general the answer is negative. A counterexample is given in Example \ref{ex:same-field-not-subform-not-diagonal}.

\subsection{The case of reducible lattices}\label{sec:reducible-case-subform}
We now explain how our analysis extends to the case where the ambient lattice $\Gamma$ or the geodesic sublattice $\Lambda$ are not irreducible. The idea is to analyse separately the geodesic immersions of the irreducible factors of $N=\Lambda \backslash Y$ into those of $M=\Gamma \backslash X$.
Up to commensurability we may assume that $\Gamma=\Gamma_1\times\dots\times \Gamma_r$ decomposes as a direct product of irreducible factors $\Gamma_k<G_k$, and $\mathbf{L}=\prod_{k=1}^r \mathbf{L}_k$ is an algebraic $\mathbb{Q}$-group written as a product of $\mathbb{Q}$-simple groups in such a way that $\mathbf{L}_k(\mathbb{R})^{\circ}$ surjects onto $G_k$ with compact kernel. Each group $\mathbf{L}_k$ is of the form $\mathrm{Res}_{\ell_k/\mathbb{Q}}\,\mathbf{A}_k$ for some algebraic number field $\ell_k$ and some absolutely simple group $\mathbf{A}_k$ defined over $\ell_k$, and $\Gamma_k<G_k$ is commensurable with the image of $\mathbf{L}_k(\mathbb{Z}) \cap \mathbf{L}_k(\mathbb{R})^{\circ}$.

By Proposition \ref{prop:geodesic-subspace-to-Q-subgroup-2} there exists a $\mathbb{Q}$-subgroup $\mathbf{N}<\mathbf{L}$ such that the image of $\mathbf{N}(\mathbb{R})^{\circ}$ in $G$ acts on $X$ with totally geodesic orbit equal to $Y$. Now, denote by $\widetilde{\mathbf{N}}$ the universal cover of $\mathbf{N}$ and consider the decomposition $\widetilde{\mathbf{N}}=\prod_{j=1}^s \widetilde{\mathbf{N}}_j$ as a direct product of 
simply connected, almost $\mathbb{Q}$-simple factors. The inclusion $\mathbf{N}<\mathbf{L}$ induces a morphism $\mu:\widetilde{\mathbf{N}}\rightarrow \mathbf{L}$ which has finite kernel. We may assume without loss of generality that for each $j=1,\dots,s$ the group $\widetilde{\mathbf{N}}_j(\mathbb{R})^{\circ}$ is non-compact (compact factors will be mapped in a maximal compact subgroup of $\mathbf{L}(\mathbb{R})^{\circ}$, and thus modding them out will not affect the orbit of the action on $X$).

 We now decompose $\mu$ along the (almost) $\mathbb{Q}$-simple factors of the groups $\widetilde{\mathbf{N}}$ and $\mathbf{L}$. Let us denote by $i_j:\widetilde{\mathbf{N}}_j\rightarrow \widetilde{\mathbf{N}}$ for $j=1\dots s$ the natural inclusion maps of the almost $\mathbb{Q}$-simple factors of $\widetilde{\mathbf{N}}$. Similarly, we denote by $p_k:\mathbf{L}\rightarrow \mathbf{L}_k$, $k=1,\dots,r$ the projection maps onto the $\mathbb{Q}$-simple factors of $\mathbf{L}$.

For each $j=1,\dots,s$, $k=1,\dots,r$, we obtain a $\mathbb{Q}$-defined map
$$\mu_{j,k}=p_{k} \circ \mu \circ i_{j}:\widetilde{\mathbf{N}}_j\rightarrow \mathbf{L}_k.$$

Moreover, each factor of the form $\widetilde{\mathbf{N}}_j$ is of the form $\mathrm{Res}_{L_j/\mathbb{Q}}\,\widetilde{\mathbf{B}}_j$ for some algebraic number field $L_j$ and some simply connected, absolutely almost simple $L_j$-group $\widetilde{\mathbf{B}}_j$. Denoting by $\mathbf{B}_j$ the adjoint group of $\widetilde{\mathbf{B}}_j$, we see that these are precisely the groups of definition of the irreducible factors $\Lambda_j<H_j$ of a geodesic sublattice $\Lambda_1\times \dots \times \Lambda_s$ commensurable with $\Lambda$.

Let us denote by $X_k$ (resp.\ $Y_j$) the symmetric spaces of non-compact type associated to the group $G_k$ (resp.\ $H_j$). Up to commensurability, we may suppose $M=\Gamma \backslash X= M_1 \times \dots \times M_r$ and $N=\Lambda \backslash Y=N_1 \times \dots \times N_s$, where $N_j=\Lambda_j \backslash Y_j$ and $M_k=\Gamma_k\backslash X_k$.

By applying Proposition \ref{prop:Q-subgroup-to-geodesic-subspace-2} to the group $\mu_{j,k}(\widetilde{\mathbf{N}}_j)<\mathbf{L}_k$   for each choice of the indices $j$ and $k$, we obtain that $N_j=\Lambda_j \backslash Y_j$ is realised as a finite-volume totally geodesic subspace of $M_k=\Gamma_k\backslash X_k$, via the map $N_j \rightarrow M_k$ obtained by first immersing $N_j$ into $N$, followed by immersing $N$ into $M$ and finally projecting $M$ onto $M_k$. Notice that the map $\mu_{j,k}$ is either trivial or an isogeny onto its image. In the former case, we have that the image of $N_j$ inside $M_k$ is actually a point, which we always interpret as a subform subspace of $M_k$. 

It is easy to see that $N$ is a subform subspace in $M$ if and only if $N_j$ is a subform subspace of $M_k$ for each $j=1,\dots,s$ and $k=1,\dots,r$. Since  each of the lattices $\Lambda_j$ and $\Gamma_k$ are irreducible, we can apply Theorem \ref{teo:criteria-for-subform} in order to determine whether or not this is the case whenever the morphism $\mu_{j,k}$ is non-trivial.

In this same setting, $N$ is a diagonal subspace of $M$ if and only if for every irreducible factor $M_k$ of $M$ and every simple factor of $\mathrm{Isom}(X_k)^{\circ}$, the transvection group of at least one universal cover $Y_j$ projects nontrivially onto that factor.   This can be determined by computing the Galois patterns for the morphisms $\mu_{j,k}$ and combining them in a block matrix with $s \times r$ blocks that represents the Galois pattern on all the absolutely simple factors of the $\mathbb{Q}$-groups $\mathbf{N}$ and $\mathbf{L}$ that define the arithmetic structure of $\Lambda$ and $\Gamma$ respectively. The requirement for a diagonal subspace becomes that for every column corresponding to a noncompact factor of $\mathbf{L}$ there is at least one nonzero entry corresponding to a noncompact factor of $\mathbf{N}$. Clearly the case where $\mu_{j,k}$ is trivial contributes no nontrivial projection.

\section{More examples}\label{sec:more-examples}

Let us consider examples of totally geodesic subspaces with various behaviours of trace fields and ambient groups.

\begin{example}[Non-subform diagonal subspace with $k=K$]\label{ex:same-field-not-subform-not-diagonal}
Consider the abstract field $L=\mathbb{Q}[t]/(t^3+t^2-2t-1)$. The roots of the irreducible polynomial $p(x)$ are $\alpha_0=2\cos \frac{2\pi}{7}$, $\alpha_1=2\cos \frac{4\pi}{7}$ and $\alpha_2= 2\cos \frac{6\pi}{7}$, which are all real numbers with $\alpha_0>0$ and $\alpha_1,\alpha_2 <0$. Notice that  $\alpha_{i+1}=\alpha_i^2-2$ and $\alpha_{i+2}=\alpha_i^3-3\alpha_i$  for $i \in \mathbb{Z}/3\mathbb{Z}$, therefore $L$ is a totally real Galois extension of $\mathbb{Q}$ with Galois group $\mathcal{G}$ isomorphic to $\mathbb{Z}/3\mathbb{Z}$ that acts by permuting cyclically $\alpha_0$, $\alpha_1$ and $\alpha_2$.

Now we choose an integer $n>1$ such that $n\neq 3$ and consider the following $L$-defined quadratic form in $n+1$ variables:
$$f(x_0,x_1,\dots,x_n)=-tx_0^2+x_1^2+\dots+x_n^2.$$
The three embeddings of $L$ given by $t\mapsto\alpha_i$ yield the following forms:
\begin{align}
f_0(x_0,x_1\dots,x_n)=-\alpha_0x_0^2+x_1^2+\dots+x_n^2 \label{eq:forms-1},\\
f_1(x_0,x_1\dots,x_n)=-\alpha_1x_0^2+x_1^2+\dots+x_n^2 \label{eq:forms-2},\\
f_2(x_0,x_1\dots,x_n)=-\alpha_2x_0^2+x_1^2+\dots+x_n^2   \label{eq:forms-3}.
\end{align}
Notice that since $\alpha_0>0$ while $\alpha_1,\alpha_2<0$ we have that $f_0$ has signature $(n,1)$ while $f_1$ and $f_2$ are positive definite. Moreover the action of the Galois group $\mathcal{G}$ on the coefficients of these forms permutes them cyclically.

We now consider the following $L$-defined quadratic form in $2n+2$ variables: 
$$g(x_0,x_1\dots,x_n,y_0,y_1\dots,y_n)=-(t^2-2)x_0^2+x_1^2+\dots+x_n^2-(t^3-3t)y_0^2+y_1^2+\dots+y_n^2.$$

The three  embeddings of $L$ correspond to the orthogonal direct sums of pairs of forms in $\eqref{eq:forms-1}$, $\eqref{eq:forms-2}$ and $\eqref{eq:forms-3}$: 
\begin{align}
g_0(x_0,x_1\dots,x_n,y_0,y_1\dots,y_n)=f_1(x_0,x_1\dots,x_n)+ f_2(y_0,y_1\dots,y_n) \label{eq:forms-4},\\
g_1(x_0,x_1\dots,x_n,y_0,y_1\dots,y_n)=f_2(x_0,x_1\dots,x_n)+ f_0(y_0,y_1\dots,y_n),\\
g_2(x_0,x_1\dots,x_n,y_0,y_1\dots,y_n)=f_0(x_0,x_1\dots,x_n)+ f_1(y_0,y_1\dots,y_n).
\end{align}
Clearly, $g_0$ is positive definite while $g_1$ and $g_2$ both have signature $(2n+1,1)$, and these forms are cyclically permuted by the $\mathcal{G}$-action on their coefficients. Also, notice that we have natural $\mathbb{Q}(\alpha_0)$-defined morphisms $\phi_k:\mathbf{SO}(f_i) \times \mathbf{SO}(f_j)\rightarrow \mathbf{SO}(g_k)$, whose image is an index-two subgroup of the subgroup of $\mathbf{SO}(g_k)$ which preserves the decomposition $g_k=f_i \oplus f_j$ (for $i,j,k \in \{0,1,2\}$, all distinct). These morphisms are cyclically permuted by the $\mathcal{G}$-action.

Set $\ell=L$, $\mathbf{N}=\mathrm{Res}_{L/\mathbb{Q}}\,\mathbf{SO}(f)$ and $\mathbf{L}=\mathrm{Res}_{\ell/\mathbb{Q}}\,\mathbf{SO}(g)$. We now define a $\mathbb{Q}$-morphism $\mu:\mathbf{N}\rightarrow \mathbf{L}$. By the discussion in Section \ref{sec:rational-morphisms}, it is sufficient to define a $\mathcal{G}$-invariant collection of $\mathbb{Q}(\alpha_0)$-defined morphisms between the absolutely simple factors of these groups. We do this as follows. We consider the set of representatives for the $\mathcal{G}$-actions formed by the pairs $(t\mapsto \alpha_i,t\mapsto\alpha_0) \in \mathcal{E}^L \times \mathcal{E}^{\ell}$ for $i=0,1,2$. Next, we map $\mathbf{SO}(f_1)$ and $\mathbf{SO}(f_2)$ into $\mathbf{SO}(g_0)$ via the morphism $\phi_0$, and $\mathbf{SO}(f_0)$ into $\mathbf{SO}(g_0)$ with the trivial morphism, so that the images of $\mathbf{SO}(f_i)$ for $i=0,1,2$ commute with each other.

By pushing forward these morphisms via the $\mathcal{G}$-action, we obtain the morphism $\mu:\mathbf{N}\rightarrow \mathbf{L}$ that realizes the following Galois pattern:

\begin{center}
\renewcommand{\arraystretch}{1.2}
\begin{tabular}{!{\vrule width 1pt} >{\centering\arraybackslash}c
!{\vrule width 1pt} >{\centering\arraybackslash}p{0.8cm} 
                    |
                    >{\centering\arraybackslash}p{0.8cm}
                    !{\vrule width 1.5pt} 
                    >{\centering\arraybackslash}p{0.8cm}
                    !{\vrule width 0.8pt}
                     >{\centering\arraybackslash}p{0.8cm}
                    !{\vrule width 0.8pt}}

     \noalign{\hrule height 0.8pt} & \multicolumn{2}{c!{\vrule width 1.5pt}}{$\mathcal{E}^{\ell}_{nc}$} 
    & $\mathcal{E}^{\ell}_{c}$ & \\
    \noalign{\hrule height 0.8pt}
    $\mathcal{E}^L_{nc}$ & \cellcolor{teal7} 1 & \cellcolor{purple7} 1 & \cellcolor{yellow} 0 &$\alpha_0$ \\
    \noalign{\hrule height 1.5pt}
    \multirow{2}{*}{$\mathcal{E}^L_{c}$} 
        & \cellcolor{yellow} 0  & \cellcolor{teal7} 1 &  \cellcolor{purple7} 1 & $\alpha_1$ \\
    \cline{2-5}
    & \cellcolor{purple7} 1  & \cellcolor{yellow} 0 & \cellcolor{teal7} 1 & $\alpha_2$ \\
    \noalign{\hrule height 0.8pt}
    &$\alpha_1$ & $\alpha_2$ &$\alpha_0$ &\\
    \noalign{\hrule height 0.8pt}
\end{tabular}
\end{center}

Denoting by $\mathcal{O}$ the ring of integers of the field $L$, we see that the morphism $\mu$ defines a geodesic immersion of hyperbolic $n$-orbifolds commensurable with $N=\Lambda \backslash\mathbb{H}^{n}$, into $(4n+2)$-dimensional orbifolds commensurable with $M=\Gamma \backslash (\mathbb{H}^{2n+1} \times \mathbb{H}^{2n+1})$, where $\Lambda=\mathbf{PSO}(f,\mathcal{O})$ and $\Gamma=\mathbf{PSO}(g,\mathcal{O})$ (notice that the latter is an irreducible lattice). 
Since only the identity element of $\mathcal{G}$ preserves the sets $\mathcal{E}_{nc}^{\ell}$ and $\mathcal{E}_{nc}^{L}$, we see that for both lattices $\Lambda$ and $\Gamma$ the trace field is equal to $\mathbb{Q}(\alpha_0)$.

Finally, we notice that there are entries equal to $1$ in the lower-left part of the matrix that represents the Galois pattern, meaning that there are pairs of the form $(\tau,\sigma)\in \mathcal{E}_c^{L} \times \mathcal{E}_{nc}^{\ell}$ in $\mathcal{P}$. By Theorem \ref{teo:criteria-for-subform}, we obtain that $N$ is \emph{not} a subform subspace in $M$. We moreover notice that $N$ is a diagonal subspace in $M$ by Proposition \ref{prop:diagonal-subspaces-Galois-pattern} (see also Remark \ref{rem:diagonal-from-Galois-pattern}), and therefore we have just constructed a counterexample to the converse of Proposition \ref{prop:necessary-for-subform}. 

\end{example}

\begin{example}[Non-diagonal subspace with $k=K$]\label{ex:non-diagonal-same-trace-field}
For this example we consider the same groups $\mathbf{N}$ and $\mathbf{L}$ defined in the previous Example \ref{ex:same-field-not-subform-not-diagonal} and we only modify the morphism $\mu:\mathbf{N}\rightarrow \mathbf{L}$. 

We again map $\mathbf{SO}(f_2)$ into $\mathbf{SO}(g_0)$ in the obvious way by considering the orthogonal direct sum decomposition $g_0=f_1 \oplus f_2$ in \eqref{eq:forms-4} and defining $$\mathbf{SO}(f_2) \ni M \rightarrow (\mathrm{Id},M)\in \mathbf{SO}(f_1)\times \mathbf{SO}(f_2)< \mathbf{SO}(g_0),$$ however this time we map both $\mathbf{SO}(f_1)$ and $\mathbf{SO}(f_0)$ into $\mathbf{SO}(g_0)$ using the trivial morphism.

By pushing forward these morphisms via the $\mathcal{G}$-action, we obtain a morphism $\mu:\mathbf{N}\rightarrow \mathbf{L}$ that realizes the following Galois pattern: 
\begin{center}
\renewcommand{\arraystretch}{1.2}
\begin{tabular}{!{\vrule width 1pt} >{\centering\arraybackslash}c
!{\vrule width 1pt} >{\centering\arraybackslash}p{0.8cm} 
                    |
                    >{\centering\arraybackslash}p{0.8cm}
                    !{\vrule width 1.5pt} 
                    >{\centering\arraybackslash}p{0.8cm}
                    !{\vrule width 0.8pt}
                     >{\centering\arraybackslash}p{0.8cm}
                    !{\vrule width 0.8pt}}

     \noalign{\hrule height 0.8pt} & \multicolumn{2}{c!{\vrule width 1.5pt}}{$\mathcal{E}^{\ell}_{nc}$} 
    & $\mathcal{E}^{\ell}_{c}$ & \\
    \noalign{\hrule height 0.8pt}
    $\mathcal{E}^L_{nc}$ & \cellcolor{teal7} 1 & \cellcolor{purple7} 0 & \cellcolor{yellow} 0 &$\alpha_0$ \\
    \noalign{\hrule height 1.5pt}
    \multirow{2}{*}{$\mathcal{E}^L_{c}$} 
        & \cellcolor{yellow} 0  & \cellcolor{teal7} 1 &  \cellcolor{purple7} 0 & $\alpha_1$ \\
    \cline{2-5}
    & \cellcolor{purple7} 0  & \cellcolor{yellow} 0 & \cellcolor{teal7} 1 & $\alpha_2$ \\
    \noalign{\hrule height 0.8pt}
    &$\alpha_1$ & $\alpha_2$ &$\alpha_0$ &\\
    \noalign{\hrule height 0.8pt}
\end{tabular}
\end{center}
As in Example \ref{ex:same-field-not-subform-not-diagonal}  the morphism $\mu$ defines a geodesic immersion of hyperbolic $n$-orbifolds commensurable with $N=\Lambda \backslash\mathbb{H}^{n}$, into $(4n+2)$-dimensional orbifolds commensurable with $M=\Gamma \backslash (\mathbb{H}^{2n+1} \times \mathbb{H}^{2n+1})$, where $\Lambda=\mathbf{PSO}(f,\mathcal{O})$ and $\Gamma=\mathbf{PSO}(g,\mathcal{O})$. For both lattices the trace field is equal to $\mathbb{Q}(\alpha_0)$ (i.\ e.\ $k=K$), but in this case by Proposition \ref{prop:diagonal-subspaces-Galois-pattern} (see also Remark \ref{rem:diagonal-from-Galois-pattern}) $N$ is not diagonal in $M$, as the pair $(t\rightarrow \alpha_0, t\rightarrow \alpha_2)$ does not belong to the Galois pattern $\mathcal{P}$. In fact the resulting geodesic immersion lifts to a sequence of geodesic embeddings of the form 
$$\mathbb{H}^n\subset\mathbb{H}^{2n+1}=\mathbb{H}^{2n+1}\times\{p\}\subset \mathbb{H}^{2n+1} \times \mathbb{H}^{2n+1}.$$ 
It follows from Proposition \ref{prop:necessary-for-subform} that $N$ is not a subform subspace in $M$, a fact which can be verified directly by applying Theorem \ref{teo:criteria-for-subform} (see also Remark \ref{rem:examples-subform-or-not}).

\end{example}

\begin{example}[A non-diagonal totally geodesic subspace with a larger trace field]\label{ex:non-diagonal-k<K}

Now we provide another counterexample to the converse of Proposition \ref{prop:diagonal-implies-trace-field-inclusion-1}, this time with the property that the trace field $k$ of $\Gamma$ is a proper subfield of the trace field $K$ of $\Lambda$. We will only slightly modify Example \ref{ex:subform} to make sure that both embeddings of $\ell$ belong to $\mathcal{E}^{\ell}_{nc}$.

Let $\ell$ be the abstract field $\Q[t]/(t^2-2)$ and consider the quadratic forms 
$$g_n(x)=-t\cdot x_0^2+x_1^2+\dots+x_n^2$$ and
$$f_n(x)=-t\cdot x_0^2+x_1^2+\dots+x_n^2+t\cdot x_{n+1}^2,$$ defined on $\ell^{n+1}$ and $\ell^{n+2}$ respectively. It is clear that $g_n$ is obtained by restricting $f_n$ to the subspace $x_{n+1}=0$. 

We choose $n\geq 4$ so that both groups are absolutely almost simple. The form $g_n$ has signature $(n,1)$ at the embedding $t\mapsto \sqrt{2}$ and is positive definite at $t\mapsto -\sqrt{2}$, while $f_n$ has signature $(n+1,1)$ at both embeddings.

We now set $L=\ell$ and
$$
    \mathbf{L} = \mathrm{Res}_{\ell/\Q}\, \mathbf{SO}(f_n),\ \mathbf{N} = \mathrm{Res}_{L/\Q}\, \mathbf{SO}(g_n).
    $$ 

In order to define a $\mathbb{Q}$-morphism $\mu:\mathbf{N}\rightarrow \mathbf{L}$, we fix the field embedding $\sigma_0:t\mapsto \sqrt{2}$ and denote by $\tau_0:t\mapsto \sqrt{2}$, $\tau_1:t\mapsto -\sqrt{2}$ the two field embeddings of $L$. We map $\mathbf{SO}(g_n^{\tau_0})$ into $\mathbf{SO}(f_n^{\sigma_0})$ via
$$\mu_{\tau_0,\sigma_0}:\mathbf{SO}(g_n^{\tau_0})\ni M \rightarrow \begin{pmatrix} M & 0 \\ 0 & 1\end{pmatrix} \in \mathbf{SO}(f_n^{\sigma_0}),$$
while for $\mu_{\tau_1,\sigma_0}:\mathbf{SO}(g_n^{\tau_1})\rightarrow \mathbf{SO}(f_n^{\sigma_0})$ we choose the trivial morphism.

The morphism $\mu:\mathbf{N}\rightarrow \mathbf{L}$ obtained via push-forward by the action of $\mathrm{Gal}(\mathbb{Q}(\sqrt2)/\mathbb{Q})$ has the following Galois pattern:
\begin{center}
\renewcommand{\arraystretch}{1.3}
\begin{tabular}{!{\vrule width 0.8pt}c
                !{\vrule width 0.8pt}
                >{\centering\arraybackslash}p{0.8cm}|
                >{\centering\arraybackslash}p{0.8cm}
                !{\vrule width 1.5pt}c
                !{\vrule width 0.8pt}}
    \noalign{\hrule height 0.8pt}
    & \multicolumn{2}{c!{\vrule width 1.5pt}}
        {$\mathcal{E}^{\ell}_{nc}$} & \\
    \noalign{\hrule height 0.8pt}
    $\mathcal{E}^{L}_{nc}$
        & \cellcolor{teal7} 1 & \cellcolor{yellow} 0
        & $\sqrt{2}$ \\
    \noalign{\hrule height 1.5pt}
    $\mathcal{E}^{L}_{c}$
        & \cellcolor{yellow} 0 & \cellcolor{teal7} 1
        & $-\sqrt{2}$ \\
    \noalign{\hrule height 0.8pt}
    & $\sqrt{2}$ & $-\sqrt{2}$ & \\
    \noalign{\hrule height 0.8pt}
\end{tabular}
\end{center}

It induces a geodesic immersion of hyperbolic $n$-orbifolds commensurable with $N=\Lambda \backslash \mathbb{H}^n$ into orbifolds commensurable with $M=\Gamma \backslash(\mathbb{H}^{n+1}\times \mathbb{H}^{n+1})$, where $\mathcal{O}$ is the ring of integers of $\ell$, $\Lambda=\mathbf{PSO}(g_n,\mathcal{O})$ and $\Gamma=\mathbf{PSO}(f_n,\mathcal{O})$.

The resulting totally geodesic subspaces are non-diagonal: the geodesic immersion lifts to the sequence of geodesic embeddings

$$\mathbb{H}^n\subset\mathbb{H}^{n+1}=\mathbb{H}^{n+1}\times\{p\}\subset \mathbb{H}^{n+1} \times \mathbb{H}^{n+1}.$$ The trace field $K$ of $\Lambda$ equals $\mathbb{Q}(\sqrt{2})$, while the trace field $k$ of $\Gamma$ equals $\mathbb{Q}$, so that $k \subsetneq K$.

\end{example}

\begin{example}[A non-diagonal totally geodesic subspace with a smaller trace field]\label{ex:smaller-trace-field}

All the examples of geodesic immersions $N=\Lambda \backslash Y\subset \Gamma \backslash X= M$ between arithmetic locally symmetric spaces of non-compact type that we have considered up to this point have the property that the trace field $k$ of $\Gamma$ is contained in the trace field $K$ of $\Lambda$. Now we provide an example where the opposite inclusion holds, i.e. \ $K \subsetneq k$.

Consider $\ell = \Q[t]/(t^4-10t^2+1)$, $L = \Q[t]/(t^2-2)$. Let the quadratic form $f$ on $L^{n+1}$, $n \ge 4$, be given by 
$$
f(x)=t\cdot x_0^2+x_1^2+\ldots+x_n^2.
$$

The two $\mathbb{Q}(\sqrt{2})$-defined quadratic forms corresponding to the embeddings $t\xmapsto{\tau_0} -\sqrt{2}$ and $t\xmapsto{\tau_1} \sqrt{2}$  are
\begin{align*}
f^{\tau_0}(x_0,x_1\dots,x_n)=& -\sqrt{2}x_0^2+x_1^2+\dots+x_n^2 \\ 
f^{\tau_1}(x_0,x_1\dots,x_n)=&\ \sqrt{2}x_0^2+x_1^2+\dots+x_n^2 
\end{align*}
and the Galois group $\mathrm{Gal}(L/\mathbb{Q})\cong \mathbb{Z}/2\mathbb{Z}$ acts by permuting them. Notice that $f^{\tau_0}$ has signature $(n,1)$ while $f^{\tau_1}$ is positive definite.

On the other hand, consider the following quadratic form $g$ over $\ell^{n+2}$:
$$
g(x) = \frac{t^2-1}{2t}\cdot x_0^2+x_1^2+\ldots+x_n^2 + \frac{t^2+1}{2t} \cdot x_{n+1}^2.
$$

The field $\ell$ has four embeddings corresponding to $t\mapsto \pm \sqrt{2}\pm \sqrt{3}$. We set 
$$
\sigma_0(t)=-\sqrt{2}-\sqrt{3},\ \sigma_1(t)=-\sqrt{2}+\sqrt{3}, \ \sigma_2(t)=\sqrt{2}-\sqrt{3},\ \sigma_3(t)=\sqrt{2}+\sqrt{3}.$$

The forms corresponding to these embeddings are:
\begin{align*}
g^{\sigma_0}(x)= &-\sqrt{2}x_0^2+x_1^2+\dots+x_n^2-\sqrt{3}x_{n+1}^2\\
g^{\sigma_1}(x)=&-\sqrt{2}x_0^2+x_1^2+\dots+x_n^2+\sqrt{3}x_{n+1}^2\\
g^{\sigma_2}(x)=&\ \sqrt{2}x_0^2+x_1^2+\dots+x_n^2-\sqrt{3}x_{n+1}^2\\
g^{\sigma_3}(x)=&\ \sqrt{2}x_0^2+x_1^2+\dots+x_n^2+\sqrt{3}x_{n+1}^2,
\end{align*}
so that $g^{\sigma_3}$ is positive-definite, $g^{\sigma_1}$ and $g^{\sigma_2}$ have signature $(n+1,1)$ and $g^{\sigma_0}$ has signature $(n,2)$. The Galois group $\mathcal{G}=\mathrm{Gal}(\ell/\mathbb{Q})$ is isomorphic to $\mathbb{Z}/2\mathbb{Z} \times \mathbb{Z}/2\mathbb{Z}$, generated by $\sqrt{2}+\sqrt{3}\mapsto \sqrt{2}-\sqrt{3}$ (which exchanges $g^{\sigma_0}$ with $g^{\sigma_1}$ and $g^{\sigma_2}$ with $g^{\sigma_3}$) and $\sqrt{2}+\sqrt{3}\mapsto -\sqrt{2}+\sqrt{3}$ (which exchanges $g^{\sigma_0}$ with $g^{\sigma_2}$ and $g^{\sigma_1}$ with $g^{\sigma_3}$).

Set $\mathbf{N}=\mathrm{Res}_{L/\mathbb{Q}}\,\mathbf{SO}(f)$, $\mathbf{L}=\mathrm{Res}_{\ell/\mathbb{Q}}\,\mathbf{SO}(g)$. We now define a $\mathbb{Q}$-morphism $\mu:\mathbf{N} \rightarrow \mathbf{L}$ by specifying a $\mathcal{G}$-invariant collection of morphisms from the absolutely simple factors of $\mathbf{N}$ into those of $\mathbf{L}$.
We consider the pair of representatives for the $\mathcal{G}$-action on $\mathcal{E}^{L} \times \mathcal{E}^{\ell}$ given by the pairs $(\tau_0,\sigma_0)$ and $(\tau_1,\sigma_0)$, and define $\mu_{\tau_0,\sigma_0}$ via the block-diagonal embedding
$$
\mathbf{SO}(f^{\tau_0})\ni T\ \longmapsto\ 
\begin{pmatrix} T & 0\\ 0 & 1\end{pmatrix}\in \mathbf{SO}(g^{\sigma_0}).
$$
On the other hand, we set $\mu_{\tau_1,\sigma_0}:\mathbf{SO}(f^{\tau_1})\rightarrow \mathbf{SO}(g^{\sigma_0})$ as the trivial morphism. The push-forward of these morphisms via the $\mathcal{G}$-action defines the morphism $\mu:\mathbf{N} \rightarrow \mathbf{L}$, with associated Galois pattern represented below:

\begin{center}
\renewcommand{\arraystretch}{1.3}
\begin{tabular}{!{\vrule width 0.8pt}c!{\vrule width 1pt} >{\centering\arraybackslash}p{1.5cm} |
                    >{\centering\arraybackslash}p{1.3cm}| 
                    >{\centering\arraybackslash}p{1.3cm} 
                    !{\vrule width 1.5pt}
                    >{\centering\arraybackslash}p{1.3cm}
                    !{\vrule width 0.8pt}
                    >{\centering\arraybackslash}p{0.8cm}
                    !{\vrule width 0.8pt}}
    \noalign{\hrule height 1pt}
    & \multicolumn{3}{c!{\vrule width 1.5pt}}{$\mathcal{E}^\ell_{nc}$}  & $\mathcal{E}^\ell_{c}$ & $\tau_i(t)$ \\
    \noalign{\hrule height 0.8pt}
    $\mathcal{E}^L_{nc}$ & \cellcolor{purple7} 1 & \cellcolor{purple7} 1 & \cellcolor{yellow} 0 & \cellcolor{yellow} 0 &  $-\sqrt{2}$ \\
    \noalign{\hrule height 1.5pt}
    $\mathcal{E}^L_{c}$ & \cellcolor{yellow} 0 & \cellcolor{yellow} 0 & \cellcolor{purple7} 1 & \cellcolor{purple7} 1 & $\sqrt{2}$ \\
    \noalign{\hrule height 0.8pt}
    $\sigma_i(t)$ &$-\sqrt{2}-\sqrt{3}$ &$\sqrt{3}-\sqrt{2}$ & $\sqrt{2}-\sqrt{3}$ &$\sqrt{2}+\sqrt{3}$ & \\
    \noalign{\hrule height 0.8pt}
\end{tabular}
\end{center}

Note that
$$
\mathbf{N}(\mathbb{R})^{\circ}\ \cong\ \mathbf{SO}(f^{\tau_0},\mathbb{R})^{\circ}\times \mathbf{SO}(f^{\tau_1},\mathbb{R})^{\circ} \cong \mathrm{SO}_{n,1}^{\circ} \times \mathrm{SO}_{n+1},
$$
and
\begin{align*}
\mathbf{L}(\mathbb{R})^{\circ} \cong &\ \mathbf{SO}(g^{\sigma_0},\mathbb{R})^{\circ}\times
\mathbf{SO}(g^{\sigma_1},\mathbb{R})^{\circ}\times
\mathbf{SO}(g^{\sigma_2},\mathbb{R})^{\circ}\times
\mathbf{SO}(g^{\sigma_3},\mathbb{R})^{\circ} \\
= &\ \mathrm{SO}_{n,2}^{\circ}\times \mathrm{SO}_{n+1,1}^{\circ}\times \mathrm{SO}_{n+1,1}^{\circ}\times\mathrm{SO}_{n+2}.    
\end{align*}
Denote by $\mathcal{O}_{\ell}$ and $\mathcal{O}_{L}$ the rings of integers of the fields $\ell$ and $L$ respectively, and set

$$
\Lambda=\mathbf{PSO}(f,\mathcal{O}_L),
\qquad
\Gamma=\mathbf{PSO}(g,\mathcal{O}_{\ell}).
$$
Then $\Lambda$ projects to an arithmetic lattice of simplest type in $\mathrm{PSO}_{n,1}$, while $\Gamma$ defines an irreducible arithmetic lattice in $\mathrm{PSO}_{n,2}\times \mathrm{PSO}_{n+1,1}\times \mathrm{PSO}_{n+1,1}$.

The morphism $\mu$ yields totally geodesic immersions of orbifolds commensurable with
$
N=\Lambda\backslash \mathbb{H}^{n}$ into orbifolds commensurable with $$ 
M=\Gamma\backslash\big(\mathbb{X}^{n,2}\times \mathbb{H}^{n+1}\times \mathbb{H}^{n+1}\big),
$$
where $\mathbb{X}^{p,q}$ denotes the symmetric space of $\mathrm{SO}_{p,q}^{\circ}$ (e.g. $\mathbb{X}^{n,1} = \HH^n$). 

This example is primarily interesting due to the fact that the trace field of $\Lambda$ is a proper subfield of the trace field of $\Gamma$. Indeed, the trace fields  of $\Lambda$ and $\Gamma$ are
$$
K=\Q(\sqrt{2}) \subsetneq \Q(\sqrt{2},\sqrt{3})=k.
$$
We also notice that by Proposition \ref{prop:diagonal-implies-trace-field-inclusion-1} the subspace $N$ is \emph{not} a diagonal subspace of $M$, a fact which can be directly verified by applying Proposition \ref{prop:diagonal-subspaces-Galois-pattern} to the Galois pattern (see also Remark \ref{rem:diagonal-from-Galois-pattern}). By Proposition \ref{prop:necessary-for-subform} it is also clear that $N$ is not a subform subspace of $M$.
\end{example}

\section{Good trace fields}\label{sec:good-trace-fields}
In this section we restrict our attention to a particular setting where the property of being a subform subspace is completely controlled by the relation between the trace fields.
As usual we consider an arithmetic lattice $\Gamma<G\cong\mathbf{G}(\mathbb{R})^{\circ}$, where $G$ is a connected, adjoint, semisimple Lie group with no compact factors, and denote by $\ell$ its field of definition and by $\mathbf{A}$ its group of definition. We want to single out the case where the following two conditions are satisfied:
\begin{enumerate}
\item the Vinberg group $\mathbf{V}$ (defined over the trace field $k$ of $\Gamma$) is an admissible $k$-form of the real algebraic group $\mathbf{G}$ (in the sense that $\mathbf{V}(\mathbb{R})^{\circ}\cong G$ at precisely one embedding $\alpha:k\rightarrow \mathbb{R}$ and is compact at all other embeddings);
\item the lattice $\Gamma<\mathbf{V}(\mathbb{R})^{\circ}$ is commensurable with the group of integer points $\mathbf{V}(\mathcal{O}_k)\cap \mathbf{V}(\mathbb{R})^{\circ}$.
\end{enumerate}
This is done as follows:
\begin{definition}\label{def:good-trace-fields}
 An irreducible arithmetic lattice $\Gamma<G\cong \mathbf{G}(\mathbb{R})^{\circ}$ with field of definition $\ell$ has a \emph{good trace field} if there exists a subfield $f\subset \ell$ and an embedding $\alpha:f\rightarrow \mathbb{C}$ such that the set $\mathcal{E}^{\ell}_{nc}$ of non-compact embeddings of $\ell$ consists precisely of those that extend the embedding $\alpha$.  
\end{definition}
The property of having a good trace field is obviously invariant under commensurability.
Notice that with the definition above the field $f$ is forced to be totally real, so that in particular the embedding $\alpha$ takes values in $\mathbb{R}$. If $f$ were to have a complex embedding then this embedding would have to be exactly the embedding $\alpha$. However in this case the conjugate embedding $\overline{\alpha}:f\rightarrow \mathbb{C}$ can only extend to non-compact embeddings of $\ell$, resulting in a contradiction.

It is rather easy to see that an arithmetic lattice satisfies conditions (1) and (2) above if and only if it has a good trace field.  Indeed restriction of scalars from $\ell$ to $\mathbb{Q}$ of the group of definition $\mathbf{A}$  factors through restriction of scalars from $\ell$ to $f$, therefore by setting $\mathbf{D}=\mathrm{Res}_{\ell/f}\, \mathbf{A}$ we obtain
\begin{equation}\label{eq:factor-res-of-scalars}
\mathbf{L} \cong \mathrm{Res}_{\ell/\mathbb{Q}}\,\mathbf{A}=\mathrm{Res}_{f/\mathbb{Q}}\,\mathbf{D}
\end{equation}
so that $$\mathbf{L}(\mathbb{R})^{\circ}=\mathrm{Res}_{f/\mathbb{Q}}\,\mathbf{D}(\mathbb{R})^{\circ}\cong \prod_{\sigma\in \mathcal{E}^f}\mathbf{D}^{\sigma}(\mathbb{R})^{\circ}$$ 
has exactly one non-compact factor all of whose $\mathbb{R}$-simple factors are non-compact corresponding to the embedding $\alpha:f\rightarrow \mathbb{R}$. All other factors are instead compact. By Galois correspondence the trace field is easily seen to be $k=\alpha(f)$ and the ambient group $\mathbf{V}$ is naturally identified with the algebraic $k$-group $\mathbf{D}^{\alpha}$. Since restriction of scalars preserves the commensurability class of the integer points and $\Gamma<\mathbf{L}(\mathbb{R})^{\circ}$ is commensurable with the group $\mathbf{L}(\mathbb{Z})\cap\mathbf{L}(\mathbb{R})^{\circ}$, its projection to $\mathbf{D}^{\alpha}(\mathbb{R})^{\circ}=\mathbf{V}(\mathbb{R})^{\circ}$ is commensurable with $\mathbf{V}(\mathcal{O}_k)\cap \mathbf{V}(\mathbb{R})^{\circ}$. 

In the other direction, if conditions (1) and (2) above hold true then the Vinberg group $\mathbf{V}$ is obtained via restriction of scalars from an absolutely simple group $\mathbf{A}$ defined over some abstract number field $\ell=\mathbb{Q}[x]/(p(x))$ that contains an abstract copy $f$ of $k$ (see \cite[\S 3.1.2]{Tits}). We may then take $\ell$ to be the field of definition, while $\mathbf{A}$ is the group of definition. The abstract field of definition is then the field $f\subset \ell$, and the embedding $\alpha:f\rightarrow \mathbb{C}$ is the unique embedding that extends to non-compact embeddings of $\ell$.

\begin{definition}
Given an arithmetic lattice $\Gamma<G$ with good trace field as in Definition \ref{def:good-trace-fields}, the field $f\subset \ell$ is called the \emph{restricted field of definition} and the algebraic $f$-group $\mathbf{D}=\mathrm{Res}_{\ell/f}\,\mathbf{A}$ is called the \emph{restricted group of definition}.    
\end{definition}

Denoting by $\overline{\ell}$ the Galois closure of $\ell/\mathbb{Q}$, by $\overline{f}$ the Galois closure of $f/\mathbb{Q}$ and using Galois correspondence we obtain a short exact sequence:
\begin{equation}\label{eq:short-exact-Galois-2}
1\rightarrow \mathrm{Gal}(\overline{\ell}/\overline{f})\rightarrow \mathrm{Gal}(\overline{\ell}/\mathbb{Q})\rightarrow \mathrm{Gal}(\overline{f}/\mathbb{Q})\rightarrow 1.
\end{equation}

The set $\mathcal{E}^{\ell}$ of field embeddings of $\ell$ admits a natural partition into $m$ subsets of $d$ elements, where $d=[\ell:f]$ and $m=[f:\mathbb{Q}]$. Two embeddings $\sigma_1,\sigma_2:\ell\rightarrow \mathbb{C}$ are equivalent (and belong to the same element of the partition) if and only if they coincide on the subfield $f\subset \ell$. The group $\mathrm{Gal}(\overline{\ell}/\mathbb{Q})$ clearly acts in a way that preserves this partition, with the group $\mathrm{Gal}(\overline{\ell}/\overline{f})$ preserving each element of the partition (i.\ e.\ mapping any embedding to an equivalent one), while the action of $\eta \in \mathrm{Gal}(\overline{\ell}/\mathbb{Q})$ on the partition is determined by its restriction to $\overline{f}$, i.\ e.\ by the projection onto the right factor in \eqref{eq:short-exact-Galois-2}.

\subsection*{Examples}
Clearly if $\Gamma<G$ is an irreducible arithmetic lattice with field of definition $\ell$ such that all the embeddings of $\ell$ are non-compact one may choose $f=\mathbb{Q}$ as a restricted field of definition, and therefore $\Gamma$ has a good trace field equal to $\mathbb{Q}$. This is always the case when the lattice $\Gamma$ is non-uniform (i.e.\ the locally symmetric space $M=\Gamma \backslash X$ is non compact).

However not all arithmetic lattices have good trace fields. For instance consider the lattice $\Gamma\cong\mathbf{PSO}(g,\mathcal{O})<\mathrm{PSO}_{2n+1,1} \times \mathrm{PSO}_{2n+1,1}$ constructed in Examples \ref{ex:same-field-not-subform-not-diagonal} and \ref{ex:non-diagonal-same-trace-field}. Its field of definition $\ell=\mathbb{Q}[t]/(t^3+t^2-2t-1)$ is a Galois extension of $\mathbb{Q}$ with Galois group $\mathcal{G}=\mathrm{Gal}(\ell/\mathbb{Q})$ isomorphic to $\mathbb{Z}/3\mathbb{Z}$. By the Galois correspondence there is no proper intermediate subfield between $\mathbb{Q}$ and $\ell$. The field $\ell$ has two non-compact embeddings and one compact embedding. Since there is a compact embedding the field $\mathbb{Q}$ cannot be a restricted field of definition. Similarly, the presence of more than one non-compact embedding implies that $\ell$ cannot be a restricted field of definition.

Similarly, the lattice $\Gamma\cong\mathbf{PSO}(g,\mathcal{O})<\mathrm{PSO}_{n,2} \times \mathrm{PSO}_{n+1,1}\times \mathrm{PSO}_{n+1,1}$ with $\ell = \Q[t]/(t^4-10t^2+1)$ constructed in Example \ref{ex:smaller-trace-field} has a ``bad'' trace field. Indeed the extension $\ell/\mathbb{Q}$ is Galois with Galois group $\mathrm{Gal}(\ell/\mathbb{Q})$ isomorphic to $\mathcal{G}=\mathbb{Z}/2\mathbb{Z} \times \mathbb{Z}/2\mathbb{Z}$. The set of embeddings of $\ell$ consists of three non-compact embeddings and a single compact one, and no non-trivial subgroup of $\mathcal{G}$ preserves this partition. This implies that no proper subfield of $\ell$ can be chosen as restricted field of definition. On the other hand the presence of multiple non-compact embeddings of $\ell$ implies that $\ell$ itself cannot be a restricted field of definition.

On the other hand, under very general hypotheses on the connected Lie group $G$, all arithmetic lattices in $G$ have a good trace field. We prove two simple results in this direction.

\begin{proposition}\label{prop:absolutely-simple-implies-good-trace-field}
Let $G=\mathbf{G}(\mathbb{R})^{\circ}$ be a connected Lie group such that the algebraic $\mathbb{R}$-group $\mathbf{G}$ is absolutely simple. Then any arithmetic lattice $\Gamma<G$ has a good trace field.
\end{proposition}

\begin{proof}
Denote by $\ell$ the field of definition of $\Gamma$ and by $\mathbf{A}$ its group of definition. Since $\mathbf{G}$ is absolutely simple by Remark \ref{rem:absolutely-simple-case} the field $\ell$ is totally real and the group $\mathrm{Res}_{\ell/\mathbb{Q}}\,\mathbf{A}$ has a unique non-compact absolutely simple factor corresponding to a single non-compact embedding $\sigma_0:\ell\rightarrow \mathbb{R}$. We may therefore set $f=\ell$ and $\alpha=\sigma_0$.
\end{proof}

Let us now assume that $G=\mathbf{G}(\mathbb{R})^{\circ}$ where $\mathbf{G}$ is $\mathbb{R}$-simple but not absolutely simple. In all these cases the group $\mathbf{G}$ is in fact obtained via restriction of scalars from an absolutely simple algebraic $\mathbb{C}$-group $\mathbf{F}$ and $G\cong \mathbf{F}(\mathbb{C})$ has a complex Lie group structure (type IV in the notation of \cite[Table 4, p.~516]{Helgason}). 
The most interesting (and simple) example is the one where $X=\mathbb{H}^3$, $G=\mathrm{PSO}_{3,1}(\mathbb{R})\cong \mathrm{PSL}_2(\mathbb{C})$ and $\mathbf{F}=\mathbf{PGL}_2$ as $\mathbf{PSO}_{3,1}$ is isomorphic as a real algebraic group to $\mathrm{Res}_{\mathbb{C}/\mathbb{R}}\, \mathbf{PGL}_2$.

\begin{proposition}\label{prop:R-simple-when-good-trace-field}
Let $G=\mathbf{G}(\mathbb{R})^{\circ}$ be a connected Lie group such that the algebraic $\mathbb{R}$-group $\mathbf{G}$ is $\mathbb{R}$-simple but not absolutely simple. An arithmetic lattice $\Gamma<G$ has a good trace field if and only if its field of definition $\ell$ contains an index-two subfield.
\end{proposition}

\begin{proof}
By Remark \ref{rem:totally-real-field-of-def} the field $\ell$ necessarily has a single complex place corresponding to a pair of complex-conjugate embeddings $\sigma,\overline{\sigma}:\ell\rightarrow \mathbb{C}$, and all the remaining embeddings are real. In particular, all proper subfields of $\ell$ are necessarily totally real. Let $\mathbf{A}$ denote the group of definition of $\Gamma$. The groups $\mathbf{A}^{\sigma}$ and $\mathbf{A}^{\overline{\sigma}}$ are forms of the complex algebraic group $\mathbf{F}$, so that we obtain the Lie group isomorphisms:
$$\mathbf{A}^{\sigma}(\mathbb{C})\cong \mathbf{A}^{\overline{\sigma}}(\mathbb{C})\cong \mathbf{F}(\mathbb{C})\cong \mathbf{G}(\mathbb{R})\cong G,$$
while at any other embedding $\tau:\ell \rightarrow \mathbb{R}$ the group $\mathbf{A}^{\tau}(\mathbb{R})$ is compact, so that $\mathcal{E}^{\ell}_{nc}=\{\sigma,\overline{\sigma}\}$.

Assume that the field $\ell$ has an index-two subfield $f$, so that $\ell\cong f[t]/(t^2-a)$ for some $a \in f$. Then $f$ is the unique index-two subfield of $\ell$, and there is exactly one embedding $\tau_0:f\rightarrow \mathbb{R}$ such that $a^{\tau_0}<0$ which extends to $\sigma,\overline{\sigma}:\ell\rightarrow \mathbb{C}$, while for any other embedding $\tau:f\rightarrow \mathbb{R}$ one has $a^{\tau}>0$, so that $\tau$ extends to a compact embedding of $\ell$ into $\mathbb{R}$. This implies that we may choose the field $f$ as the restricted field of definition, together with the embedding $\alpha=\tau_0$ in order to show that $\Gamma$ has a good trace field equal to $k=\alpha(f)$.

Conversely if the trace field is good, then $\mathcal{E}^{\ell}_{nc}=\{\sigma,\overline{\sigma}\}$ is precisely the set of extensions of one embedding of $f$, which immediately gives $[\ell: f]=2$.
\end{proof}

We now prove the main result of this section:

\begin{theorem}\label{teo:immersions-good-trace-fields}
Let $M=\Gamma\backslash X$ be an irreducible, arithmetic, locally symmetric space of non-compact type, and $\Lambda\backslash Y=N\subset M$ an irreducible, finite-volume, totally geodesic subspace of non-compact type. 
Assume that $\Gamma<\mathrm{Isom}(X)^{\circ}$ has good trace field $k$ and let $K$ denote the trace field of $\Lambda$. Then
\begin{enumerate}
    \item $k\subseteq K$,
    \item $N$ is a subform subspace in $M$ if and only if $k=K$.
\end{enumerate}
\end{theorem}

\begin{proof}
Let $f\subset \ell$ denote the restricted field of definition of $\Gamma$ and $\mathbf{D}=\mathrm{Res}_{\ell/f}\, \mathbf{A}$ denote its restricted group of definition. By hypothesis there exists a unique field embedding $\alpha:f\rightarrow \mathbb{R}$ such that the group $\mathbf{D}^{\alpha}(\mathbb{R})$ is noncompact.

We begin by proving item {\itshape (1)}. Arguing by contradiction we assume that $k\not\subset K$. Denoting by $\ell$ and $L$ the fields of definition of $\Gamma$ and $\Lambda$ respectively, it follows that $\mathrm{Gal}(\overline{\mathbb{Q}}/K) \not\subset \mathrm{Gal}(\overline{\mathbb{Q}}/k)$, so that we may choose a field embedding $\eta \in \mathrm{Gal}(\overline{\mathbb{Q}}/K) \setminus \mathrm{Gal}(\overline{\mathbb{Q}}/k)$. By Proposition \ref{prop:properties-of-S} {\itshape (5)} there exists a pair $(\tau,\sigma)\in\mathcal{E}^L_{nc} \times \mathcal{E}^{\ell}_{nc}$ that belongs to the Galois pattern $\mathcal{P}\subset \mathcal{E}^{L}\times \mathcal{E}^{\ell}$ associated to the geodesic immersion $N\subset M$, and by Proposition \ref{prop:properties-of-S} {\itshape (1)} also the pair $(\eta \circ \tau,\eta \circ \sigma)$ belongs to the Galois pattern $\mathcal{P}$. Since $\eta$ belongs to $\mathrm{Gal}(\overline{\mathbb{Q}}/K)$ it follows that $\eta \circ \tau$ belongs to $\mathcal{E}^{L}_{nc}$. Since $\eta$ does not belong to $\mathrm{Gal}(\overline{\mathbb{Q}}/k)$ we see that $$(\eta \circ \sigma)_{|f}=\eta\circ \alpha:f\rightarrow \mathbb{R}$$ and $\alpha:f \rightarrow \mathbb{R}$ are distinct embeddings of the field $f$, from which we obtain that $\eta \circ \sigma \in \mathcal{E}^{\ell}_c$. This contradicts Proposition \ref{prop:properties-of-S} {\itshape (3)}.

For item {\itshape(2)}, Proposition \ref{prop:necessary-for-subform} implies that if $N$ is a subform subspace in $M$ then $k=K$. For the opposite implication, we assume that $N$ is not a subform subspace in $M$. By Theorem \ref{teo:criteria-for-subform} the Galois pattern $\mathcal{P}\subset \mathcal{E}^{L}\times \mathcal{E}^{\ell}$ associated to this immersion contains a pair $(\tau,\sigma)\in \mathcal{E}^L_{c} \times \mathcal{E}^{\ell}_{nc}$. Since $\mathcal{G}=\mathrm{Gal}(\overline{\mathbb{Q}}/\mathbb{Q})$ acts transitively on $\mathcal{E}^{L}$, we may choose $\eta \in \mathcal{G}$ such that $\eta \circ \tau \in \mathcal{E}^{L}_{nc}$. In particular $\eta$ does not belong to $\mathrm{Gal}(\overline{\mathbb{Q}}/K)$. By Proposition \ref{prop:properties-of-S} {\itshape (1)} the pair $(\eta\circ \tau,\eta\circ\sigma)$ belongs to $\mathcal{P}$ and Proposition \ref{prop:properties-of-S} {\itshape (3)} implies that $\eta \circ \sigma \in \mathcal{E}^{\ell}_{nc}$. It follows that $\eta \circ \sigma$ restricts to the embedding $\alpha$ on the restricted field of definition $f$, which implies that $\eta$ belongs to $\mathrm{Gal}(\overline{\mathbb{Q}}/k)$. We have thus shown that $\mathrm{Gal}(\overline{\mathbb{Q}}/K) \subsetneq \mathrm{Gal}(\overline{\mathbb{Q}}/k)$, and by the Galois correspondence we conclude that $k \subsetneq K$.
\end{proof}

\begin{remark}\label{rem:ambient-good-trace-field-properties}
One may wonder if the hypothesis that an arithmetic lattice $\Gamma$ has a good trace field forces totally geodesic subspaces of $M=\Gamma\backslash X$ to be diagonal. By Theorem \ref{teo:immersions-good-trace-fields} if $N=\Lambda \backslash Y$ is a totally geodesic subspace of $M$ such that the trace field $k$ of $\Gamma$ equals the trace field $K$ of $\Lambda$ then $N$ is a subform subspace of $M$ and therefore it is diagonal by Proposition \ref{prop:necessary-for-subform}. 

Instead if $k \subsetneq K$ both situations may occur. Indeed in Examples \ref{ex:weil-res} and \ref{ex:non-diagonal-k<K} both the ambient lattice $\Gamma$ and the geodesic sublattice $\Lambda$ have a good trace field, either because the Lie groups that contain them arise from the real points of an absolutely simple group, or because all the embeddings of the field of definition are non-compact. In Example \ref{ex:weil-res} the geodesic subspace $N$ is diagonal while in Example \ref{ex:non-diagonal-k<K} it is not.
\end{remark}

A consequence of Theorem \ref{teo:immersions-good-trace-fields} is that in the irreducible case a non-compact arithmetic locally symmetric space can only be geodesically immersed as a subform subspace.

\begin{proposition}\label{prop:noncompact-subform-only}
Let $M=\Gamma\backslash X$ be an irreducible, arithmetic, locally symmetric space of non-compact type and $N=\Lambda \backslash Y \subset M$ an irreducible, finite-volume, totally geodesic subspace of non-compact type. If $N$ is non compact (i.e.\ $\Lambda$ is non-uniform) then $N$ is a subform subspace of $M$ (and is therefore diagonal by Proposition \ref{prop:necessary-for-subform}).
\end{proposition}

\begin{proof}
Since $\Lambda$ is non-uniform it follows that $\Gamma$ is non-uniform, therefore all the embeddings of the fields of definition of $\Lambda$ and $\Gamma$ are non-compact (i.e.\ $\mathcal{E}^L_{nc}=\mathcal{E}^L$ and $\mathcal{E}^{\ell}_{nc}=\mathcal{E}^{\ell}$). In particular both $\Gamma$ and $\Lambda$ have a good trace field equal to $\mathbb{Q}$. By Theorem \ref{teo:immersions-good-trace-fields}, $N$ is a subform subspace of $M$.
\end{proof}

Notice that Proposition \ref{prop:noncompact-subform-only} can be inferred from the Superrigidity Theorem whenever $\Lambda$ is a non-uniform lattice in a semisimple Lie group of rank $>1$ (see \cite[Corollary 16.4.1- Warning 16.4.3]{Morris}). The main advantage of our approach is that it extends these conclusions also to the rank-one case.

We conclude this section with a useful statement about arithmetic lattices with bad trace field in $\mathbb{R}$-simple but not absolutely simple groups.

\begin{proposition}\label{prop:bad-trace-field}
Let $\mathbf{G}$ be a $\mathbb{R}$-simple but non absolutely simple algebraic group, and $\Gamma<G=\mathbf{G}(\mathbb{R})^{\circ}$ an arithmetic lattice with bad trace field $k$. Then the field $k$ is not totally real.
\end{proposition}

\begin{proof}
By Proposition \ref{prop:R-simple-when-good-trace-field} the field of definition $\ell$ of $\Gamma$ contains no index-two subfield. Denote by $\mathbf{A}$ the group of definition of $\Gamma$. We fix a complex embedding $\sigma:\ell \rightarrow \mathbb{C}$ and consider the field $h=\sigma(\ell)\cap \mathbb{R}$.  Notice that $\sigma(\ell)$ is generated over $h$ by a finite number of elements of the form $\mathrm{tr}(\mathrm{Ad}(\gamma_i))$ where $\gamma_i \in \Gamma<\mathbf{A}^{\sigma}(\mathbb{C})$. If all fields of the form $\mathbb{Q}(\mathrm{tr}(\mathrm{Ad}(\gamma_i)))$ were proper subfields of $\sigma(\ell)$ then they would be totally real, therefore we would have that $\sigma(\ell)\subset \mathbb{R}$, contradicting the fact that $\sigma$ is a complex embedding.

We may thus assume that $\sigma(\ell)=h(\beta)$ where $\beta=\mathrm{tr}(\mathrm{Ad}(\gamma))$ for some $\gamma \in \Gamma<\mathbf{A}^{\sigma}(\mathbb{C})$.
Since the extension $h(\beta)/h$ is not quadratic we see that the minimal polynomial of $\beta$ over $h$ has a pair of complex roots $\beta, \overline{\beta}$ and a finite set $\{\beta_1,\dots,\beta_r\}$ of real roots. The extension $h(\beta)/h$ has both real and complex embeddings and therefore is not a Galois extension. We denote by $\overline{h(\beta)}$ its Galois closure. Since the extension $h(\beta)/h$ is not quadratic it follows that complex conjugation is not an automorphism of $h(\beta)$. In particular $\overline{\beta}$ does not belong to $h(\beta)$ and we obtain the following sequence of field extensions:

$$h \subsetneq h(\beta) \subsetneq h(\beta,\overline{\beta})\subset \overline{h(\beta)},$$
where $h(\beta)$ is a proper subfield of $h(\beta,\overline{\beta})$. 
It follows that there is a non-trivial field embedding $\tau:h(\beta,\overline{\beta})\rightarrow \overline{h(\beta)}$ that restricts to the identity on $h(\beta)$. Following this fact, $\tau(\beta)=\beta$ while $\tau(\overline{\beta})$ is a real number in the set $\{\beta_1,\dots,\beta_r\}$, and $\tau(\beta+\overline{\beta})$ is not a real number. However $\beta+\overline{\beta}$ is precisely the adjoint trace of $\gamma$, now seen as an element of $\Gamma<\mathrm{Res}_{\mathbb{C}/\mathbb{R}}\mathbf{F}(\mathbb{R})=G$, i.e. it is an element of the trace field $k$ of $\Gamma$. It follows that the trace field $k$ has a complex embedding, and therefore it is not totally real.
\end{proof}

The Proposition above has some interesting consequences when dealing with geodesic immersions between lattices contained in $\mathbb{R}$-simple groups.

\begin{proposition}\label{prop:obstruction-for-subform}
Let $\mathbf{G}$ be an absolutely simple algebraic $\mathbb{R}$-group and $\mathbf{H}$ an $\mathbb{R}$-simple but non absolutely simple algebraic $\mathbb{R}$-group. Let $\Gamma<G=\mathbf{G}(\mathbb{R})^{\circ}$ and $\Lambda<H=\mathbf{H}(\mathbb{R})^{\circ}$ be arithmetic lattices, with $\Lambda$ having a bad trace field. If $N=\Lambda\backslash Y$ is a totally geodesic subspace of $M=\Gamma \backslash X$, then $N$ is not a subform subspace of $M$.
\end{proposition}

\begin{proof}
By Proposition \ref{prop:absolutely-simple-implies-good-trace-field} the lattice $\Gamma$ has a good trace field, and therefore Theorem \ref{teo:immersions-good-trace-fields} applies. By Proposition \ref{prop:bad-trace-field} the trace field $K$ of $\Lambda$ is not totally real, while the trace field $k$ of $\Gamma$ is totally real. It follows that $k \subsetneq K$, and therefore $N$ is not a subform subspace of $M$.
\end{proof}

Proposition \ref{prop:obstruction-for-subform} applies to geodesic immersions of $3$-dimensional hyperbolic orbifolds into hyperbolic orbifolds (of any kind). An arithmetic hyperbolic lattice of type-III is a lattice $\Lambda<\mathrm{PSL}_2(\mathbb{C})=\mathrm{Isom}(\mathbb{H}^3)^{\circ}$ whose invariant trace field contains no index-two subfield (see \cite[\S 3.3]{BBKS}). The invariant trace field is simply the field of definition of $\Lambda$ in our terminology, so by Proposition \ref{prop:R-simple-when-good-trace-field} these are precisely the arithmetic lattices acting on $\mathbb{H}^3$ with bad trace field. 

Assume that $N=\Lambda\backslash \mathbb{H}^3$ is realized as a totally geodesic subspace inside an arithmetic hyperbolic orbifold of the form $M=\Gamma \backslash \mathbb{H}^n(\mathbb{K})$ with $\mathbb{K}=\mathbb{R},\mathbb{C},\mathbb{H}$ or $\mathbb{O}$. Then the isometry group of $\mathbb{H}^n(\mathbb{K})$ is $G=\mathbf{G}(\mathbb{R})^{\circ}$ with $\mathbf{G}$ absolutely almost simple, and $\Gamma$ has a good trace field. By Proposition \ref{prop:obstruction-for-subform} $N$ cannot be a subform subspace in $M$. Examples of geodesic immersions of this kind with $\Gamma$ a $7$-dimensional real-hyperbolic trialitarian lattice were constructed in \cite[\S 3.4]{BBKS} and \cite{BSS24}.

\subsection{When both trace fields are good}\label{sec:both-fields-good}
The construction and analysis of geodesic immersions of the form $N=\Lambda\backslash Y\subset \Gamma \backslash X=M$ becomes particularly transparent whenever both the ambient lattice $\Gamma$ and the geodesic sublattice $\Lambda$ are irreducible and have good trace field. We now explain what we mean in greater detail.

Let us denote by $f$ and $\mathbf{D}$ respectively the restricted field and group of definition of $\Gamma$, and similarly by $F$ and $\mathbf{E}$ the restricted field and group of definition of $\Lambda$. By Proposition \ref{prop:geodesic-subspace-to-Q-simple-subgroup} the geodesic immersion of $N$ into $M$ is associated to a $\mathbb{Q}$-morphism

\begin{equation}\label{eq:Q-morphism-good-trace-field}\mu:\mathrm{Res}_{F/\mathbb{Q}}\,\widetilde{\mathbf{E}} \rightarrow \mathrm{Res}_{f/\mathbb{Q}}\,\mathbf{D}.\end{equation}
Both restricted fields of definition have a single non-compact embedding for which $\mathbf{D}^{\sigma_0}(\mathbb{R})$ and $\mathbf{E}^{\tau_0}(\mathbb{R})$ are non-compact Lie groups, so that $\mathcal{E}^f_{nc}=\{\sigma_0\}$ and $\mathcal{E}^F_{nc}=\{\tau_0\}$. The trace fields of $\Gamma$ and $\Lambda$ are $k=\sigma_0(f)$ and $K=\tau_0(F)$ respectively. Moreover by Theorem \ref{teo:immersions-good-trace-fields} the inclusion $k\subset K$ holds true. We may therefore embed the abstract field $f$ into $F$ via
\begin{equation}\label{eq:field-inclusion-good-trace-field}
f\cong \sigma_0(f)=k\subset K = \tau_0(F)\cong F,\end{equation} 
and similarly we may identify the restricted groups of definition with the ambient groups, i.e. \ $\mathbf{W} \cong \mathbf{E}^{\tau_0}$, $\mathbf{V}\cong \mathbf{D}^{\sigma_0}$. 
Restriction of field embeddings from $F$ to $f$ yields a natural map  $\mathrm{res}:\mathcal{E}^{F}\rightarrow \mathcal{E}^f$ which is equivariant with respect to the action of $\mathcal{G}=\mathrm{Gal}(\overline{F}/\mathbb{Q})$ on $\mathcal{E}^F$ and $\mathcal{E}^f$, and $\mathrm{res}(\tau_0)=\sigma_0$. Moreover the inclusion $f\subset F$ and the restriction map extend to their Galois closure, yielding a short exact sequence of Galois groups. This can be combined with the short exact sequences \eqref{eq:short-exact-Galois-2} for $\Gamma$ and $\Lambda$ to yield the following diagram:

\begin{figure}[htbp]
\centering
\begin{tikzpicture}[
  >=Latex,
  every path/.style={draw,->,line width=0.55pt},
  every node/.style={inner sep=2pt}
]
  \matrix (m) [
    matrix of math nodes,
    row sep=9mm,
    column sep=8mm,
    nodes={anchor=center}
  ] {
    & & & 1 & \\
    & & & \operatorname{Gal}(\overline{F}/\overline{f}) & \\
    1 & \operatorname{Gal}(\overline{L}/\overline{F})
      & \operatorname{Gal}(\overline{L}/\mathbb{Q})
      & \operatorname{Gal}(\overline{F}/\mathbb{Q}) & 1 \\
    1 & \operatorname{Gal}(\overline{\ell}/\overline{f})
      & \operatorname{Gal}(\overline{\ell}/\mathbb{Q})
      & \operatorname{Gal}(\overline{f}/\mathbb{Q}) & 1 \\
    & & & 1 & \\
  };

  \foreach \j/\k in {1/2,2/3,3/4,4/5} {
    \draw (m-3-\j.east) -- (m-3-\k.west);
  }

  \foreach \j/\k in {1/2,2/3,3/4,4/5} {
    \draw (m-4-\j.east) -- (m-4-\k.west);
  }

  \draw (m-1-4.south) -- (m-2-4.north);
  \draw (m-2-4.south) -- (m-3-4.north);
  \draw (m-3-4.south) -- node[midway,right,font=\scriptsize,draw=none]
         {$\operatorname{res}$} (m-4-4.north);
  \draw (m-4-4.south) -- (m-5-4.north);
\end{tikzpicture}
\caption{The combined short exact sequences of Galois groups in the case of good trace fields}\label{fig:Galois-diagram}
\end{figure}
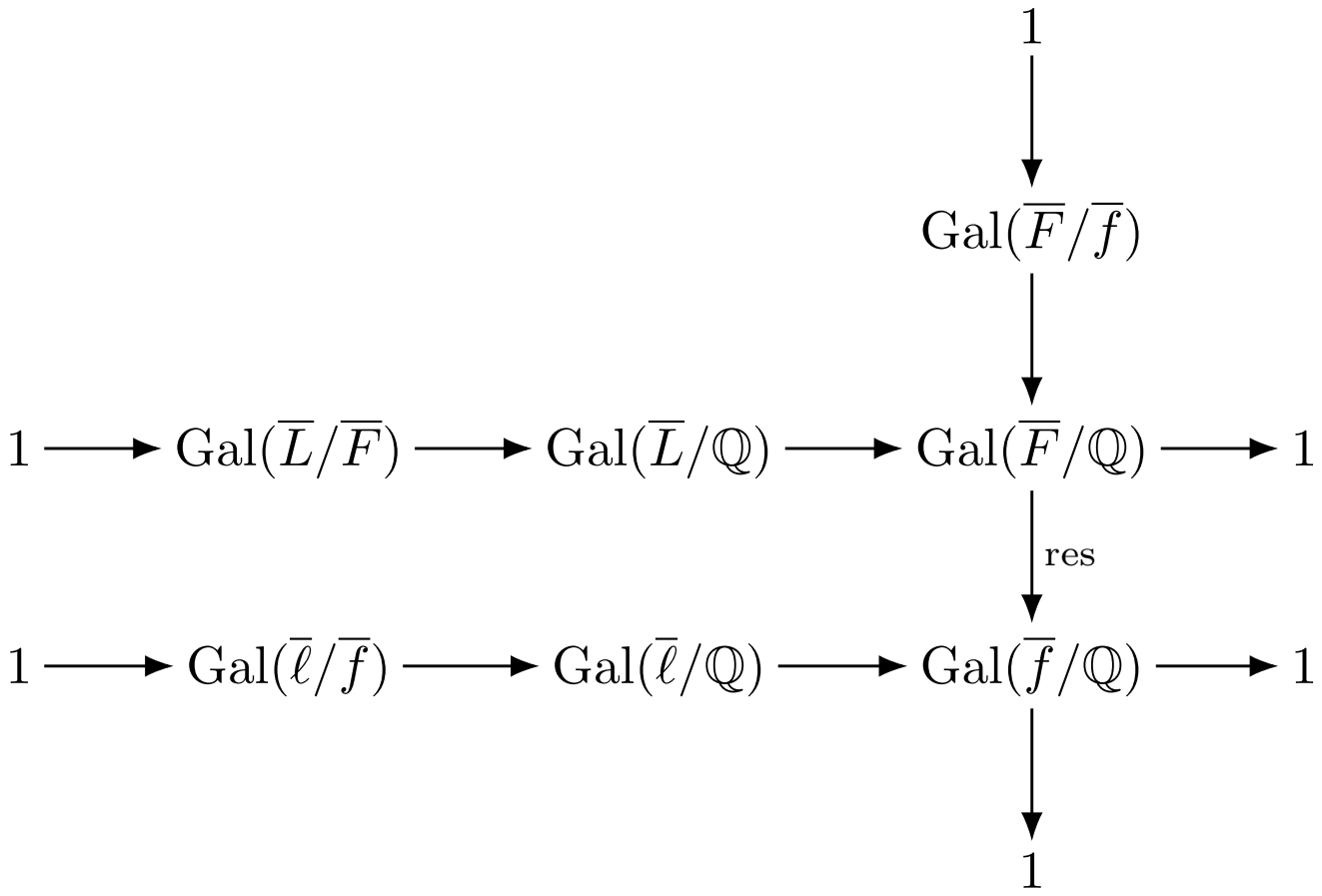

The upper horizontal sequence in Figure \ref{fig:Galois-diagram} determines the action on the rows of the full Galois pattern $\mathcal{P}$, which correspond to the embeddings of the field of definition $L$ of $\Lambda$. The rightmost nontrivial term $\mathrm{Gal}(\overline{F}/\mathbb{Q})$ determines the action on the partition of $\mathcal{E}^{L}$ induced by the restricted field of definition $F$. 

The analogous conclusion holds for the lower horizontal sequence, which now determines the action on the columns of the Galois pattern (corresponding to the embeddings of the field of definition $\ell$ of $\Gamma$). The rightmost nontrivial term $\mathrm{Gal}(\overline{f}/\mathbb{Q})$ determines the action on the partition of $\mathcal{E}^{\ell}$ induced by the restricted field of definition $f$.

Setting 
$$d=[\ell:f],\ d'=[L:F],\ m=[f:\mathbb{Q}],\ h=[F:f],\ m'= m \cdot h=[F:\mathbb{Q}],$$ the full Galois pattern $\mathcal{P}$ associated to the morphism $\mu$ is represented by a matrix of order $(d'\cdot m') \times (d\cdot m)$, naturally decomposed into $m'\cdot m$ blocks, each of order $d'\times d$. The action of $\mathrm{Gal}(\overline{\ell L}/\mathbb{Q})$ preserves this block decomposition, and the vertical sequence in Figure \ref{fig:Galois-diagram} shows that the action on the set of blocks is determined by the group $\mathrm{Gal}(\overline{F}/\mathbb{Q})$, with the kernel of the action on the columns of the block decomposition given by the subgroup $\mathrm{Gal}(\overline{F}/\overline{f})$. In other words, the action on the rows of the block decomposition uniquely determines the action on the columns.

The field inclusion in \eqref{eq:field-inclusion-good-trace-field} allows us to set $\mathbf{F}=\mathrm{Res}_{K/k}\mathbf{W}$ and represent the morphism $\mu$ in \eqref{eq:Q-morphism-good-trace-field} as
\begin{equation}\label{eq:Q-morphism-with-res-of-scalars}
\mu: \mathrm{Res}_{k/\mathbb{Q}}\,\widetilde{\mathbf{F}} \rightarrow\mathrm{Res}_{k/\mathbb{Q}}\mathbf{V},
\end{equation}
with $\mu$ itself being induced via restriction of scalars from a non-trivial morphism of almost $k$-simple $k$-groups
\begin{equation}\label{eq:f-morphism}
\widetilde{\mu}:\widetilde{\mathbf{F}}=\mathrm{Res}_{K/k}\,\widetilde{\mathbf{W}}\rightarrow \mathbf{V}.
\end{equation}

We may associate to the morphism $\tilde{\mu}$ its Galois pattern as a morphism of almost $k$-simple groups obtained via restriction of scalars from absolutely almost simple groups. The absolutely simple factors of $\mathbf{F}$ and $\mathbf{D}$ are obtained by embedding the groups of definitions $\mathbf{A}$ of $\Gamma$ and $\mathbf{B}$ of $\Lambda$ using those embeddings of the fields of definition $\ell$ and $L$ that extend the embedding $\sigma_0:f\rightarrow \mathbb{R}$.

We fix the unique non-compact embedding $\sigma_0:f\rightarrow \mathbb{R}$, and denote by $\mathcal{E}_{0}^{L}$ and $\mathcal{E}_0^{\ell}$ the set of embeddings of $L$ and $\ell$ that extend $\sigma_0$. We declare that an element $(\tau,\sigma) \in \mathcal{E}_0^{L} \times \mathcal{E}_0^{\ell}$ belongs to $\mathcal{R}$ if the map $\mu_{\tau,\sigma}:\widetilde{\mathbf{B}}^{\tau}\rightarrow \mathbf{A}^{\sigma}$ defined as in Section \ref{sec:rational-morphisms} is an isogeny onto its image. 

The Galois pattern $\mathcal{R}$ is smaller than the original Galois pattern $\mathcal{P}$: it is obtained by removing from the block decomposition of $\mathcal{P}$ all the rows and columns that correspond to the compact embeddings of the field $f$. It is represented by a matrix of order $(d'\cdot h) \times d$, it decomposes into $h$ blocks, each of order $d' \times d$, and it is equivariant with respect to the action of the group $\mathcal{H}=\mathrm{Gal}(\overline{\ell L}/k)$. The $h$ blocks correspond to the embeddings of $F$ that extend $\sigma_0$, and are permuted transitively by the action of the group $\mathrm{Gal}(\overline{F}/k)$. The groups $\mathrm{Gal}(\overline{L}/\overline{F})$ and $\mathrm{Gal}(\overline{\ell}/k)$ preserve each block, permuting its rows and columns.

The property of $N$ being a subform subspace or a diagonal subspace in $M$ can be read from this restricted Galois pattern $\mathcal{R}$.
There is one specific block $B_0$ that corresponds to the unique non-compact embedding $\tau_0\in \mathcal{E}_0^F$. By Proposition \ref{prop:diagonal-subspaces-Galois-pattern} the geodesic subspace $N$ is diagonal in $M$ if and only if no column of $B_0$ has all entries equal to $0$. The subspace $N\subset M$ is subform if and only if $h=1$, i.e.\ $B_0$ is the unique block of $\mathcal{R}$ and the inclusion $k\subset K$ in \eqref{eq:field-inclusion-good-trace-field} becomes an equality.

We also notice that by Proposition \ref{prop:properties-of-S} {\itshape (5)} every row of $B_0$ contains at least one entry equal to $1$. By invariance of $\mathcal{R}$ under the action of $\mathcal{H}$ and transitivity of the action of $\mathrm{Gal}(\overline{F}/k)$ on $\mathcal{E}_0^F$ the same property holds for all other blocks, i.e.\ all the morphisms of the form $$\widetilde{\mathbf{W}}^{\eta}\rightarrow \widetilde{\mathbf{F}} \xrightarrow{\widetilde{\mu}} \mathbf{V}$$ for $\eta\in \mathcal{E}_0^F$ are isogenies onto their respective images.

In essence, this shows that in the case where both lattices have good trace field we may work directly with the trace fields and the ambient group. Rather than applying restriction of scalars from the restricted fields of definition $F$ and $f$ to $\mathbb{Q}$, we may limit ourselves to applying restriction of scalars from  $K$ to $k$ of the universal cover of the ambient group $\mathbf{W}$ of $\Lambda$, and then defining a $k$-morphism into the ambient group $\mathbf{V}$ of $\Gamma$.
We sum up this analysis as follows:
\begin{theorem}\label{teo:both-fields-good}
    Let $M=\Gamma\backslash X$ and $N=\Lambda\backslash Y$  be irreducible, arithmetic, locally symmetric spaces of non-compact type. Assume that the lattices $\Gamma$ and $\Lambda$ have good trace fields $k$ and $K$ with ambient groups $\mathbf{V}$ and $\mathbf{W}$ respectively.
    
    If $N$ is realized as a totally geodesic subspace of $M$, then by Theorem \ref{teo:immersions-good-trace-fields} $k\subseteq K$ and moreover there exists a $k$-subgroup $\mathbf{U}< \mathbf{V}$ which is isogenous to $\mathrm{Res}_{K/k}\, \mathbf{W}$.

    Conversely, any $k$-subgroup $\mathbf{U}<\mathbf{V}$ isogenous to $\mathrm{Res}_{K/k}\,\mathbf{W}$ determines a commensurability class of totally geodesic immersions of locally symmetric spaces commensurable with $N$ into locally symmetric spaces commensurable with $M$.

    The embedding $N \subset M$ is subform if and only if $k=K$.
\end{theorem}

The second part of the statement follows from applying restriction of scalars to the inclusion $\mathbf{U} < \mathbf{V}$, which produces an inclusion $\mathrm{Res}_{k/\mathbb{Q}}\,\mathbf{U}<\mathrm{Res}_{k/\mathbb{Q}}\mathbf{V}=\mathbf{L}$, and then using Proposition \ref{prop:Q-subgroup-to-geodesic-subspace-2}.

Notice that the group $\mathbf{U}$ decomposes over $\mathbb{R}$ as an almost direct product of factors in a one-to-one correspondence with the elements of $\mathcal{E}^F_{0}$, each isogenous to a group of the form $\widetilde{\mathbf{W}}^{\eta}$.  The factor $\mathbf{T}$ corresponding to the unique non-compact embedding $\tau_0:F\rightarrow K$ has group of real points $\mathbf{T}(\mathbb{R})^{\circ}$ that corresponds to the transvection group of $Y\subset X$ under the isomorphism $\mathbf{V}(\mathbb{R})^{\circ} \cong \mathrm{Isom}(X)^{\circ}$. The remaining (compact) factors of $\mathbf{U}(\mathbb{R})^{\circ}$ correspond to subgroups of the centralizer of $Y$.

Among the examples of geodesic subspaces $N=\Lambda\backslash Y\subset \Gamma \backslash X=M$ constructed in this work, those where both $\Gamma$ and $\Lambda$ have a good trace field are: 
\begin{enumerate}
\item Example \ref{ex:subform}: $K=k=\mathbb{Q}(\sqrt{2})$, $\mathbf{W}=\mathbf{PSO}(f_m)$, 
$$\mathbf{U}=\mathbf{SO}(f_m)<\mathbf{PSO}(f_n)=\mathbf{V};$$ 
\item Example \ref{ex:extension}: $K=k=\mathbb{Q}$,
$$\mathbf{W}=\mathbf{U}=\mathbf{PSO}_{n,1}<\mathrm{Res}_{\mathbb{Q}(\sqrt{2})/\mathbb{Q}}( \mathrm{Ext}_{{\mathbb{Q}(\sqrt{2})/\mathbb{Q}}}\,\mathbf{PSO}_{n,1})=\mathbf{V};$$
\item Example \ref{ex:weil-res}: $K=\mathbb{Q}(\sqrt{2})$, $k=\mathbb{Q}$, $\mathbf{W}=\mathbf{PSO}(f)$,
$$\mathbf{U}=\mathrm{Res}_{\mathbb{Q}(\sqrt{2})/\mathbb{Q}}\,\mathbf{SO}(f)<\mathbf{PSO}(g)=\mathbf{V};$$
\item Example \ref{ex:non-diagonal-k<K}: $K=\mathbb{Q}(\sqrt{2})$, $k=\mathbb{Q}$, $\mathbf{W}=\mathbf{PSO}(g_n)$,
$$\mathbf{U}=\mathrm{Res}_{{\mathbb{Q}(\sqrt{2})/\mathbb{Q}}}\,\mathbf{SO}(g_n)<\mathrm{Res}_{{\mathbb{Q}(\sqrt{2})/\mathbb{Q}}}\,\mathbf{PSO}(f_n)=\mathbf{V}.$$
\end{enumerate}

\section{Complex hyperbolic lattices}\label{sec:complex-hyperbolic}
In this Section we apply our results to the analysis of lattices acting on the complex hyperbolic space $\mathbb{H}^n(\mathbb{C})$ with $n>1$, i.e.\ lattices in the connected, rank-one Lie group $$\mathrm{Isom}(\mathbb{H}^n(\mathbb{C}))^{\circ}=\mathrm{PU}_{n,1}=\mathbf{PU}_{n,1}(\mathbb{R}).$$ Its maximal compact subgroups are the conjugates of $K_{o}=\mathrm{P(U_n \times U_1})$. 

The group $\mathbf{PU}_{n,1}$ is adjoint and absolutely simple. It follows that all arithmetic lattices in $\mathrm{PU}_{n,1}$ have a good trace field $k$ which is totally real, and they are commensurable with groups of the form $\mathbf{V}(\mathcal{O}_k)$ for some admissible $k$-form $\mathbf{V}$ of $\mathbf{PU}_{n,1}$.

The proper totally geodesic subspaces of $\mathbb{H}^n(\mathbb{C})$ are classified and fall into two distinct families. The first consists of totally geodesic copies of $\mathbb{H}^m(\mathbb{C}) \subset \mathbb{H}^n(\mathbb{C})$ for $m< n$. Their stabilizer in $\mathrm{PU}_{n,1}$ is, up to conjugation,

\begin{equation}\label{eq:complex-subspace-stabilizer}
\mathrm{Stab}(\mathbb{H}^m(\mathbb{C}))=\mathrm{P(U_{m,1}\times U_{n-m})}=T\cdot C,\end{equation}
where the transvection group is $T=\mathrm{P(SU_{m,1}\times \{I_{n-m}\})}\cong\mathrm{SU}_{m,1},$ whereas the centralizer is $C=\mathrm{P(\{I_{m+1}\}\times \mathrm{U}_{n-m}})\cong \mathrm{U}_{n-m}$. Their intersection is 
$$T\cap C=\{[\xi\mathrm{I}_{m+1},\mathrm{I}_{n-m}]|\ \xi^{m+1}=1\}\cong \mu_{m+1}.$$

The second class of subspaces originates from the fixed-point-set $\mathrm{PO}_{m,1}$ of the involution $\sigma:\mathrm{PU}_{m,1}\rightarrow\mathrm{PU}_{m,1}$ induced by complex conjugation. This yields a totally real Lagrangian subspace 
$$L_m=\frac{\mathrm{PO}_{m,1}}{\mathrm{P(O_m\times O_1)}}\cong \frac{\mathrm{SO_{m,1}^{\circ}}}{\mathrm{SO_m}}\cong \mathbb{H}^m(\mathbb{R}).$$

By the composition of totally geodesic immersions
$$\mathbb{H}^m(\mathbb{R})\cong L_m\subset \mathbb{H}^m(\mathbb{C})\subset \mathbb{H}^n(\mathbb{C})$$ we obtain a family of totally geodesic subspaces of $\mathbb{H}^n(\mathbb{C})$ isometric to $\mathbb{H}^m(\mathbb{R})$ for all $m\leq n$.
The stabilizer in $\mathrm{PU}_{n,1}$ is, up to conjugation:
\begin{equation}\label{eq:real-subspace-stabilizer}
\mathrm{Stab}(\mathbb{H}^m(\mathbb{R}))\cong\mathrm{P(O_{m,1}\times U_{n-m})}\cong \mathrm{O}^+_{m,1} \times\mathrm{U}_{n-m}.
\end{equation}
The transvection group is $T=SO_{m,1}^{+}\times \{I_{n-m}\}\cong\mathrm{SO}_{m,1}^{+},$ and the centralizer is given by $C=\mathrm{\{I_{m+1}\}\times \mathrm{U}_{n-m}}\cong \mathrm{U}_{n-m}$. In this case, the intersection $T\cap C$ is trivial.

The classification of the $k$-forms of $\mathbf{PU}_{n,1}$ follows from the more general classification of semisimple linear algebraic groups by Tits \cite{Tits} and we will not delve into the details here. All we will mention is that, unlike in the case of $k$-forms of $\mathbf{PO}_{n,1}$, there are no exceptional classes to consider. 

This means that it is possible to apply the machinery of Section \ref{sec:both-fields-good} in order to classify all commensurability classes of geodesic immersions of the form $$N=\Lambda \backslash \mathbb{H}^m(\mathbb{C}) \subset \Gamma\backslash \mathbb{H}^n(\mathbb{C})=M,$$ 
with $\Gamma$ an arithmetic lattice. 

This was done by Cajumi in his thesis \cite{Cajumi-thesis}, where he also classifies the commensurability classes of geodesic immersions of the form 
$$N=\Lambda \backslash \mathbb{H}^m(\mathbb{R}) \subset \Gamma\backslash \mathbb{H}^n(\mathbb{C})=M,$$ 
with $\Gamma$ arithmetic and $\Lambda<\mathrm{PO}_{m,1}$ a non-exceptional arithmetic lattice in $\mathrm{PO}_{m,1}$ (i.e.\ $\Lambda$ not a $3$-dimensional hyperbolic lattice with bad trace field or a $7$-dimensional trialitarian hyperbolic lattice).

We now explain how to modify Examples \ref{ex:subform} and \ref{ex:weil-res} in order to construct geodesic subspaces inside arithmetic, complex-hyperbolic, locally symmetric spaces.

Given a totally real algebraic number field $k$, choose an element $\alpha \in k$ such that $\sigma(\alpha)<0$ for any embedding $\sigma:k\rightarrow \mathbb{R}$. The field $\widehat{k}=k(\sqrt{\alpha})$ is then a complex multiplication field.

Now any quadratic form $f$ over a $k$-vector space $V$ admits a natural extension to a Hermitian form $\widehat{f}$ over the $\widehat{k}$-vector space $V\otimes_k \widehat{k}$ by setting
$$\widehat{f}(v\otimes a,w\otimes b)=\overline{a}bf(v,w),$$
and we furthermore obtain an injective morphism of algebraic $k$-groups 

\begin{equation}\label{eq:orthogonal-in-unitary}
\mathbf{SO}(f)\rightarrow \mathbf{SU}(\widehat{f}),
\end{equation}
from the orthogonal group of $f$ into the unitary group of $\widehat{f}$.

Crucially, the signatures at all embeddings are preserved under this operation: if $\sigma:k\rightarrow \mathbb{R}$ is an embedding of $k$ and the form $f^{\sigma}$ has signature $(n_+,n_-)$, then  this is also the signature of the Hermitian form $\widehat{f}^{\sigma}$.

To modify Example \ref{ex:subform}, set $k=\mathbb{Q}(\sqrt2)$ and choose, for instance $\widehat{k}=\mathbb{Q}(\sqrt{2},i)$. Modify the choices of the group of definition of $\Gamma$ by setting $\mathbf{A}=\mathbf{PU}(\widehat{f}_n)$, and define a morphism $\mu:\mathbf{SO}(f_m)\rightarrow \mathbf{SU}(\widehat{f}_n)$ via the composition
$$\mathbf{SO}(f_m)\rightarrow \mathbf{SU}(\widehat{f}_m)\rightarrow \mathbf{SU}(\widehat{f}_n).$$

This defines a sequence of totally geodesic embeddings $N_1\subset N_2 \subset M$, where $N_1=\Lambda_1 \backslash \mathbb{H}^m(\mathbb{R})$, $N_2=\Lambda_2 \backslash\mathbb{H}^m(\mathbb{C})$ and $M=\Gamma \backslash\mathbb{H}^n(\mathbb{C})$ and $\Lambda_1, \Lambda_2, \Gamma$ are arithmetic subgroups of the $\mathbb{Q}(\sqrt{2})$-defined groups $\mathbf{SO}(f_m),\mathbf{SU}(\widehat{f}_m)$ and $\mathbf{SU}(\widehat{f}_n)$ respectively. The trace field of each lattice is $\mathbb{Q}(\sqrt2)$, so all these embeddings are subform.

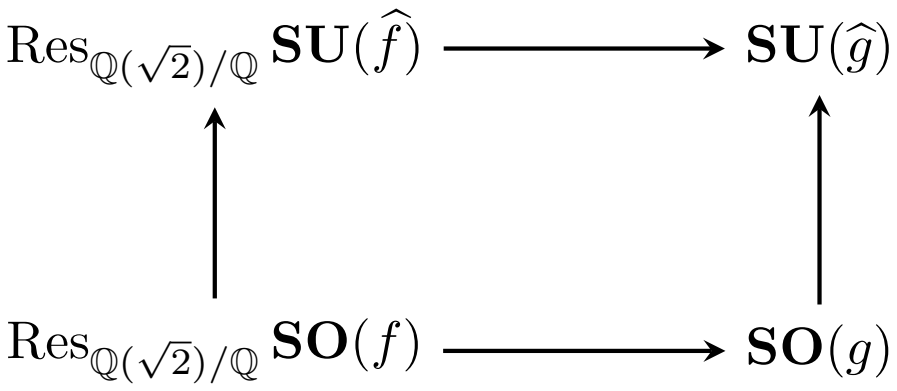
\begin{figure}[htbp]
\centering
\begin{tikzpicture}[>=stealth, thick]
    \node (SO_f) at (0,0) {$\mathrm{Res}_{\mathbb{Q}(\sqrt{2})/\mathbb{Q}}\,\mathbf{SO}(f)$};
    \node (SO_g) at (4,0) {$\mathbf{SO}(g)$};
    \node (SU_f) at (0,2) {$\mathrm{Res}_{\mathbb{Q}(\sqrt{2})/\mathbb{Q}}\,\mathbf{SU}(\widehat{f})$};
    \node (SU_g) at (4,2) {$\mathbf{SU}(\widehat{g})$};

    \draw[->] (SO_f) -- (SO_g);
    \draw[->] (SU_f) -- (SU_g);
    \draw[->] (SO_f) -- (SU_f);
    \draw[->] (SO_g) -- (SU_g);
\end{tikzpicture}
\caption{A commutative diagram of morphisms of algebraic $\mathbb{Q}$-groups associated to totally geodesic subspaces of a $5$-dimensional complex hyperbolic orbifold. The horizontal arrows correspond to non-subform subspaces.}\label{fig:commdiagram-complex-hyperbolic}
\end{figure}

For another example we choose $0>\alpha \in \mathbb{Q}$, set $k=\mathbb{Q}$, $\widehat{k}=\mathbb{Q}(\sqrt{\alpha})$, $K=\mathbb{Q}(\sqrt{2})$ and $\widehat{K}=\mathbb{Q}(\sqrt{2},\sqrt{\alpha})$. The $\mathbb{Q}$-morphism $\mathrm{Res}_{\mathbb{Q}(\sqrt{2})/\mathbb{Q}}\,\mathbf{SO}(f)<\mathbf{SO}(g)$ described in Example \ref{ex:weil-res} extends to a $\mathbb{Q}$-morphism
$\mathrm{Res}_{\mathbb{Q}(\sqrt{2})/\mathbb{Q}}\,\mathbf{SU}(\widehat{f})<\mathbf{SU}(\widehat{g})$. We may combine these with the morphism obtained by applying restriction of scalars to the $\mathbb{Q}(\sqrt{2})$ morphism $\mathbf{SO}(f)<\mathbf{SU}(\widehat{f})$ in order to obtain the commutative diagram represented in Figure \ref{fig:commdiagram-complex-hyperbolic}.

The vertical arrows represent geodesic embeddings of the real hyperbolic orbifolds of Example \ref{ex:weil-res} into their complex-hyperbolic counterparts as quotients of a Lagrangian subspace. Both of these embeddings are subform. The horizontal arrows correspond instead to non-subform embeddings, with the lower being exactly the one described in Example \ref{ex:weil-res}, and the upper corresponding to totally geodesic embeddings of complex-hyperbolic $2$-dimensional orbifolds into $5$-dimensional ones.

The inclusion $\mathrm{Res}_{\mathbb{Q}(\sqrt{2})/\mathbb{Q}}\,\mathbf{SO}(f)<\mathbf{SU}(\widehat{g})$ yields a non-subform totally geodesic immersion of real-hyperbolic $2$-orbifolds into complex-hyperbolic $5$-orbifolds. 

\subsection{Detecting non-arithmeticity}\label{sec:nonarithmetic}

The techniques developed in this paper allow for an elementary proof of the non-arithmeticity of certain complex hyperbolic lattices acting on $\mathbb{H}^2(\mathbb{C})$. The argument that we present here is in many ways similar to the one presented in \cite[\S 6.2]{BBKS} to certify non-arithmeticity of the Gromov--Piatetski-Shapiro ``hybrid'' lattices acting on $\mathbb{H}^n(\mathbb{R})$.

Recall that by \eqref{eq:complex-subspace-stabilizer} the stabilizer of $\mathbb{H}^1(\mathbb{C})$ inside $\mathrm{PU}_{2,1}=\mathrm{Isom}(\mathbb{H}^2(\mathbb{C}))^{\circ}$ is isomorphic to
$$\mathrm{Stab}_{\mathrm{PU}_{2,1}}(\mathbb{H}^1(\mathbb{C}))=\mathrm{P(U_{1,1}\times U_1)}\cong \mathrm{U}_{1,1}.$$
The examples that we consider here are obtained as \emph{hybrids} of two complex hyperbolic lattices acting on $\mathbb{H}^1(\mathbb{C})$ in the following sense:

\begin{definition}\label{def:complex-hyperbolic-hybrids}
Let $\Lambda_1, \Lambda_2< \mathrm{PU}_{1,1}$ be lattices. A \emph{hybrid} of $\Lambda_1$ and $\Lambda_2$ is the group obtained as follows:
\begin{enumerate}
\item choose lattices $\Gamma_1, \Gamma_2 < \mathrm{U}_{1,1}$ such that $\Gamma_i$ projects to $\Lambda_i<\mathrm{PU}_{1,1}$ for $i=1,2$;
\item realize $\Gamma_1$ and $\Gamma_2$ as subgroups of $\mathrm{Isom}(\mathbb{H}^2(\mathbb{C}))$ that stabilize two totally geodesic complex hyperbolic lines $Y_1, Y_2 \cong \mathbb{H}^1(\mathbb{C})$, with $Y_1\cap Y_2 = \{p\}$ and $Y_1$ orthogonal to $Y_2$ in $p$; 
\item consider the group $\Gamma=\langle\Gamma_1,\Gamma_2\rangle <\mathrm{PU}_{2,1}$ generated by $\Gamma_1$ and $\Gamma_2$.
\end{enumerate}
\end{definition}

In general there is absolutely no reason to expect a hybrid of two lattices $\Lambda_1,\, \Lambda_2 < \mathrm{PU}_{1,1}$ to be a lattice in $\mathrm{PU}_{2,1}$, but there are some very particular cases where this happens. Indeed, examples arise within the Deligne-Mostow lattices \cite{DeligneMostow1986}. Some of these were recognized as hybrids by Wells \cite{Wells2020}, and others later by Falbel and Pasquinelli \cite[Theorem 4.2, Tables 4-5]{FalbelPasquinelli2023}.

In all these examples the lattices $\Lambda_1,\,\Lambda_2$ that are used to construct the hybrids correspond to Fuchsian triangle groups under the sequence of isomorphisms
$$\mathrm{PU}_{1,1}\cong \mathrm{PSL}_2(\mathbb{R})\cong \mathrm{SO}_{2,1}^{\circ}\cong \mathrm{Isom}(\mathbb{H}^2(\mathbb{R}))^{\circ}, $$ i.e.\ they are the orientation-preserving subgroup $\Delta^+(p,q,r)$ of the group $\Delta(p,q,r)$ generated by reflections in the sides of a hyperbolic triangle with interior angles $\pi/p$, $\pi/q$ and $\pi/r$ with $1/p+1/q+1/r < 1$. The complete classification of arithmetic Fuchsian triangle groups is due to Takeuchi \cite{Takeuchi1977}.

There are several ways in which one can verify the non-arithmeticity of these examples. One way is to compute their trace field $k$ and ambient group $\mathbf{V}$. It turns out that the ambient group $\mathbf{V}$ is not admissible for $\mathrm{PU}_{2,1}$, in the sense that there are at least two embeddings $\sigma:k\rightarrow \mathbb{R}$ for which $\mathbf{V}^{\sigma}$ has a non-compact group of real points, and therefore these lattices are necessarily non-arithmetic.

Assuming that one wants to avoid the calculation of the Vinberg invariants, a simpler approach is to look for the examples where one of $\Lambda_1$ or $\Lambda_2$ is nonarithmetic: by Theorem \ref{teo:subspaces-arithmetic-2} the hybrid $\Gamma$ is necessarily nonarithmetic. However this leaves out some examples where both $\Lambda_1$ and $\Lambda_2$ are arithmetic. We list their commensurability classes here with the same notation used by Falbel and Pasquinelli, together with representatives of the commensurability classes and trace fields of $\Lambda_1$ and $\Lambda_2$.

\begin{table}[htbp]
  \centering
  \begin{tabular}{@{}ccccc@{}}
    \toprule
    Hybrid lattice
      & $\Lambda_1$ & $k_1$
      & $\Lambda_2$ & $k_2$ \\
    \midrule
    $(3,8)$
      & $\Delta^+(2,3,8)$
      & $\mathbb{Q}(\sqrt{2})$
      & $\Delta^+(2,3,24)$
      & $\mathbb{Q}(\sqrt{2},\sqrt{3})$ \\[2pt]
    $(4,6)$
      & $\Delta^+(2,4,6)$
      & $\mathbb{Q}$
      & $\Delta^+(2,4,12)$
      & $\mathbb{Q}(\sqrt{3})$ \\[2pt]
    $(5,4)$
      & $\Delta^+(2,5,4)$
      & $\mathbb{Q}(\sqrt{5})$
      & $\Delta^+(2,5,20)$
      & $\mathbb{Q}\bigl(\cos(\pi/10)\bigr)$ \\[2pt]
    $(6,4)$
      & $\Delta^+(2,4,6)$
      & $\mathbb{Q}$
      & $\Delta^+(2,6,12)$
      & $\mathbb{Q}(\sqrt{3})$ \\[2pt]
    $(3,4,4)$
      & $\Delta^+(2,4,6)$
      & $\mathbb{Q}$
      & $\Delta^+(3,4,12)$
      & $\mathbb{Q}(\sqrt{3})$ \\
    \bottomrule
  \end{tabular}
  \caption{The combined list of commensurability classes of nonarithmetic hybrid
    lattices with arithmetic totally geodesic sublattices $\Lambda_1,\,\Lambda_2$ from \cite{FalbelPasquinelli2023}. The arithmetic Fuchsian triangle groups
    $\Lambda_1,\Lambda_2$ are given up to commensurability;
    $k_1$ and $k_2$ are their respective trace fields.
    In all these examples, $k_1\subsetneq k_2$ and $[k_2:k_1]=2$.}
  \label{tab:wfp-hybrids}
\end{table}

In all these examples there is a third totally geodesic sublattice $\Lambda_3<\mathrm{PU}_{1,1}$ of $\Gamma$, distinct from $\Lambda_1$ and $\Lambda_2$, which is nonarithmetic. It follows again by Theorem \ref{teo:subspaces-arithmetic-2} that the resulting hybrid lattices are nonarithmetic. However this is a particular feature of the fundamental domains of these hybrid lattices, and we want to avoid the use of this fact.

We therefore look at the trace fields of the two lattices used in the hybridization, and notice that in all these cases one trace field is strictly contained (with index two) in the other. We claim that this gives an almost immediate proof of the non-arithmeticity of the resulting hybrids which relies on the following result.

\begin{theorem}\label{teo:non-arithmetic-hybrids}
Let $\Gamma < \mathrm{PU}_{n,1}$ be a lattice, and $m$ a positive integer such that $m+1> n-m$. If there exist two totally geodesic sublattices $\Lambda_1,\Lambda_2<\mathrm{PU}_{m,1}$ of $\Gamma$ that have different trace fields, then $\Gamma$ is non-arithmetic.
\end{theorem}

\begin{proof}
We argue by contradiction and assume that $\Gamma$ is arithmetic with trace field $k$ and ambient group $\mathbf{V}$, which is a $k$-form of $\mathbf{PU}_{n,1}$. Denote by $\mathbf{W}_1$ and $\mathbf{W}_2$ the ambient groups of $\Lambda_1$ and $\Lambda_2$, which are $K_i$-forms of $\mathbf{PU}_{m,1}$ defined over the trace fields $K_1$ and $K_2$ respectively. 

We claim that $\Lambda_1$ and $\Lambda_2$ are subform sublattices by a dimension argument. By Theorem \ref{teo:both-fields-good}, for $i=1,2$ there exists a $k$-defined subgroup $\mathbf{U}_i<\mathbf{V}$ and an isogeny
$$\mathrm{Res}_{K_i/k}\,\mathbf{W}'_i \rightarrow \mathbf{U}_i,$$
 where $\mathbf{W}_i'$ is the $K_i$-form of $\mathbf{SU}_{m,1}$ in the isogeny class of $\mathbf{W}_i$.

If $\Lambda_i$ is  not a subform sublattice in $\Gamma$ then we obtain the proper inclusion $k\subsetneq K_i$, which implies that $\mathbf{U}_i(\mathbb{R})$ has a compact $\mathbb{R}$-simple factor isomorphic to $\mathrm{SU}_{m+1}$. This factor acts irreducibly on a positive definite, $(m+1)$-dimensional, complex vector subspace of $\mathbb{C}^{n+1}$, forcing the totally geodesic copy of $\mathbb{H}^{m}(\mathbb{C})$ on which $\Lambda_i$ acts to have complex codimension at least $m+1$ inside $\mathbb{H}^n(\mathbb{C})$ and contradicting the condition $m+1>n-m$.

It follows that $\Lambda_i$ is a subform sublattice in $\Gamma$ for $i=1,2$, and therefore $K_1=K_2=k$, contradicting the hypothesis that the trace fields of $\Lambda_1$ and $\Lambda_2$ are distinct fields.
\end{proof}

Theorem \ref{teo:non-arithmetic-hybrids} applies in particular to the examples of Table \ref{tab:wfp-hybrids} (with $n=2$, $m=1$), implying that they are all non-arithmetic.

\bibliography{biblio.bib}{}
\bibliographystyle{siam}

\end{document}